\documentclass[a4paper,11pt]{article}
\usepackage[T1]{fontenc}
\usepackage[utf8]{inputenc}
\usepackage{amsmath,amssymb,amsthm,microtype,lmodern}
\usepackage[hidelinks]{hyperref}
\usepackage{graphicx,tikz,xcolor}
\usetikzlibrary{patterns}
\allowdisplaybreaks
\newtheorem{theorem}{Theorem}[section]
\newtheorem{proposition}[theorem]{Proposition}
\newtheorem{lemma}[theorem]{Lemma}
\newtheorem{corollary}[theorem]{Corollary}
\newtheorem{remark}[theorem]{Remark}
\title{Differentiability and Uniqueness of Ground States\\for a Degenerate Logistic-Type Dirichlet Problem}
\author{Humberto Ramos Quoirin\thanks{CIEM-FaMAF, Universidad Nacional de C\'ordoba, (5000) C\'ordoba, Argentina. E-mail: \texttt{humbertorq@gmail.com}}
\and Kaye Silva\thanks{Instituto de Matem\'atica e Estat\'{\i}stica, Universidade Federal de Goi\'as, Rua Samambaia, 74001-970, Goi\^ania, GO, Brazil. E-mail: \texttt{kayesilva@ufg.br}. Supported by CNPq/Brazil through a research productivity fellowship, grant 300849/2025-7.}}
\date{}
\begin{document}
\maketitle
\vspace{-3em}
\begin{abstract}
For a logistic-type Dirichlet problem whose absorption coefficient
vanishes on an interior subdomain, the refuge, we study the least energy
of nontrivial solutions on the Nehari manifold. Its one-sided derivatives
in the parameter are given by the extreme $L^2$ norms of ground states, so
it is continuously differentiable where nonnegative ground states are
unique. This is classical for superlinear powers. For sublinear powers,
uniqueness holds up to and slightly beyond the second Dirichlet
eigenvalue and, if the first eigenvalue of the refuge is simple, also near
that eigenvalue and, for powers close to~$2$, on the whole parameter
interval. For powers close to~$2$, ground states are positive except near the
first eigenvalue of the refuge, where dead cores occur for every
sublinear power. We give a criterion for corners
of the energy and show that, whenever the first eigenvalue of the complement
of the refuge is smaller than that of the refuge, some weight has two
spatially separated ground states with different $L^2$ norms at the same
parameter, which produce a corner in the energy;
concentric balls are an example. We also relate our results to normalized
ground states.
\end{abstract}

\medskip

\vspace{-1em}
{\small\setlength{\parskip}{0pt}\tableofcontents}
\clearpage

\section{Introduction and main results}
Let $\Omega\subset\mathbb R^N$ be a bounded domain with smooth
boundary. We consider the problem
\begin{equation}\label{eq:pde}
\begin{cases}
-\Delta u=\lambda u-b(x)|u|^{p-2}u & \text{in }\Omega,\\
u=0 & \text{on }\partial\Omega,
\end{cases}
\end{equation}
where $1<p<2^*$ and $p\ne2$. Here $2^*=2N/(N-2)$ if $N\ge3$, and
$2^*=+\infty$ if $N=1,2$. We assume throughout the following
hypothesis on the weight $b$:
\begin{itemize}
\item[(H)] $b\in C(\overline\Omega)$, $b\ge0$, the set
$B^0=\operatorname{int}\{x\in\Omega:b(x)=0\}$ is a nonempty smooth open set
with $\overline{B^0}\subset\Omega$, and $b>0$ in $\Omega\setminus\overline{B^0}$.
\end{itemize}

We call $B^0$ the refuge; it need not be connected, and $\lambda_1(B^0)$
denotes the least Dirichlet eigenvalue of $-\Delta$ on $B^0$. The first two
Dirichlet eigenvalues of $\Omega$ are $\lambda_1(\Omega)$ and $\lambda_2(\Omega)$.
Hypothesis (H) is assumed throughout, except in
Theorem~\ref{th:explicit-corner}, Corollary~\ref{cor:balls} and
Lemma~\ref{lem:eig-conv}, where only $\Omega$ and $B^0$ are prescribed and a
weight with this refuge is constructed, and in Lemma~\ref{lem:barrier}.

We consider $\lambda$ in the interval $(\lambda_1(\Omega),\lambda_1(B^0))$, which
is nonempty by the strict domain monotonicity of the first eigenvalue. The
upper bound prevents functions supported in the refuge from making the
quadratic part of the energy negative; see Lemmas~\ref{lem:fiber}
and~\ref{lem:refuge}.

The functional associated with \eqref{eq:pde} is
\begin{equation}
 E_\lambda(u)=\frac12\int_\Omega|\nabla u|^2\,dx
 -\frac\lambda2\int_\Omega u^2\,dx
 +\frac1p\int_\Omega b(x)|u|^p\,dx,
 \qquad u\in H_0^1(\Omega).
\end{equation}
Its nonzero critical points are precisely the nontrivial weak solutions of
\eqref{eq:pde}. We shall minimize $E_\lambda$ on the Nehari manifold
\[
 \mathcal N_\lambda=\left\{u\in H_0^1(\Omega)\setminus\{0\}:
 \int_\Omega|\nabla u|^2-\lambda\int_\Omega u^2
 +\int_\Omega b|u|^p=0\right\}.
\]
More precisely, we write
\[
 c(\lambda)=\inf_{u\in\mathcal N_\lambda}E_\lambda(u),
 \qquad
 \mathcal G_\lambda=\{u\in\mathcal N_\lambda:E_\lambda(u)=c(\lambda)\}.
\]
We call the elements of $\mathcal G_\lambda$ ground states.

\smallskip\noindent\textit{Biological motivation.}
Problem~\eqref{eq:pde} is a stationary model for a species with density
$u\ge0$ in a habitat $\Omega$ with a lethal boundary, intrinsic growth rate
$\lambda$ and density-dependent loss rate $b(x)u^{p-1}$, which vanishes in
the refuge $B^0$; positive steady states require $\lambda>\lambda_1(\Omega)$.
For $p>2$ the per capita growth rate $\lambda-b(x)u^{p-2}$ decreases with
the density, and \eqref{eq:pde} is the classical degenerate logistic
equation: a positive steady state exists if and only if
$\lambda_1(\Omega)<\lambda<\lambda_1(B^0)$, it is unique, and it grows without
bound in the refuge as $\lambda\uparrow\lambda_1(B^0)$
\cite{BO,FKLM,Ouyang}; see also \cite{GGLS,LG96,LGS}. For $1<p<2$ the per
capita loss is largest at low densities, as for mate limitation or
satiating predators. This strong Allee effect produces dead cores, that is,
regions of local extinction, and makes uniqueness of steady states a genuine
question \cite{DHI15,DHI26,KRQU21}. Refuges and protection zones are studied,
for instance, in \cite{DG,DS,GMR,JPW,LRSS,RSSu}.

For $1<p<2$, steady states are thresholds: if $u$ is a nontrivial
nonnegative solution and $0<\varepsilon<1$, then $(1-\varepsilon)u$ is a
supersolution and $(1+\varepsilon)u$ a subsolution, so, by parabolic
comparison, populations that start at $(1-\varepsilon)u$ decrease and those
that start at $(1+\varepsilon)u$ increase. Accordingly, ground states maximize
the energy along rays (Lemma~\ref{lem:fiber}), and $c(\lambda)$ is the lowest
energy barrier between the zero state and states of negative energy. As
$\lambda\uparrow\lambda_1(B^0)$, this barrier tends to $0$ and ground states
concentrate near the refuge (Proposition~\ref{prop:deadcore-refuge}).
Theorem~\ref{th:explicit-corner} shows that a layer of strong absorption
around the refuge can make the least-energy threshold jump, at a critical
growth rate $\lambda_*$, from the outer part of the habitat to a neighborhood
of the refuge; this jump creates a corner in the energy.

\smallskip\noindent\textit{Background and contributions.}
Nehari minimization for degenerate logistic problems is studied in
\cite{CFM,DHI15,DHI26,FM}; for sign-changing weights, Nehari methods give
two nonnegative solutions for $\lambda$ between the first eigenvalue and a
constrained spectral threshold \cite{DHIbvp,KRQU21}. In \cite{RSS},
problem~\eqref{eq:pde} is treated for $1<p<2$ and $p>2$ by a
prescribed-energy approach based on nonlinear generalized Rayleigh quotients
\cite{Il17,QSS} (see also \cite{LQS,PS}): for every $n\in\mathbb N$, genus
min--max levels define continuous, strictly decreasing curves
$\gamma\mapsto\lambda_{n,\gamma}$, $\gamma\in I_p$, that join
$\lambda_n(\Omega)$ and $\lambda_n(B^0)$, with a solution of energy $\gamma$
at $\lambda=\lambda_{n,\gamma}$ \cite[Theorem~1.1]{RSS}. This gives
multiplicity and nonexistence results and, for $p>2$, sign-changing
solutions \cite[Theorems~1.3 and~1.5]{RSS}; see also \cite{CFM} and, in
dimension one, \cite{CLT,LGR15}. For $1<p<2$, \cite{RSS} gives nonnegative
solutions for every $\lambda\in(\lambda_1(\Omega),\lambda_1(B^0))$, which
complements \cite{LRZ}, where a component of nonnegative solutions
bifurcating from infinity at $\lambda_1(\Omega)$ is obtained; whether its
projection is the whole interval is left open in \cite[Remark~2.1]{LRZ}.

The first curve is the inverse of the minimum energy,
$\lambda_{1,\cdot}=c^{-1}$, and the solutions on it are exactly the ground
states (Subsection~\ref{sec:existence}). D\'iaz, Hern\'andez and Il'yasov
\cite[Corollaries~4.2 and~4.3]{DHI15} asserted that $c$ is differentiable in
the sublinear case. We show that $c$ always has one-sided derivatives, given
by the extreme $L^2$ norms of ground states (Theorem~\ref{th:derivatives}),
but that it may have corners, even when $\Omega$ and $B^0$ are concentric
balls (Theorem~\ref{th:explicit-corner}, Corollary~\ref{cor:balls} and
Remark~\ref{rem:DHI}). Hence the first prescribed-energy curve of \cite{RSS}
can have corners, and uniqueness on it, proved in \cite{RSS} for $p>2$, can
fail for $1<p<2$, although it holds in the ranges of Theorem~\ref{th:sub}.
The question left open in \cite{RSS}, whether for $1<p<2$ the solutions are
positive or have dead cores, is answered in part for $n=1$: ground states
are positive for $p$ close to~$2$ away from $\lambda_1(B^0)$, always have
dead cores as $\lambda\uparrow\lambda_1(B^0)$, and may vanish on the whole
refuge (Theorem~\ref{th:sub}(iv), Proposition~\ref{prop:deadcore-refuge} and
Theorem~\ref{th:explicit-corner}). Our assumptions are those of \cite{RSS},
together with $B^0\Subset\Omega$.

For nonlinear Schr\"odinger equations, Dovetta, Serra and Tilli~\cite{DST}
related action ground states, the analogue of our ground states, to
normalized ground states, that is, minimizers of the energy under a mass
constraint; see also \cite{DDGS}. They showed that two action ground states
with different masses at the same frequency would make the action level
nondifferentiable and nonconvex and would exclude energy ground states with
that frequency, but they did not know of a domain where this happens
\cite[p.~1549]{DST}. Theorem~\ref{th:explicit-corner} provides such a
situation for \eqref{eq:pde}. In Section~\ref{sec:normalized} we show that no
point of an open interval around $\lambda_*$ is the Lagrange multiplier of a
normalized ground state, and that there is a mass $\mu_*$ with two normalized
ground states whose multipliers lie on either side of $\lambda_*$, so that the
least energy of normalized states has a corner at $\mu_*$
(Corollary~\ref{cor:e-corner}).

The first result concerns the variation of the minimum energy with
respect to $\lambda$.
\begin{theorem}\label{th:derivatives}
The function $c$ is
locally Lipschitz continuous, and both one-sided derivatives exist at
every $\lambda\in(\lambda_1(\Omega),\lambda_1(B^0))$. They satisfy
\begin{equation}\label{eq:one-sided}
 \begin{split}
 c'_+(\lambda)&=-\frac12\max_{u\in\mathcal G_\lambda}
                    \int_\Omega u^2\,dx,\\
 c'_-(\lambda)&=-\frac12\min_{u\in\mathcal G_\lambda}
                    \int_\Omega u^2\,dx.
 \end{split}
\end{equation}
In particular, $c$ is differentiable at $\lambda$ if and only if
\begin{equation}\label{eq:criterion}
 \int_\Omega u^2\,dx=\int_\Omega v^2\,dx
 \qquad\text{for all }u,v\in\mathcal G_\lambda.
\end{equation}
The set of points at which $c$ is not differentiable is at most
countable. Moreover, $c$ is strictly decreasing and
$c'_+(\lambda)\le c'_-(\lambda)<0$.
\end{theorem}

Thus differentiability is decided by the $L^2$ norms of the ground states,
not by their number. Analogous formulas for nonlinear Schr\"odinger
equations are given in \cite[Theorem~1.5]{DST}. Uniqueness, and hence
continuous differentiability, is classical for $p>2$
(Remark~\ref{rem:super}); for $1<p<2$ it holds in the ranges of
Theorem~\ref{th:sub}.

\begin{remark}[The superlinear case]\label{rem:super}
Let $2<p<2^*$. For every $\lambda\in(\lambda_1(\Omega),\lambda_1(B^0))$,
problem~\eqref{eq:pde} has exactly one positive solution \cite{FKLM,Ouyang}.
This also follows from \cite[Remark~1]{BO}, since
$(\lambda t-b(x)t^{p-1})/t$ is nonincreasing in $t>0$ and strictly decreasing
where $b>0$, from the hidden convexity of Dirichlet integrals \cite{BF}, and
from Picone's identity \cite[proof of Theorem~1.3]{RSS}. Consequently,
$\mathcal G_\lambda$ contains exactly one nonnegative element $u_\lambda$, and
\[
 c\in C^1\bigl((\lambda_1(\Omega),\lambda_1(B^0))\bigr),
 \qquad c'(\lambda)=-\frac12\int_\Omega u_\lambda^2\,dx;
\]
see Subsection~\ref{sec:super}. The $C^1$ property also follows from the
implicit function theorem.
\end{remark}

\begin{theorem}\label{th:sub}
Suppose $1<p<2$.
\begin{enumerate}
\item[(i)] There exists $\delta_1>0$, depending only on $p$, $\Omega$ and
$b$, such that $\mathcal G_\lambda$
contains exactly one nonnegative element whenever
\[
 \lambda_1(\Omega)<\lambda<
 \min\{\lambda_2(\Omega)+\delta_1,\lambda_1(B^0)\}.
\]
\item[(ii)] If $\lambda_1(B^0)$ is simple, there exists $\delta_2>0$,
depending only on $p$, $\Omega$ and $b$,
such that $\mathcal G_\lambda$ contains exactly one nonnegative element
whenever
\[
 \max\{\lambda_1(\Omega),\lambda_1(B^0)-\delta_2\}
 <\lambda<\lambda_1(B^0).
\]
\item[(iii)] Let $K$ be a compact subinterval of
$(\lambda_1(\Omega),\lambda_1(B^0))$. There exists $p_K\in(1,2)$, depending
only on $\Omega$, $b$ and $K$, such that, if $p_K<p<2$, then
$\mathcal G_\lambda$ contains exactly one nonnegative element for every
$\lambda\in K$. If, in addition, $\lambda_1(B^0)$ is simple, there exists
$p^*\in(1,2)$, depending only on $\Omega$ and $b$, such that, if
$p^*<p<2$, then $\mathcal G_\lambda$ contains exactly one nonnegative
element for every $\lambda\in(\lambda_1(\Omega),\lambda_1(B^0))$.
\item[(iv)] For every $\delta>0$ there exists $p_\delta\in(1,2)$,
depending only on $\Omega$, $b$ and $\delta$, such that, if $p_\delta<p<2$
and $\lambda_1(\Omega)<\lambda\le\lambda_1(B^0)-\delta$, then every
nontrivial nonnegative solution $u$ of \eqref{eq:pde} satisfies $u>0$ in
$\Omega$ and $\partial u/\partial\nu<0$ on $\partial\Omega$, where $\nu$
is the outward unit normal. In particular, every element of
$\mathcal G_\lambda$ is then either positive or negative in $\Omega$.
\end{enumerate}
In each of the intervals in (i)--(iii), $c$ is of class $C^1$ and
\[
 c'(\lambda)=-\frac12\int_\Omega u_\lambda^2\,dx,
\]
where $u_\lambda$ is the unique nonnegative element of
$\mathcal G_\lambda$. In particular, if $\lambda_1(B^0)\le
\lambda_2(\Omega)$, uniqueness and continuous differentiability hold
throughout $(\lambda_1(\Omega),\lambda_1(B^0))$.
\end{theorem}

Part~(iii) shows that, for a fixed weight, nonuniqueness is a genuinely
sublinear effect: as $p\uparrow2$, it can persist only near
$\lambda_1(B^0)$, and only if $\lambda_1(B^0)$ is not simple. The thresholds
$p_K$ and $p^*$ are not explicit.

By part~(i), nonuniqueness, and hence nondifferentiability, can occur
only if $\lambda_2(\Omega)<\lambda_1(B^0)$, which is also the condition under
which \cite[Theorem~1.3]{RSS} gives a second pair of solutions.

Part~(iv) applies to all nonnegative solutions, not only to ground
states. Positivity results of the same kind, also proved by continuity
arguments, are known for sign-changing weights $a$: for $-\Delta u=a(x)u^q$
with $q<1$ close to $1$, under Dirichlet and Neumann conditions
\cite[Theorems~1.3 and~1.7]{KRQU}, and for the minimizers of
$-\Delta_ru=\lambda|u|^{r-2}u+a(x)|u|^{q-2}u$ with $q<r$ close to $r$
\cite[Theorem~1.6]{KRQU21}. The restriction $\lambda\le\lambda_1(B^0)-\delta$
cannot be removed: for each fixed $p\in(1,2)$, nonnegative ground states
vanish on any given compact subset of $\Omega\setminus\overline{B^0}$ when
$\lambda$ is close to $\lambda_1(B^0)$ (Proposition~\ref{prop:deadcore-refuge};
compare \cite[Theorems~2, 5 and~8]{DHI26}), so $p_\delta\to2$ as $\delta\to0$.
By (iii), (iv) and Remark~\ref{rem:sign}, for every compact subinterval $K$
of $(\lambda_1(\Omega),\lambda_1(B^0))$ and $p$ close enough to~$2$,
$\mathcal G_\lambda=\{u_\lambda,-u_\lambda\}$ with $u_\lambda>0$ in $\Omega$ for
every $\lambda\in K$. For sublinear problems the Hopf boundary lemma may fail
\cite{IE}; flat, compactly supported and dead-core solutions are studied in
\cite{BRQ,DHI15,DHI17,DHI20,DHI26}.

The next theorem gives a geometric condition for positivity in
the refuge and a necessary condition for the existence of two
ground states with disjoint positivity sets.

\begin{theorem}\label{th:positivity}
Suppose $1<p<2$ and $\lambda\in(\lambda_1(\Omega),\lambda_1(B^0))$.
\begin{enumerate}
\item[(i)] Let $B'$ be a
connected component of $B^0$. If
\[
 \lambda\le\lambda_1(\Omega\setminus\overline{B'}),
\]
then every nontrivial nonnegative solution of \eqref{eq:pde} is positive
in $B'$ and in a neighborhood of $\overline{B'}$. In particular, if $B^0$ is
connected and $\lambda\le\lambda_1(\Omega\setminus\overline{B^0})$, every
nontrivial nonnegative solution is positive in $B^0$ and in a neighborhood
of $\overline{B^0}$.
\item[(ii)] The positivity set of every nonnegative element of
$\mathcal G_\lambda$ is connected.
\item[(iii)] If
there exist nonnegative $u,v\in\mathcal G_\lambda$ such that $uv=0$ in
$\Omega$, then
\[
 \lambda>\lambda_2(\Omega)\quad\text{and}\quad
 \lambda>\lambda_1(\Omega\setminus\overline{B'})\ \text{ for every connected
 component $B'$ of $B^0$.}
\]
In particular, if $B^0$ is connected, then
$\lambda>\max\{\lambda_2(\Omega),\lambda_1(\Omega\setminus\overline{B^0})\}$.
\end{enumerate}
\end{theorem}

In particular, if $\lambda_1(\Omega\setminus\overline{B'})\ge\lambda_1(B^0)$
for some connected component $B'$ of $B^0$ (for instance, if $B^0$ is
connected and $\lambda_1(\Omega\setminus\overline{B^0})\ge\lambda_1(B^0)$), every
nontrivial nonnegative solution is positive on $B'$ throughout the
admissible interval, and two nonnegative ground states cannot have disjoint
positivity sets.

The next theorem shows that nonnegative ground states need not be unique
for $1<p<2$, and that $c$ need not be differentiable. If $\Omega$ and the
refuge satisfy the spectral condition \eqref{eq:spectral}, some weight with
this refuge has, at some $\lambda$, two ground states with disjoint supports
and different $L^2$ norms, and hence a corner of $c$. For a connected refuge,
\eqref{eq:spectral} is also necessary for such a pair, by
Theorem~\ref{th:positivity}(iii). We do not know whether it is necessary for
nonuniqueness itself, which by Theorem~\ref{th:sub}(i) requires only
$\lambda_2(\Omega)<\lambda_1(B^0)$; for $N=1$, $\Omega=(-R,R)$ and
$B^0=(-1,1)$, the two conditions read $R>3$ and $R>2$.

\begin{theorem}\label{th:explicit-corner}
Let $N\ge1$ and $1<p<2$, and let $B^0$ be a nonempty smooth open set with
$\overline{B^0}\subset\Omega$ such that
\begin{equation}\label{eq:spectral}
 \lambda_1(\Omega\setminus\overline{B^0})<\lambda_1(B^0).
\end{equation}
Then there exist a weight $b$ satisfying~(H) with
$\operatorname{int}\{x\in\Omega:b(x)=0\}=B^0$, an open set $G$ with
$\overline{B^0}\subset G$ and $\overline G\subset\Omega$, and parameters
$\lambda_*$ and $\beta$ with
\[
 \lambda_1(\Omega)<\lambda_1(G)<\lambda_*<\beta<\lambda_1(B^0),
\]
such that the following hold.
\begin{enumerate}
\item[(i)] Problem~\eqref{eq:pde} admits two nonnegative ground states
$u_-,u_+\in\mathcal G_{\lambda_*}$ such that $u_-$ vanishes outside a compact
subset of $G$, $u_+$ vanishes in a neighborhood of $\overline G$, and
\[
 \operatorname{dist}(\operatorname{supp}u_-,\operatorname{supp}u_+)>0,
 \qquad \int_\Omega u_-^2\,dx>2\int_\Omega u_+^2\,dx.
\]
\item[(ii)] Every nonnegative ground state vanishes identically in $G$ for
$\lambda\in[\lambda_1(G),\lambda_*)$ and in $\Omega\setminus\overline G$ for
$\lambda\in(\lambda_*,\beta]$.
\item[(iii)] $c'_+(\lambda_*)<c'_-(\lambda_*)$ and
$\lambda_*>\max\{\lambda_2(\Omega),
\lambda_1(\Omega\setminus\overline G)\}$; in particular,
$\lambda_*>\lambda_1(\Omega\setminus\overline{B^0})$.
\end{enumerate}
If $B^0$ is connected, condition \eqref{eq:spectral} is also necessary for (i): if it
fails, then for no weight satisfying~(H) with this refuge and no
$\lambda\in(\lambda_1(\Omega),\lambda_1(B^0))$ are there two nonnegative
ground states $u,v$ with $uv=0$ in $\Omega$. For a general refuge, the
condition $\lambda_1(\Omega\setminus\overline{B'})<\lambda_1(B^0)$ for every
connected component $B'$ of $B^0$ is necessary in the same sense.
\end{theorem}

For $x\in\mathbb R^N$ and $r>0$, let
$B_r(x)=\{y\in\mathbb R^N:|y-x|<r\}$.

\begin{corollary}\label{cor:balls}
Let $N\ge1$, $1<p<2$ and $R>3$, and let $\Omega=B_R(0)$ and $B^0=B_1(0)$.
Then \eqref{eq:spectral} holds, and the conclusions of
Theorem~\ref{th:explicit-corner} hold with a radial weight $b$ and
$G=B_r(0)$ for some $r\in(1,R)$.
\end{corollary}

Thus $c$ may have a corner even in a radially symmetric setting; the case
$R=6$ is shown in Figure~\ref{fig:geometry}. For $N=1$, condition
\eqref{eq:spectral} reads $\pi^2/(R-1)^2<\pi^2/4$, that is, $R>3$; for
$R\le3$, by the last assertion of Theorem~\ref{th:explicit-corner}, no weight
with this refuge has two nonnegative ground states with disjoint supports.

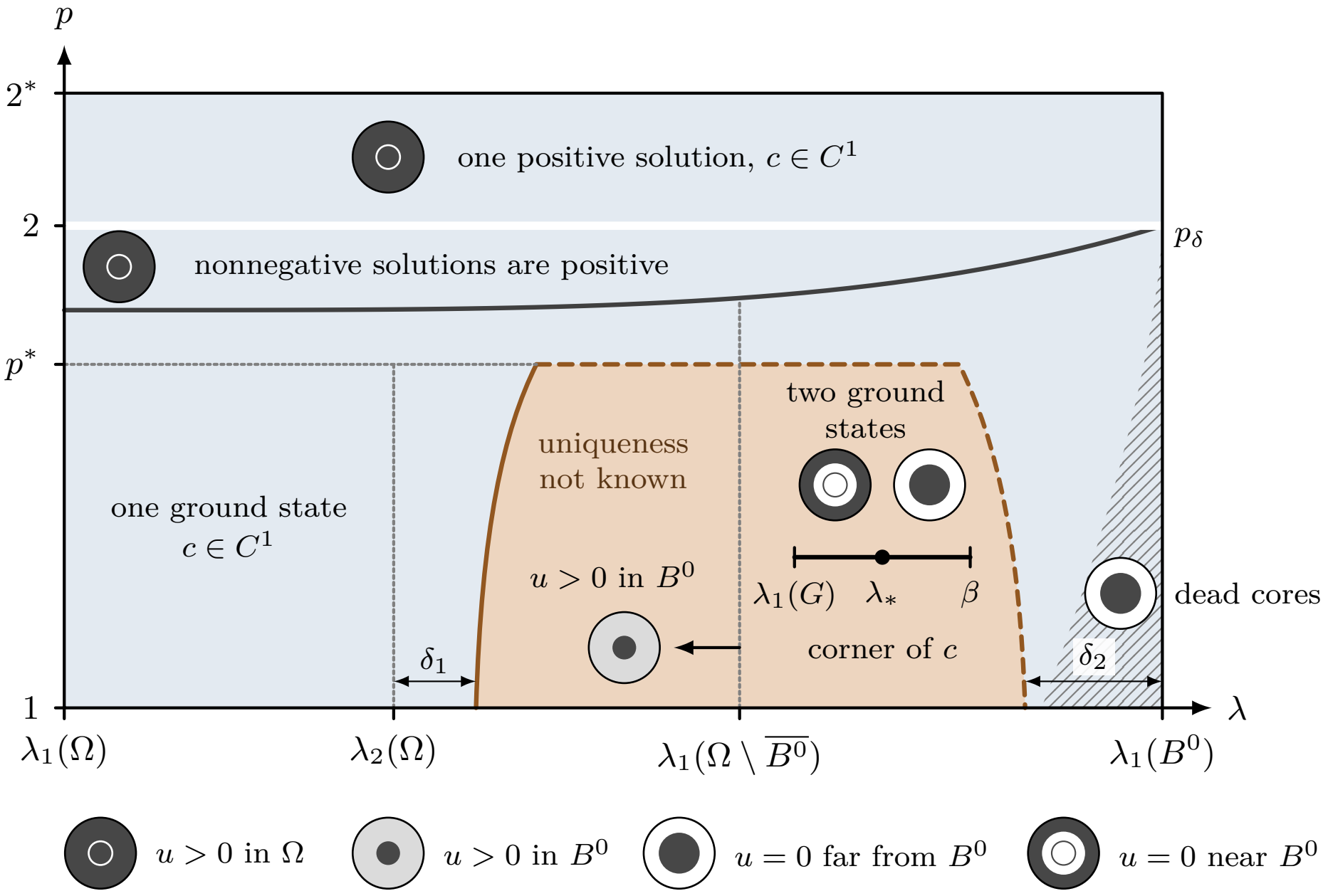
\begin{figure}[t]
\centering
\begin{tikzpicture}[x=1.02cm,y=1.12cm,font=\scriptsize,>=latex,line cap=round,line join=round]
\definecolor{mapunique}{RGB}{53,102,158}
\definecolor{mapopen}{RGB}{195,116,42}
\newcommand{\gsicon}[3]{%
\begin{scope}[shift={(#1,#2)},x=1cm,y=1cm]
\fill[white] (0,0) circle (0.33);
\ifcase#3\relax
  \fill[black!72] (0,0) circle (0.33);\draw[white,line width=.5pt] (0,0) circle (0.11);
\or
  \fill[black!14] (0,0) circle (0.33);\fill[black!72] (0,0) circle (0.11);
\or
  \fill[black!72] (0,0) circle (0.19);
\or
  \fill[black!72,even odd rule] (0,0) circle (0.33) (0,0) circle (0.2);\draw[black!72,line width=.4pt] (0,0) circle (0.11);
\fi
\draw[black,line width=.5pt] (0,0) circle (0.33);
\end{scope}}
\fill[mapunique!14] (0,0) rectangle (10,5.1);
\fill[mapopen!30] (3.75,0) .. controls (3.8,1.5) and (4.0,2.3) .. (4.3,2.85)
  -- (8.15,2.85) .. controls (8.5,2.2) and (8.7,1.35) .. (8.75,0) -- cycle;
\draw[mapopen!75!black,very thick] (3.75,0) .. controls (3.8,1.5) and (4.0,2.3) .. (4.3,2.85);
\draw[mapopen!75!black,very thick,dash pattern=on 3.5pt off 2.5pt] (4.3,2.85) -- (8.15,2.85)
  .. controls (8.5,2.2) and (8.7,1.35) .. (8.75,0);
\path[pattern=north east lines,pattern color=black!50]
  plot[domain=0:4,samples=40,variable=\t] ({10-1.1*((1-\t/4)^1.5)},\t) -- (10,4) -- (10,0) -- cycle;
\draw[black!75,very thick] plot[domain=0:10,samples=50] (\x,{3.3+0.7*(\x/10)^4});
\draw[black!50,densely dotted,thick] (0,2.85)--(4.3,2.85);
\draw[black!50,densely dotted,thick] (3,0)--(3,2.85);
\draw[black!50,densely dotted,thick] (6.15,0)--(6.15,3.36);
\draw[white,line width=2.2pt] (0,4)--(10,4);
\draw[thick] (0,0) rectangle (10,5.1);
\draw[->,thick] (10,0)--(10.45,0) node[right,font=\footnotesize] {$\lambda$};
\draw[->,thick] (0,5.1)--(0,5.5) node[above,font=\footnotesize] {$p$};
\foreach \xx/\lab in {0/{\lambda_1(\Omega)},3/{\lambda_2(\Omega)},6.15/{\lambda_1(\Omega\setminus\overline{B^0})},10/{\lambda_1(B^0)}} {
  \draw[thick] (\xx,0)--(\xx,-0.09);
  \node[below,inner sep=4pt,font=\footnotesize] at (\xx,-0.09) {$\lab$};}
\foreach \yy/\lab in {0/{1},2.85/{p^*},4/{2},5.1/{2^*}} {
  \draw[thick] (0,\yy)--(-0.08,\yy);
  \node[left,inner sep=4pt,font=\footnotesize] at (-0.08,\yy) {$\lab$};}
\draw[<->] (3,0.22)--(3.75,0.22) node[midway,above,inner sep=2pt] {$\delta_1$};
\draw[<->] (8.75,0.22)--(10,0.22) node[midway,above,inner sep=1.5pt,fill=white,fill opacity=.9,text opacity=1,yshift=1.5pt] {$\delta_2$};
\node[anchor=west,inner sep=3pt] at (10,3.9) {$p_\delta$};
\gsicon{2.95}{4.57}{0}
\node[anchor=west] at (3.45,4.57) {one positive solution, $c\in C^1$};
\node[align=center] at (1.5,1.5) {one ground state\\[1pt] $c\in C^1$};
\gsicon{0.5}{3.66}{0}
\node[anchor=west] at (1.05,3.66) {nonnegative solutions are positive};
\gsicon{9.62}{0.95}{2}
\node[anchor=west,inner sep=3pt] at (10,0.95) {dead cores};
\draw[->,thick] (6.15,0.5)--(5.55,0.5);
\gsicon{5.1}{0.5}{1}
\node at (5.0,1.1) {$u>0$ in $B^0$};
\node[align=center,text=mapopen!45!black] at (5.0,2.05) {uniqueness\\ not known};
\draw[very thick] (6.65,1.25)--(8.25,1.25);
\draw[thick] (6.65,1.17)--(6.65,1.33) (8.25,1.17)--(8.25,1.33);
\fill (7.45,1.25) circle (2pt);
\node[below,inner sep=3.5pt] at (6.65,1.17) {$\lambda_1(G)$};
\node[below,inner sep=3.5pt] at (7.45,1.17) {$\lambda_*$};
\node[below,inner sep=3.5pt] at (8.25,1.17) {$\beta$};
\gsicon{7.02}{1.85}{3}
\gsicon{7.88}{1.85}{2}
\node[align=center] at (7.3,2.48) {two ground\\ states};
\node at (7.45,0.5) {corner of $c$};
\begin{scope}[yshift=-1.35cm]
\gsicon{0.33}{0}{0}
\node[anchor=west] at (0.7,0) {$u>0$ in $\Omega$};
\gsicon{2.95}{0}{1}
\node[anchor=west] at (3.32,0) {$u>0$ in $B^0$};
\gsicon{5.6}{0}{2}
\node[anchor=west] at (5.97,0) {$u=0$ far from $B^0$};
\gsicon{9.1}{0}{3}
\node[anchor=west] at (9.47,0) {$u=0$ near $B^0$};
\end{scope}
\end{tikzpicture}
\caption{The results stated above in the $(\lambda,p)$-plane
(schematic; the thresholds are not claimed to be sharp). In the blue region
there is exactly one nonnegative ground state: Remark~\ref{rem:super} for
$p>2$ and Theorem~\ref{th:sub}(i)--(iii) for $p<2$; the dashed part of its
boundary requires $\lambda_1(B^0)$ to be simple. Above the curve $p_\delta$:
Theorem~\ref{th:sub}(iv). Arrow: Theorem~\ref{th:positivity}(i). Hatched
region: Proposition~\ref{prop:deadcore-refuge}. Segment from $\lambda_1(G)$
to $\beta$: Theorem~\ref{th:explicit-corner}, for the weight constructed
there; by
Theorem~\ref{th:positivity}(iii), two ground states with disjoint supports
can coexist only to the right of
$\lambda_1(\Omega\setminus\overline{B^0})$. In the icons, the disc is
$\Omega$, the small circle is the refuge, and the dark part is the set where
a nonnegative ground state $u$ is positive. The picture is drawn for $B^0$
connected and
$\lambda_2(\Omega)<\lambda_1(\Omega\setminus\overline{B^0})<\lambda_1(B^0)$.}
\label{fig:map}
\end{figure}

Figure~\ref{fig:map} summarizes the results stated so far in the
$(\lambda,p)$-plane.

The proof of Theorem~\ref{th:explicit-corner} rests on a criterion for
corners, Proposition~\ref{prop:gap}, which requires a gap in the $L^2$ norms
of the ground states rescaled so that $\int b|u|^p=1$, and on a two-region
principle for general weights, Proposition~\ref{prop:two-regions}: if the
ground states are confined either to a neighborhood $G$ of the refuge or to
$\Omega\setminus\overline G$, the confining region changes along a parameter
interval, and the two kinds of ground states have separated rescaled $L^2$
norms, then $c$ has a corner. The weight of Theorem~\ref{th:explicit-corner}
has a layer of strong absorption around $\partial G$.

If $\lambda_1(B^0)$ is simple, as in Corollary~\ref{cor:balls},
Theorem~\ref{th:sub}(iii) shows that this weight must depend on $p$; in our
construction, the lower bound on the height $M$ of the layer involves
$2/(2-p)$ (Lemma~\ref{lem:example-dead-core}).

Section~\ref{sec:prelim} contains the existence and compactness of ground
states, the proofs of Theorems~\ref{th:derivatives}, \ref{th:sub}
and~\ref{th:positivity} and of Remark~\ref{rem:super}, and
Proposition~\ref{prop:deadcore-refuge} on dead cores near $\lambda_1(B^0)$.
Section~\ref{sec:corner} contains Propositions~\ref{prop:gap}
and~\ref{prop:two-regions} and the proofs of Theorem~\ref{th:explicit-corner}
and Corollary~\ref{cor:balls}. Section~\ref{sec:normalized} deals with
normalized ground states, and the appendix contains a local comparison
lemma.

\section{Preliminaries and proofs of the main theorems}\label{sec:prelim}
\subsection{Nehari minimization and compactness}\label{sec:existence}
We first record the fibering identity used in Nehari minimization;
see also \cite{CFM,DHI15,DHI26,FM}.

If $u\in\mathcal N_\lambda$, its Nehari identity gives
\[
 E_\lambda(u)=\left(\frac1p-\frac12\right)
                  \int_\Omega b|u|^p
                =\frac{2-p}{2p}\int_\Omega b|u|^p.
\]
Here and in what follows, integrals without an indicated domain are
over $\Omega$.

\begin{lemma}\label{lem:fiber}
Let $\lambda\in(\lambda_1(\Omega),\lambda_1(B^0))$ and let $v\ne0$. The ray
$\{tv:t>0\}$ meets $\mathcal N_\lambda$ if and only if
\[
 \int|\nabla v|^2<\lambda\int v^2.
\]
In that case $\int b|v|^p>0$, and the intersection consists of exactly one point $t_\lambda(v)v$,
where
\[
 t_\lambda(v)=\left(
 \frac{\lambda\int v^2-\int|\nabla v|^2}
      {\int b|v|^p}\right)^{1/(p-2)}.
\]
The point is the unique global maximum point of $t\mapsto E_\lambda(tv)$
on $(0,\infty)$ when $1<p<2$ and its unique global minimum point
when $p>2$.
\end{lemma}
\begin{proof}
This is the standard analysis of the fibering maps
$t\mapsto E_\lambda(tv)$; see, e.g., \cite[Section~2]{BZ}, \cite{SW}
and, for $1<p<2$, \cite[Section~2.1]{DHI15}. The only point specific to
our setting is that $\int b|v|^p>0$ whenever
$\int|\nabla v|^2\le\lambda\int v^2$. Indeed, if $\int b|v|^p=0$, then
$v=0$ a.e.\ in $\Omega\setminus\overline{B^0}$, so $v\in H_0^1(B^0)$
because $B^0$ is smooth, and therefore
$\int|\nabla v|^2\ge\lambda_1(B^0)\int v^2>\lambda\int v^2$.
\end{proof}

\begin{lemma}\label{lem:refuge}
Let $0<\Lambda<\lambda_1(B^0)$. There exists $\delta_\Lambda>0$
such that
\[
 \int b|v|^p\ge\delta_\Lambda
\]
whenever $\lambda\le\Lambda$, $\int|\nabla v|^2=1$, and
$\int|\nabla v|^2<\lambda\int v^2$. The same holds with $p$ replaced
by $2$.
\end{lemma}
\begin{proof}
If not, there are $\lambda_n\le\Lambda$ and $v_n$ with
$\int|\nabla v_n|^2=1<\lambda_n\int v_n^2$ and $\int b|v_n|^p\to0$. A weak
limit $v$ satisfies $\int b|v|^p=0$, so $v\in H_0^1(B^0)$ (as in the proof of
Lemma~\ref{lem:fiber}), and $1\ge\int|\nabla v|^2\ge\lambda_1(B^0)\int v^2
\ge\lambda_1(B^0)/\Lambda>1$; this is
impossible. The same argument applies with the exponent $2$.
\end{proof}

\begin{lemma}\label{lem:k}
For $\lambda\in(\lambda_1(\Omega),\lambda_1(B^0))$ put
\[
 k(\lambda)=\sup\left\{\lambda\int v^2-\int|\nabla v|^2:\
 v\in H_0^1(\Omega),\ \int b|v|^p=1\right\},
\]
and denote by $\mathcal M_\lambda$ the set of maximizers of $k(\lambda)$.
\begin{enumerate}
\item[(a)] The function $k$ is finite, positive, convex and strictly
increasing on $(\lambda_1(\Omega),\lambda_1(B^0))$, and the supremum is
attained.
\item[(b)] $c(\lambda)=\frac{2-p}{2p}\,k(\lambda)^{p/(p-2)}$, and
$v\mapsto k(\lambda)^{1/(p-2)}v$ is a bijection from the set of
maximizers of $k(\lambda)$ onto $\mathcal G_\lambda$, with inverse
$u\mapsto u/(\int b|u|^p)^{1/p}$.
\item[(c)] If $\lambda_n\to\lambda$ in $(\lambda_1(\Omega),\lambda_1(B^0))$
and $v_n$ is a maximizer of $k(\lambda_n)$, then a subsequence of $(v_n)$
converges strongly in $H_0^1(\Omega)$ to a maximizer of $k(\lambda)$.
\item[(d)] $k(\lambda)\to0$ as $\lambda\downarrow\lambda_1(\Omega)$ and
$k(\lambda)\to+\infty$ as $\lambda\uparrow\lambda_1(B^0)$. More
precisely, there exist $C_0>0$ and $\delta_0>0$ such that
\[
 k(\lambda)\ge\frac{C_0}{\lambda_1(B^0)-\lambda}
 \qquad\text{for }\lambda_1(B^0)-\delta_0<\lambda<\lambda_1(B^0).
\]
\end{enumerate}
In particular, $c$ is continuous and strictly decreasing, and it maps
$(\lambda_1(\Omega),\lambda_1(B^0))$ onto $I_p$, where $I_p=(-\infty,0)$
if $p>2$ and $I_p=(0,\infty)$ if $1<p<2$.
\end{lemma}
\begin{proof}
Write $P_\lambda(v)=\lambda\int v^2-\int|\nabla v|^2$.
Parts (a) and (c) follow from the direct method. Fix $\Lambda\in(\lambda_1(\Omega),\lambda_1(B^0))$.
Lemma~\ref{lem:refuge}, applied to $v/\|\nabla v\|_2$,
bounds $\|\nabla v\|_2$ uniformly for $\lambda\le\Lambda$, $\int b|v|^p=1$ and
$P_\lambda(v)>0$; hence $k$ is finite. As a supremum of affine
functions of $\lambda$, $k$ is convex, and therefore continuous.
Hence maximizing sequences, also with $\lambda_n\to\lambda$, that
is, with $P_{\lambda_n}(v_n)\ge k(\lambda_n)-1/n$, where
$k(\lambda_n)\to k(\lambda)$, are bounded in $H_0^1(\Omega)$. Since $b$ is
bounded and the embeddings into $L^2(\Omega)$ and $L^p(\Omega)$ are compact,
weak limits satisfy the constraint and, by the weak upper semicontinuity
of $v\mapsto-\int|\nabla v|^2$, maximize; convergence of the values
$P_{\lambda_n}(v_n)$ then gives strong convergence. Testing with a first
eigenfunction of $\Omega$ gives $k>0$; and $k(\lambda')\ge P_{\lambda'}(v)=k(\lambda)
+(\lambda'-\lambda)\int v^2>k(\lambda)$ for a maximizer $v$ of $k(\lambda)$
and $\lambda'>\lambda$. Analogous constrained problems are treated in
\cite[Lemma~2.2 and (38)]{DHI15} and \cite[Lemmas~2.3 and~2.5]{KRQU21}.

For (b), let $\int b|v|^p=1$ and $P_\lambda(v)>0$. Lemma~\ref{lem:fiber}
gives $t_\lambda(v)=P_\lambda(v)^{1/(p-2)}$, and the Nehari identity gives
\[
 E_\lambda(t_\lambda(v)v)=\frac{2-p}{2p}\,t_\lambda(v)^p
 =\Gamma\bigl(P_\lambda(v)\bigr),\qquad
 \Gamma(s)=\frac{2-p}{2p}\,s^{p/(p-2)}.
\]
Every $u\in\mathcal N_\lambda$ is obtained in this way, with
$v=u/(\int b|u|^p)^{1/p}$ and $t_\lambda(v)=(\int b|u|^p)^{1/p}$; note
that $\int b|u|^p>0$ by Lemma~\ref{lem:fiber}. For $1<p<2$ and for $p>2$
alike, $\Gamma$ is continuous and strictly decreasing on $(0,\infty)$. Hence
minimizing $E_\lambda$ on $\mathcal N_\lambda$ amounts to maximizing
$P_\lambda$ under the constraint $\int b|v|^p=1$, which gives (b).

For the first limit in (d), fix $\Lambda$ as above and let $v$ be a maximizer of
$k(\lambda)$, $\lambda\le\Lambda$. Lemma~\ref{lem:refuge}, applied to
$v/\|\nabla v\|_2$, gives $\|\nabla v\|_2^2\le\delta_\Lambda^{-2/p}$, and
Poincar\'e's inequality gives
\[
 k(\lambda)=\lambda\int v^2-\int|\nabla v|^2
 \le(\lambda-\lambda_1(\Omega))\int v^2
 \le\frac{\lambda-\lambda_1(\Omega)}{\lambda_1(\Omega)}\,\delta_\Lambda^{-2/p},
\]
which tends to $0$ as $\lambda\downarrow\lambda_1(\Omega)$.

For the second limit in (d), let $B'$ be a connected component of $B^0$
with $\lambda_1(B')=\lambda_1(B^0)$, let $\varphi>0$ be the first
Dirichlet eigenfunction of $B'$ with $\int\varphi^2=1$, extended by zero,
and choose $\psi\in C_c^\infty(\Omega)$ with $\psi\ge0$ and $\psi>0$ on
$\partial B'$. For $t>0$ put $v_t=\varphi+t\psi$. Since $b$ vanishes on
$\overline{B^0}$, we have $\int b|v_t|^p=t^p\int b\psi^p$, and
$\int b\psi^p>0$. Green's formula and
$\int|\nabla\varphi|^2=\lambda_1(B^0)$ give
\[
 \lambda_1(B^0)\int v_t^2-\int|\nabla v_t|^2
 =2tc_0+t^2\left(\lambda_1(B^0)\int\psi^2-\int|\nabla\psi|^2\right),
\]
where $c_0=-\int_{\partial B'}\frac{\partial\varphi}{\partial\nu}\psi>0$
by the Hopf boundary lemma (in dimension one the boundary
integral is a sum over the two endpoints). Hence the left-hand side is at
least $tc_0$ for all sufficiently small $t>0$, and
\[
 k(\lambda)\ge\frac{P_\lambda(v_t)}{(\int b|v_t|^p)^{2/p}}
 \ge\frac{c_0}{t\,(\int b\psi^p)^{2/p}}
 -\frac{(\lambda_1(B^0)-\lambda)\int v_t^2}{t^2(\int b\psi^p)^{2/p}}.
\]
Let $t_0>0$ be such that these bounds hold and $\int v_t^2\le2$ for
$0<t\le t_0$, and put $B_\psi=(\int b\psi^p)^{2/p}$. If
$0<\lambda_1(B^0)-\lambda\le c_0t_0/4$, the choice
$t=4(\lambda_1(B^0)-\lambda)/c_0$ gives
\[
 k(\lambda)\ge\frac{tc_0-2(\lambda_1(B^0)-\lambda)}{t^2B_\psi}
 =\frac{c_0^2}{8B_\psi\,(\lambda_1(B^0)-\lambda)},
\]
which proves the second limit, with $C_0=c_0^2/(8B_\psi)$ and
$\delta_0=c_0t_0/4$.

The final assertions follow from (a), (b) and (d), since $\Gamma$ is continuous
and strictly decreasing and maps $(0,\infty)$ onto $I_p$.
\end{proof}

\begin{remark}\label{rem:rate}
By Lemma~\ref{lem:k}(b),(d), for $\lambda_1(B^0)-\delta_0<\lambda<\lambda_1(B^0)$,
\[
 \begin{aligned}
 0<c(\lambda)&\le\frac{2-p}{2p}\,C_0^{p/(p-2)}
 \bigl(\lambda_1(B^0)-\lambda\bigr)^{p/(2-p)}
 &&\text{if }1<p<2,\\
 c(\lambda)&\le-\frac{p-2}{2p}\,C_0^{p/(p-2)}
 \bigl(\lambda_1(B^0)-\lambda\bigr)^{-p/(p-2)}
 &&\text{if }p>2.
 \end{aligned}
\]
For $1<p<2$, the exponent $p/(2-p)$ is larger than~$1$, so
$c(\lambda)=o(\lambda_1(B^0)-\lambda)$. Moreover, every nonnegative
$u\in\mathcal G_\lambda$ satisfies
$\int bu^p=\frac{2p}{2-p}c(\lambda)\le C_0^{p/(p-2)}(\lambda_1(B^0)-\lambda)^{p/(2-p)}$,
so the constant $A_\lambda$ in the proof of
Proposition~\ref{prop:deadcore-refuge} is at most a constant times
$(\lambda_1(B^0)-\lambda)^{1/(2-p)}$.
\end{remark}

\begin{figure}[t]
\centering
\begin{tikzpicture}[font=\footnotesize,>=latex,line cap=round,line join=round]
\begin{scope}[x=2.75cm,y=1.25cm]
\draw[->] (0,0)--(1.13,0) node[right] {$\lambda$};
\draw[->] (0,0)--(0,2.55);
\draw[black!45,densely dashed] (1,0)--(1,2.45);
\draw[very thick,domain=0:0.868,samples=50] plot (\x,{0.35*\x/(1-\x)});
\node[below] at (0,0) {$\lambda_1(\Omega)$};
\node[below] at (1,0) {$\lambda_1(B^0)$};
\node[left] at (0.78,1.45) {$k$};
\node[below,font=\footnotesize\bfseries] at (0.5,-0.5) {(a) $k$, all $p$};
\end{scope}
\begin{scope}[xshift=4.2cm,x=2.75cm,y=1.25cm]
\draw[->] (0,0)--(1.13,0) node[right] {$\lambda$};
\draw[->] (0,0)--(0,2.55);
\draw[black!45,densely dashed] (0,0)--(0,2.45);
\draw[very thick,domain=0.185:1,samples=60] plot (\x,{0.25*((1-\x)/\x)^1.5});
\node[below] at (0,0) {$\lambda_1(\Omega)$};
\node[below] at (1,0) {$\lambda_1(B^0)$};
\node[right] at (0.36,1.0) {$c$};
\node[below,font=\footnotesize\bfseries] at (0.5,-0.5) {(b) $c$, $1<p<2$};
\end{scope}
\begin{scope}[xshift=8.4cm,yshift=3.1cm,x=2.75cm,y=1.25cm]
\draw[->] (0,0)--(1.13,0) node[right] {$\lambda$};
\draw[->] (0,-2.48)--(0,0.35);
\draw[black!45,densely dashed] (1,0)--(1,-2.45);
\draw[very thick,domain=0:0.815,samples=60] plot (\x,{-0.25*(\x/(1-\x))^1.5});
\node[above right,inner sep=2pt] at (0,0.02) {$\lambda_1(\Omega)$};
\node[above] at (1,0) {$\lambda_1(B^0)$};
\node[left] at (0.66,-1.0) {$c$};
\node[below,font=\footnotesize\bfseries] at (0.5,-2.88) {(c) $c$, $p>2$};
\end{scope}
\end{tikzpicture}
\caption{Schematic graphs of $k$ and of $c=\Gamma\circ k$ on
$(\lambda_1(\Omega),\lambda_1(B^0))$; see Lemma~\ref{lem:k} and
Remark~\ref{rem:rate}. (a) $k$ is convex and increasing, tends to $0$ at
$\lambda_1(\Omega)$ and to $+\infty$ at $\lambda_1(B^0)$. (b) For $1<p<2$,
$c$ is positive and decreases from $+\infty$ to $0$, with
$c(\lambda)=o(\lambda_1(B^0)-\lambda)$; it may have corners
(Theorem~\ref{th:explicit-corner}), which are not shown. (c) For $p>2$, $c$
is negative, of class $C^1$ and concave (by the first formula of
Proposition~\ref{prop:normalized-super}, it is an infimum of affine functions),
and it decreases from $0$ to $-\infty$.}
\label{fig:kc}
\end{figure}
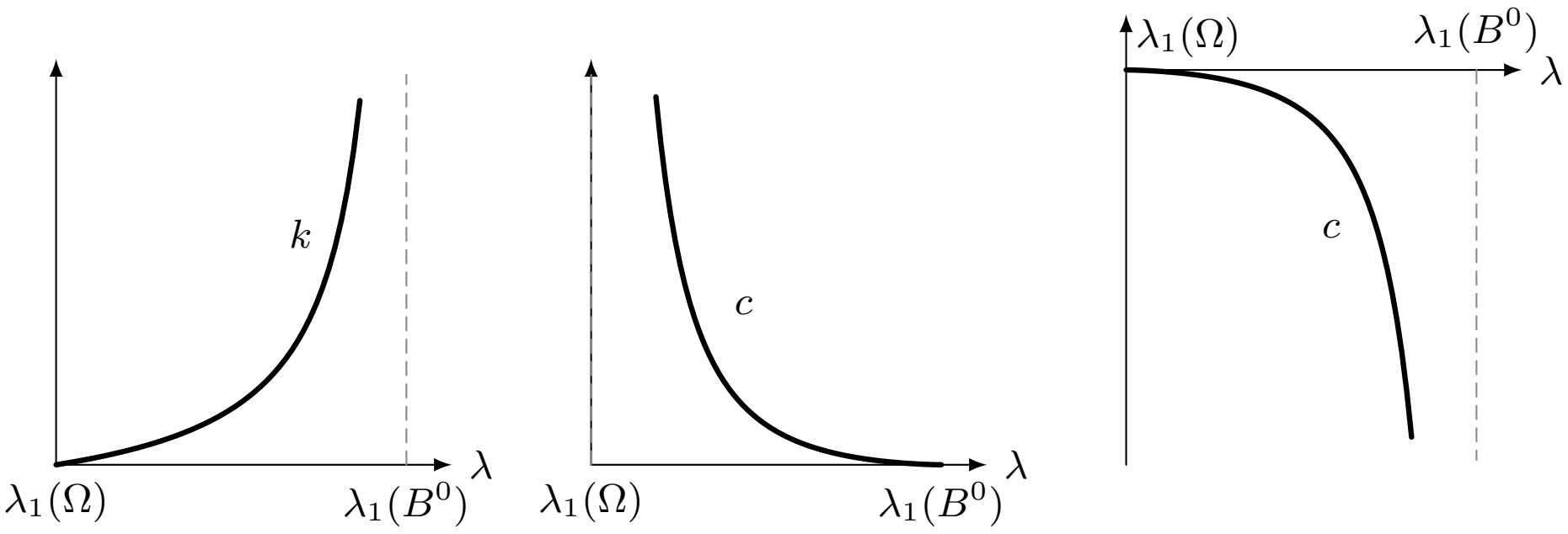

Figure~\ref{fig:kc} shows the qualitative behavior of $k$ and $c$.

For sign-changing weights $a$ and $1<p<2$, the same constrained
minimization, with the opposite sign, appears in
\cite[Lemmas~2.3 and~2.6]{KRQU21}: the minimum of
$\int|\nabla v|^2-\lambda\int v^2$ over $\{\int a|v|^p=-1\}$, the rescaling
in (b), and the characterization of the resulting solution as a minimax
along rays. With $a=-b$ that minimum equals $-k(\lambda)$.

For every $\gamma\in I_p$, with $I_p$ as in Lemma~\ref{lem:k}, the first prescribed-energy level
of \cite{RSS} is
\[
 \lambda_{1,\gamma}=\inf_{v\ne0}
 \frac{\displaystyle\int|\nabla v|^2+
 \left(\frac{2p\gamma}{2-p}\right)^{(p-2)/p}
 \left(\displaystyle\int b|v|^p\right)^{2/p}}
 {\displaystyle\int v^2}.
\]
For $\lambda\in(\lambda_1(\Omega),\lambda_1(B^0))$ and
$\int|\nabla v|^2<\lambda\int v^2$, Lemma~\ref{lem:fiber}
gives
\[
 E_\lambda(t_\lambda(v)v)<\gamma
 \quad\Longleftrightarrow\quad
 \frac{\displaystyle\int|\nabla v|^2+
 \left(\frac{2p\gamma}{2-p}\right)^{(p-2)/p}
 \left(\displaystyle\int b|v|^p\right)^{2/p}}
 {\displaystyle\int v^2}<\lambda.
\]
Consequently,
\[
 \lambda_{1,\gamma}<\lambda\quad\Longleftrightarrow\quad c(\lambda)<\gamma.
\]
By Lemma~\ref{lem:k}, $c$ is a continuous, strictly decreasing
bijection from $(\lambda_1(\Omega),\lambda_1(B^0))$ onto $I_p$. For
$\gamma\in I_p$, both $\lambda_{1,\gamma}$ and $c^{-1}(\gamma)$ are
therefore equal to the infimum of those
$\lambda\in(\lambda_1(\Omega),\lambda_1(B^0))$ with $c(\lambda)<\gamma$
(note that $\lambda_{1,\gamma}\ge\lambda_1(\Omega)$). Hence
\[
 \lambda_{1,c(\lambda)}=\lambda,
 \qquad \lambda_{1,\cdot}=c^{-1}.
\]
In particular, $\gamma\mapsto\lambda_{1,\gamma}$ is continuous,
strictly decreasing, and maps $I_p$ onto $(\lambda_1(\Omega),\lambda_1(B^0))$,
in agreement with \cite[Theorem~1.1(ii)--(iii)]{RSS}. There these
properties are proved for all the curves $\lambda_{n,\cdot}$ by a deformation
argument \cite[Propositions~3.5--3.7]{RSS}; for $n=1$ they follow directly
from the convexity of $k$, which gives, in addition, the one-sided
derivatives of Theorem~\ref{th:derivatives}.

\begin{proposition}\label{prop:compact}
For every $\lambda\in(\lambda_1(\Omega),\lambda_1(B^0))$, the set
$\mathcal G_\lambda$ is nonempty and compact in $H_0^1(\Omega)$.
Every element of $\mathcal G_\lambda$ is a nontrivial weak solution
of \eqref{eq:pde}. If $\lambda_n\to\lambda$ with
$\lambda_n,\lambda\in(\lambda_1(\Omega),\lambda_1(B^0))$
and $u_n\in\mathcal G_{\lambda_n}$, then a subsequence of $(u_n)$
converges strongly in $H_0^1(\Omega)$ to an element of
$\mathcal G_\lambda$.
\end{proposition}
\begin{proof}
By Lemma~\ref{lem:k}(a),(b), $\mathcal G_\lambda$ is nonempty.
Existence and Nehari minimization for degenerate logistic problems are
also studied in \cite{CFM,DHI26,FM}, and in the prescribed-energy
framework of \cite{RSS}, where a nonnegative solution with energy
$\gamma$ is obtained at $\lambda=\lambda_{1,\gamma}$
\cite[Theorem~1.5(v)]{RSS}.

Every $u\in\mathcal G_\lambda$ is a weak solution of \eqref{eq:pde}.
Indeed, with $J(v)=\int|\nabla v|^2-\lambda\int v^2+\int b|v|^p$, we have
$J'(u)u=(p-2)\int b|u|^p\ne0$ for $u\in\mathcal N_\lambda$, by the Nehari
identity and Lemma~\ref{lem:fiber}; hence $\mathcal N_\lambda$ is a
natural constraint for $E_\lambda$ (see, e.g., \cite[Section~2]{BZ} or
\cite{SW}).

Let $\lambda_n\to\lambda$ and $u_n\in\mathcal G_{\lambda_n}$. By
Lemma~\ref{lem:k}(b), $v_n=u_n/(\int b|u_n|^p)^{1/p}$ is a maximizer of
$k(\lambda_n)$ and $u_n=k(\lambda_n)^{1/(p-2)}v_n$. By
Lemma~\ref{lem:k}(c), a subsequence of $(v_n)$ converges strongly in
$H_0^1(\Omega)$ to a maximizer $v$ of $k(\lambda)$. Since $k$ is
continuous, the corresponding subsequence of $(u_n)$ converges to
$k(\lambda)^{1/(p-2)}v$, which belongs to $\mathcal G_\lambda$ by
Lemma~\ref{lem:k}(b). Taking $\lambda_n=\lambda$ proves the compactness
of $\mathcal G_\lambda$.
\end{proof}

\begin{lemma}\label{lem:split}
Let $1<p<2$ and $u\in\mathcal G_\lambda$, and suppose that $u=u_1+u_2$, where
$u_1,u_2\in H_0^1(\Omega)$, $u_1u_2=0$ and $\nabla u_1\cdot\nabla u_2=0$ a.e.\
in $\Omega$. Then $u_1=0$ or $u_2=0$.
\end{lemma}
\begin{proof}
By Proposition~\ref{prop:compact}, $u$ is a weak solution of \eqref{eq:pde}.
Since $uu_i=u_i^2$, $|u|^{p-2}uu_i=|u_i|^p$ and
$\nabla u\cdot\nabla u_i=|\nabla u_i|^2$ a.e., testing the equation with
$u_i$ gives
\[
 \int|\nabla u_i|^2-\lambda\int u_i^2+\int b|u_i|^p=0,\qquad i=1,2.
\]
If $u_1$ and $u_2$ were both nonzero, both would belong to
$\mathcal N_\lambda$, and, since the integrands of $E_\lambda$ split in the
same way,
\[
 c(\lambda)=E_\lambda(u)=E_\lambda(u_1)+E_\lambda(u_2)\ge2c(\lambda),
\]
which is impossible because $c(\lambda)>0$.
\end{proof}

\begin{remark}\label{rem:sign}
Every ground state has a fixed sign: if $u\in\mathcal G_\lambda$, then
either $u\ge0$ or $u\le0$ in $\Omega$. Consequently, $\mathcal G_\lambda$
consists of its nonnegative elements and their negatives, and restricting
attention to nonnegative ground states loses no generality.

Indeed, for $1<p<2$, 
this follows from Lemma~\ref{lem:split} with $u_1=u^+$ and
$u_2=-u^-$. For $p>2$, $|u|\in\mathcal
G_\lambda$, since $E_\lambda(|u|)=E_\lambda(u)$ and $|u|\in\mathcal
N_\lambda$; hence $|u|$ is a nontrivial nonnegative solution of
\eqref{eq:pde}, and, by elliptic regularity and the strong maximum principle,
$|u|>0$ in $\Omega$. Since $u$ is continuous and $\Omega$ is connected, $u$
has a fixed sign.
\end{remark}

We also record an $L^\infty$ bound that is used twice below.

\begin{lemma}\label{lem:linfty}
Let $\Lambda>0$. There exists $C_1>0$, depending only on $\Omega$ and
$\Lambda$, such that every $w\in H_0^1(\Omega)$ with $w\ge0$ and
$-\Delta w\le\Lambda w$ weakly in $\Omega$ satisfies
$\|w\|_\infty\le C_1\|w\|_2$.
\end{lemma}
\begin{proof}
For $f\in L^2(\Omega)$ let $Tf\in H_0^1(\Omega)$ be the weak solution of
$-\Delta(Tf)=\Lambda f$. By the weak maximum principle, $T$ is order
preserving. Since $Tw-w\in H_0^1(\Omega)$ and $-\Delta(Tw-w)\ge0$ weakly, we
have $w\le Tw$, and therefore $w\le T^jw$ for every $j\ge1$. For
$1<q<\infty$, $T$ maps $L^q(\Omega)$ boundedly into $W^{2,q}(\Omega)$, by
\cite[Theorem~9.15 and Lemma~9.17]{GT}; the strong solution given there
coincides with the weak one, because weak solutions in $H_0^1(\Omega)$ of
the Dirichlet problem for $-\Delta$ are unique. By the Sobolev embedding,
$T$ maps $L^q(\Omega)$ boundedly into $L^\infty(\Omega)$ if $q>N/2$, into
$L^r(\Omega)$ with $1/r=1/q-2/N$ if $q<N/2$, and into every
$L^r(\Omega)$, $r<\infty$, if $q=N/2$. Starting from $q=2$, we reach
$L^\infty(\Omega)$ after a number $j$ of steps that depends only on $N$, and
$\|w\|_\infty\le\|T^jw\|_\infty\le C_1\|w\|_2$.
\end{proof}

\subsection{Proof of Theorem~\ref{th:derivatives}}
We compare ground states at neighboring values of $\lambda$, as in
\cite[Lemma~4.1]{DHI15}, retaining the dependence on the choice of
ground state to obtain the one-sided derivatives.

Fix $\lambda\in(\lambda_1(\Omega),\lambda_1(B^0))$ and recall that
$\mathcal M_\mu$ is the set of maximizers of $k(\mu)$ (Lemma~\ref{lem:k}).
By Lemma~\ref{lem:k}(c) with $\lambda_n=\lambda$, the set
$\mathcal M_\lambda$ is compact in $H_0^1(\Omega)$, so $\int v^2$ attains
its maximum and its minimum on $\mathcal M_\lambda$. Let
$v\in\mathcal M_\lambda$ and, for small $h\ne0$,
$v_h\in\mathcal M_{\lambda+h}$. Testing the definition of $k(\lambda+h)$
with $v$ and that of $k(\lambda)$ with $v_h$, we obtain
\begin{equation}\label{eq:comparison}
 k(\lambda)+h\int v^2\le k(\lambda+h)\le k(\lambda)+h\int v_h^2.
\end{equation}
For $h>0$ these are the comparison inequalities of
\cite[Lemma~4.1]{DHI15}, written for $k=-\hat H_\lambda$ in the notation
of that paper (see Remark~\ref{rem:DHI}). Let $h_n\downarrow0$. By
Lemma~\ref{lem:k}(c), a subsequence of $(v_{h_n})$ converges strongly in
$H_0^1(\Omega)$ to some $v_*\in\mathcal M_\lambda$. Dividing
\eqref{eq:comparison} by $h_n$ and choosing $v$ with the largest $L^2$
norm, we find, along this subsequence,
\[
\begin{aligned}
 \max_{\mathcal M_\lambda}\int v^2
 &\le\liminf_n\frac{k(\lambda+h_n)-k(\lambda)}{h_n}
 \le\limsup_n\frac{k(\lambda+h_n)-k(\lambda)}{h_n}\\
 &\le\int v_*^2\le\max_{\mathcal M_\lambda}\int v^2.
\end{aligned}
\]
Since every sequence $h_n\downarrow0$ has such a subsequence,
$k'_+(\lambda)=\max_{\mathcal M_\lambda}\int v^2$. For $h<0$, division by
$h$ reverses the inequalities in \eqref{eq:comparison}, and the same
argument, with $v$ of smallest $L^2$ norm, gives
$k'_-(\lambda)=\min_{\mathcal M_\lambda}\int v^2$. These formulas are an
instance of Danskin's theorem on the one-sided derivatives of a maximum of
functions over a compact set~\cite{Danskin}; we have included the short
argument for completeness.

By Lemma~\ref{lem:k}(b), $c=\Gamma\circ k$ with
$\Gamma(t)=\frac{2-p}{2p}t^{p/(p-2)}$ and $\Gamma'(t)=-\frac12t^{2/(p-2)}<0$ for
$t>0$. Moreover, $v\mapsto u=k(\lambda)^{1/(p-2)}v$ maps
$\mathcal M_\lambda$ onto $\mathcal G_\lambda$, and
$\int u^2=k(\lambda)^{2/(p-2)}\int v^2$. Since $\Gamma$ is smooth and $k$ has
one-sided derivatives,
\[
 c'_\pm(\lambda)=\Gamma'(k(\lambda))\,k'_\pm(\lambda)
 =-\frac12\,k(\lambda)^{2/(p-2)}k'_\pm(\lambda),
\]
which is \eqref{eq:one-sided}, and \eqref{eq:criterion} follows. Since
the maximum in \eqref{eq:one-sided} is not smaller than the minimum and
both are positive, $c'_+(\lambda)\le c'_-(\lambda)<0$; in particular, $c$
is strictly decreasing. Finally, $k$ is convex, hence locally Lipschitz
and differentiable outside a countable set. Since $\Gamma$ is smooth with
$\Gamma'\ne0$, the same holds for $c$, and the differentiability points of $c$
are exactly those of $k$. This completes the proof.\hfill\qedsymbol

By the inverse identity in Subsection~\ref{sec:existence} and
\eqref{eq:one-sided}, $\lambda_{1,\cdot}$ is differentiable at
$c(\lambda)$ if and only if $c$ is differentiable at $\lambda$.
In particular, the construction in Subsection~\ref{sec:example}
also gives a corner on the first prescribed-energy curve.

\begin{remark}\label{rem:DHI}
Corollaries~4.2 and~4.3 of D\'iaz--Hern\'andez--Il'yasov
\cite{DHI15} assert differentiability of the normalized minimum and
the minimum energy in the sublinear case, on the whole half-line
$(\lambda_1(\Omega),+\infty)$. In their notation, with $q=b$ and
$\alpha=p-1$, the normalized minimum is
$\hat H_\lambda=\min\{H_\lambda(w):A(w)=1\}=-k(\lambda)$, where
$H_\lambda(w)=\int|\nabla w|^2-\lambda\int w^2$ and
$A(w)=\int b|w|^p$. Their comparison inequalities
\cite[Lemma~4.1]{DHI15} are \eqref{eq:comparison} with $h>0$, and
they are one-sided. Passing to the limit requires $\int v_h^2\to\int v^2$
for the chosen maximizers, whereas compactness only gives convergence of
$v_h$, along subsequences, to some maximizer at $\lambda$. Hence these
inequalities
do not imply differentiability when ground states have different $L^2$
norms; they yield only one-sided derivatives, which in our notation
are given by \eqref{eq:one-sided}. The assumptions of
\cite{DHI15} require only that the coefficient be nonnegative, not
identically zero, and satisfy an integrability condition, namely
$q\in L^{2^*/(2^*-(1+\alpha))}(\Omega)$ if $N\ge3$ and $q\in L^r(\Omega)$ for
some $r>1$ if $N=1,2$ \cite[(5)--(6)]{DHI15}. The weight
$b_M$ of Subsection~\ref{sec:example} is continuous (indeed Lipschitz),
so it satisfies them, and nonnegative elements of $\mathcal G_\lambda$
are ground states in the sense of \cite{DHI15}. Theorem~\ref{th:explicit-corner} provides a weight satisfying
their hypotheses and two ground states with different $L^2$ norms.
Thus the differentiability assertions in those corollaries do not hold
in the stated generality; the one-sided formulas are given by
\eqref{eq:one-sided}.

We also note that, for weights vanishing on an open set $B^0$, the
minimization used in Sections~2 and~4 of \cite{DHI15} degenerates for
$\lambda>\lambda_1(B^0)$. Indeed, if $v\in H_0^1(B^0)$ satisfies
$H_\lambda(v)<0$ and $\psi\in H_0^1(\Omega)$ satisfies $A(\psi)=1$ and
has support disjoint from $\overline{B^0}$, then $A(sv+\psi)=1$ and
$H_\lambda(sv+\psi)=s^2H_\lambda(v)+H_\lambda(\psi)\to-\infty$ as
$s\to\infty$. This is why our parameter range stops at $\lambda_1(B^0)$.
\end{remark}

\subsection[The superlinear case]{The superlinear case}\label{sec:super}
Suppose $p>2$, and let $u,v\in\mathcal G_\lambda$ be nonnegative. By
Proposition~\ref{prop:compact}, they are weak solutions of \eqref{eq:pde},
and elliptic regularity and the strong maximum principle give $u,v>0$ in
$\Omega$. Hence $u=v$ by the uniqueness of positive solutions recalled in
Remark~\ref{rem:super}. Since $|u|\in\mathcal G_\lambda$ for every
$u\in\mathcal G_\lambda$, a nonnegative ground state exists; we denote it
by $u_\lambda$.

If $(\lambda_n)$ converges to $\lambda$, the compactness statement
in Proposition~\ref{prop:compact} shows that any sequence of
nonnegative ground states at $\lambda_n$ has a subsequence
converging to a nonnegative ground state at $\lambda$. By uniqueness, that limit is $u_\lambda$; consequently
the entire sequence converges to $u_\lambda$. In particular,
$\int u_{\lambda_n}^2\to\int u_\lambda^2$. The absolute value of
any ground state is also a nonnegative ground state, so all
ground states at $\lambda$ have the same $L^2$ norm.
Theorem~\ref{th:derivatives} now gives the asserted formula for
$c'(\lambda)$, and its continuity follows from the convergence
of the nonnegative ground states.\hfill\qedsymbol

\subsection[Proof of Theorem~\ref{th:sub} and dead cores near \texorpdfstring{$\lambda_1(B^0)$}{lambda1(B0)}]{Proof of Theorem~\ref{th:sub} and dead cores near $\lambda_1(B^0)$}
The sublinear Nehari framework is discussed in \cite{DHI15,DHI26}.
The asymptotic behavior near $\lambda_1(B^0)$ for a connected refuge
is studied in \cite[Theorem~5]{DHI26}; without connectedness, the
convergence of the normalized solutions on all the curves
$\lambda_{n,\cdot}$ to eigenfunctions of $B^0$ is proved in
\cite[Theorem~1.1(v)]{RSS}. We use H\"older's inequality
to prove uniqueness near both spectral values in Theorem~\ref{th:sub},
and for $p$ close to~$2$.

Fix $\lambda\in(\lambda_1(\Omega),\lambda_1(B^0))$ and suppose that
$u_1,u_2\in\mathcal G_\lambda$ are nonnegative and distinct.
By Lemmas~\ref{lem:fiber} and~\ref{lem:k}, the rays through $u_1,u_2$ maximize
\[
 \frac{\lambda\int w^2-\int|\nabla w|^2}
 {(\int b|w|^p)^{2/p}}
\]
among functions for which the numerator is positive. Since the
maximum equals $k(\lambda)>0$, for every $w\in H_0^1(\Omega)$,
\begin{equation}\label{eq:basic}
 \int|\nabla w|^2-\lambda\int w^2
 +k(\lambda)\left(\int b|w|^p\right)^{2/p}\ge0.
\end{equation}
Indeed, if the numerator is nonpositive, the inequality is immediate.
Otherwise, $\int b|w|^p>0$ by Lemma~\ref{lem:fiber}, and the inequality
follows from the definition of $k(\lambda)$. Equality holds for every
positive multiple of either $u_1$ or $u_2$.

Let $\varphi_1>0$ be a first Dirichlet eigenfunction of $\Omega$.
By rescaling $u_1,u_2$, we obtain $v_1,v_2$ such that
\[
 \int v_1\varphi_1=\int v_2\varphi_1=1.
\]
Set $z=v_1-v_2$. Then $\int z\varphi_1=0$, and $z\ne0$
because distinct points of $\mathcal N_\lambda$ lie on distinct rays, by
Lemma~\ref{lem:fiber}. For $t\in[0,1]$, set $v_t=v_2+tz$ and
\[
 g(t)=\int|\nabla v_t|^2-\lambda\int v_t^2
 +k(\lambda)\left(\int bv_t^p\right)^{2/p}.
\]
By \eqref{eq:basic}, $g\ge0$ and $g(0)=g(1)=0$. For $0<t<1$,
$v_t\ge\min\{t,1-t\}|z|$ and $\int bv_t^p>0$. Thus we may
differentiate twice under the integral, since locally in $(0,1)$
the integrands and their derivatives are bounded by a constant times
$b(v_1+v_2)^p$. We set $v_t^{p-2}z^2=0$ where $v_t=0$.
Differentiating and discarding a nonnegative term gives
\begin{align*}
 g''(t)\ge{}&2\int|\nabla z|^2-2\lambda\int z^2\\
 &+2(p-1)k(\lambda)\left(\int bv_t^p\right)^{(2-p)/p}
 \int bv_t^{p-2}z^2.
\end{align*}
By H\"older's inequality,
\begin{align*}
 \int b|z|^p
 &=\int (bv_t^{p-2}z^2)^{p/2}(bv_t^p)^{(2-p)/2}\\
 &\le\left(\int bv_t^{p-2}z^2\right)^{p/2}
 \left(\int bv_t^p\right)^{(2-p)/2}.
\end{align*}
Consequently,
\[
 g''(t)\ge2\left[\int|\nabla z|^2-\lambda\int z^2
 +(p-1)k(\lambda)\left(\int b|z|^p\right)^{2/p}\right].
\]
Since $g(0)=g(1)=0$ and $g\ge0$, the expression in brackets
cannot be positive; otherwise $g$ would be strictly convex.
Dividing by $\int z^2$ and replacing $z$ by $z/\|z\|_2$, we
conclude that whenever uniqueness fails there exists
$z\in H_0^1(\Omega)$ satisfying
\begin{equation}\label{eq:mult-bound}
 \int z\varphi_1=0,\qquad \int z^2=1,\qquad
 \int|\nabla z|^2+(p-1)k(\lambda)
 \left(\int b|z|^p\right)^{2/p}\le\lambda.
\end{equation}

\begin{remark}
In other words, $\mathcal G_\lambda$ contains exactly one nonnegative
element whenever $\lambda<\mu(\lambda)$, where
\[
 \mu(\lambda)=\inf\left\{\int|\nabla z|^2+(p-1)k(\lambda)
 \left(\int b|z|^p\right)^{2/p}:\ \int z^2=1,\ \int z\varphi_1=0\right\}.
\]
Since $\mu(\lambda)\ge\lambda_2(\Omega)$, this criterion contains the case
$\lambda<\lambda_2(\Omega)$. Parts (i), (ii) and (iii) of Theorem~\ref{th:sub}
are proved below by showing that $\lambda<\mu(\lambda)$ in the
corresponding intervals.
\end{remark}

\smallskip
\noindent\textit{Proof of (i).}
By the variational characterization of $\lambda_2(\Omega)$,
$\int|\nabla z|^2\ge\lambda_2(\Omega)$. Hence uniqueness holds
if $\lambda<\lambda_2(\Omega)$. Suppose $\lambda_2(\Omega)<
\lambda_1(B^0)$ and that there is a sequence
$\lambda_n\ge\lambda_2(\Omega)$ converging to $\lambda_2(\Omega)$
at which uniqueness fails. Let $z_n$ satisfy \eqref{eq:mult-bound}
with $\lambda=\lambda_n$. Since $k$ is positive and continuous,
\[
 \lambda_2(\Omega)\le\int|\nabla z_n|^2\le\lambda_n,
 \qquad \int b|z_n|^p\longrightarrow0.
\]
Passing to a subsequence, $z_n\rightharpoonup z$ in $H_0^1(\Omega)$
and $z_n\to z$ in $L^2(\Omega)$ and $L^p(\Omega)$. Thus
$\int z^2=1$ and $z\in H_0^1(B^0)$. It follows that
\[
 \lambda_1(B^0)\le\int|\nabla z|^2
 \le\liminf_n\int|\nabla z_n|^2=\lambda_2(\Omega),
\]
a contradiction. This proves (i), including the case
$\lambda_1(B^0)\le\lambda_2(\Omega)$.

\smallskip
\noindent\textit{Proof of (ii).}
By Lemma~\ref{lem:k}(d), $k(\lambda)\to+\infty$ as
$\lambda\uparrow\lambda_1(B^0)$. Suppose there exists a sequence
$\lambda_n\uparrow\lambda_1(B^0)$ at which uniqueness fails.
Taking $z_n$ as in \eqref{eq:mult-bound}, we obtain
\[
 \int|\nabla z_n|^2\le\lambda_n,\qquad
 \int b|z_n|^p\longrightarrow0.
\]
By compactness, up to a subsequence, $z_n\rightharpoonup z$ in
$H_0^1(\Omega)$ and $z_n\to z$ in $L^2(\Omega)$ and $L^p(\Omega)$.
Thus $z\in H_0^1(B^0)$, $\int z^2=1$, $\int z\varphi_1=0$,
and
\[
 \lambda_1(B^0)\le\int|\nabla z|^2
 \le\liminf_n\int|\nabla z_n|^2\le\lambda_1(B^0).
\]
Consequently, $z$ is a first Dirichlet eigenfunction of $B^0$.
Since $\lambda_1(B^0)$ is simple, $z$ has a fixed sign, which
contradicts $\int z\varphi_1=0$. This proves (ii).

\smallskip
\noindent\textit{Proof of (iii).}
Throughout this proof $\Omega$ and $b$ are fixed, and we write $k_p$ for the
function $k$ of Lemma~\ref{lem:k}, to indicate its dependence on
$p\in(1,2)$. As in that lemma, $P_\lambda(v)=\lambda\int v^2-\int|\nabla v|^2$.
For $\lambda\in(\lambda_1(\Omega),\lambda_1(B^0))$ we put
\[
 k_2(\lambda)=\sup\left\{P_\lambda(v):\ v\in H_0^1(\Omega),\ \int bv^2=1\right\}.
\]
We first establish four auxiliary facts.

\smallskip
\noindent(F1) \textit{$k_2(\lambda)$ is finite, and the quadratic form
\begin{equation}
 q_\lambda(w)=\int|\nabla w|^2-\lambda\int w^2+k_2(\lambda)\int bw^2
\end{equation}
is nonnegative on $H_0^1(\Omega)$. If $z\ne0$ and $q_\lambda(z)=0$, then
$z$ does not change sign in $\Omega$.}

If $\int bv^2=1$ and $P_\lambda(v)>0$, then
Lemma~\ref{lem:refuge} with the exponent $2$, applied to $v/\|\nabla v\|_2$
with $\Lambda=\lambda$, gives $\|\nabla v\|_2^2\le\delta_\lambda^{-1}$, so
$P_\lambda(v)\le\lambda\int v^2\le\lambda\,\delta_\lambda^{-1}/\lambda_1(\Omega)$.
Hence $k_2(\lambda)<\infty$. If $\int bw^2>0$, then $q_\lambda(w)\ge0$ by the
definition of $k_2(\lambda)$, applied to $w/(\int bw^2)^{1/2}$. If
$\int bw^2=0$, then $w\in H_0^1(B^0)$, as in the proof of
Lemma~\ref{lem:fiber}, so $\int|\nabla w|^2\ge\lambda_1(B^0)\int w^2\ge
\lambda\int w^2$ and again $q_\lambda(w)\ge0$. Finally, if $z\ne0$ and
$q_\lambda(z)=0$, then $z$ and $|z|$ minimize the nonnegative form
$q_\lambda$. Hence both are weak solutions of
$-\Delta w+k_2(\lambda)bw=\lambda w$. In particular,
$-\Delta|z|+k_2(\lambda)b|z|=\lambda|z|\ge0$, and the strong maximum
principle (see, e.g., \cite[Theorem~8.19]{GT}) gives $|z|>0$ in $\Omega$.
Since $z$ is continuous by elliptic regularity and $\Omega$ is connected,
$z$ has a fixed sign.

\smallskip
\noindent(F2) \textit{If $p_n\in(1,2)$, $p_n\to2$ and $z_n\to z$ in
$L^2(\Omega)$, then $\int b|z_n|^{p_n}\to\int bz^2$.}

For $1<s<2$ and $a,a'\in\mathbb R$, the mean value theorem gives
$\bigl||a|^s-|a'|^s\bigr|\le s|a-a'|(|a|+|a'|)^{s-1}\le2|a-a'|(1+|a|+|a'|)$.
Therefore
\[
 \left|\int b|z_n|^{p_n}-\int b|z|^{p_n}\right|
 \le2\|b\|_\infty\,\|z_n-z\|_2\,\bigl\|1+|z_n|+|z|\bigr\|_2
 \longrightarrow0,
\]
and $\int b|z|^{p_n}\to\int bz^2$ by dominated convergence, since
$b|z|^{p_n}\le b(1+z^2)$.

\smallskip
\noindent(F3) \textit{If $p_n\in(1,2)$, $p_n\to2$ and
$\lambda_n\to\lambda\in(\lambda_1(\Omega),\lambda_1(B^0))$, then
$\liminf_nk_{p_n}(\lambda_n)\ge k_2(\lambda)$.}

Let $\int bv^2=1$. By (F2), $\int b|v|^{p_n}\to1$. For large $n$,
testing the definition of $k_{p_n}(\lambda_n)$ with
$v/(\int b|v|^{p_n})^{1/p_n}$ gives
\[
 k_{p_n}(\lambda_n)\ge
 \frac{P_{\lambda_n}(v)}{(\int b|v|^{p_n})^{2/p_n}}
 \longrightarrow P_\lambda(v).
\]
Taking the supremum over $v$ proves (F3).

\smallskip
\noindent(F4) \textit{For every $L>0$ there exists $\delta_L>0$ such that
$k_p(\lambda)>L$ whenever $3/2\le p<2$ and
$\lambda_1(B^0)-\delta_L<\lambda<\lambda_1(B^0)$.}

Let $\varphi$, $\psi$ and $c_0$ be as in the proof of the second limit in
Lemma~\ref{lem:k}(d); they do not depend on $p$ or $\lambda$. That proof
gives $t_0>0$ such that, for $0<t\le t_0$, $1<p<2$ and
$\lambda<\lambda_1(B^0)$,
\[
 k_p(\lambda)\ge\frac{c_0}{t\,(\int b\psi^p)^{2/p}}
 -\frac{(\lambda_1(B^0)-\lambda)\int(\varphi+t\psi)^2}{t^2(\int b\psi^p)^{2/p}}.
\]
Since $p\mapsto\int b\psi^p$ is continuous and positive on $[3/2,2]$, there
are constants $0<m_1\le m_2$ such that
$m_1\le(\int b\psi^p)^{2/p}\le m_2$ for $p\in[3/2,2]$. We fix
$t\in(0,t_0]$ with $c_0>2Ltm_2$, and then $\delta_L>0$ with
$\delta_L\int(\varphi+t\psi)^2<Lt^2m_1$.

\smallskip
We now prove the first assertion of (iii). Suppose that it fails for some
compact interval $K$. Then there exist $p_n\in(1,2)$ with $p_n\to2$ and
$\lambda_n\in K$ such that, for the power $p_n$, the set
$\mathcal G_{\lambda_n}$ contains two distinct nonnegative elements. By
\eqref{eq:mult-bound}, there exist $z_n\in H_0^1(\Omega)$ with
\begin{equation}\label{eq:zn}
 \begin{gathered}
 \int z_n\varphi_1=0,\qquad \int z_n^2=1,\\
 \int|\nabla z_n|^2+(p_n-1)k_{p_n}(\lambda_n)
 \left(\int b|z_n|^{p_n}\right)^{2/p_n}\le\lambda_n.
 \end{gathered}
\end{equation}
In particular, $\int|\nabla z_n|^2\le\lambda_1(B^0)$. Passing to a
subsequence, $\lambda_n\to\lambda\in K$, $z_n\rightharpoonup z$ in
$H_0^1(\Omega)$ and $z_n\to z$ in $L^2(\Omega)$. Then $\int z\varphi_1=0$,
$\int z^2=1$, and $(\int b|z_n|^{p_n})^{2/p_n}\to\int bz^2$ by (F2). By
(F3) and weak lower semicontinuity, letting $n\to\infty$ in \eqref{eq:zn}
gives
\[
 \int|\nabla z|^2+k_2(\lambda)\int bz^2\le\lambda,
\]
that is, $q_\lambda(z)\le0$. By (F1), $q_\lambda(z)=0$ and $z$ has a
fixed sign. Since $\varphi_1>0$ and $z\ne0$, this contradicts
$\int z\varphi_1=0$.

Assume now that $\lambda_1(B^0)$ is simple. We claim that there exist
$p_0\in[3/2,2)$ and $\delta>0$ such that $\mathcal G_\lambda$ contains
exactly one nonnegative element whenever $p_0<p<2$ and
$\lambda_1(B^0)-\delta<\lambda<\lambda_1(B^0)$. Otherwise, there exist
$p_n\in[3/2,2)$ and $\lambda_n<\lambda_1(B^0)$ with $p_n\to2$ and
$\lambda_n\to\lambda_1(B^0)$, and functions $z_n$ satisfying
\eqref{eq:zn}. By (F4), $k_{p_n}(\lambda_n)\to\infty$. Since
$p_n-1\ge1/2$, \eqref{eq:zn} gives $\int b|z_n|^{p_n}\to0$. Passing to a
subsequence, $z_n\rightharpoonup z$ in $H_0^1(\Omega)$ and $z_n\to z$ in
$L^2(\Omega)$, and (F2) gives $\int bz^2=0$. As in the proof of (ii),
$z\in H_0^1(B^0)$ is a first Dirichlet eigenfunction of $B^0$ with
$\int z\varphi_1=0$, which is impossible because $\lambda_1(B^0)$ is
simple.

Finally, let $K=[\lambda_2(\Omega),\lambda_1(B^0)-\delta]$. Put
$p^*=p_0$ if $K$ is empty and $p^*=\max\{p_0,p_K\}$ otherwise. By the
proof of (i), uniqueness holds for every $p\in(1,2)$ when
$\lambda<\lambda_2(\Omega)$. Together with the claim and the first
assertion of (iii), this proves the second assertion of (iii).

\smallskip
\noindent\textit{Proof of (iv).}
Recall that nonnegative solutions of \eqref{eq:pde} belong to
$C^1(\overline\Omega)$, by elliptic regularity. Suppose that (iv) fails for
some $\delta>0$. Then there exist $p_n\in(1,2)$ with $p_n\to2$,
$\lambda_n\in(\lambda_1(\Omega),\lambda_1(B^0)-\delta]$, and nontrivial
nonnegative solutions $u_n$ of \eqref{eq:pde} with $p=p_n$ and
$\lambda=\lambda_n$, such that, for each $n$, either $u_n$ vanishes at some
point of $\Omega$ or $\partial u_n/\partial\nu\ge0$ at some point of
$\partial\Omega$. Passing to a subsequence, $\lambda_n\to\lambda\in
[\lambda_1(\Omega),\lambda_1(B^0)-\delta]$. Put $w_n=u_n/\|u_n\|_2$ and
$\theta_n=\|u_n\|_2^{p_n-2}$. Then $w_n\ge0$, $\int w_n^2=1$ and
\begin{equation}\label{eq:wn}
 -\Delta w_n=\lambda_nw_n-\theta_nb\,w_n^{p_n-1}\quad\text{in }\Omega.
\end{equation}
Testing \eqref{eq:wn} with $w_n$ gives
$\int|\nabla w_n|^2+\theta_n\int bw_n^{p_n}=\lambda_n$. Hence
$\int|\nabla w_n|^2\le\lambda_1(B^0)$, and, passing to a subsequence,
$w_n\rightharpoonup w$ in $H_0^1(\Omega)$ and $w_n\to w$ in $L^2(\Omega)$.
By (F2), $\int bw_n^{p_n}\to\int bw^2$. If $\int bw^2=0$, then
$w\in H_0^1(B^0)$, as in the proof of Lemma~\ref{lem:fiber}, and
\[
 \lambda_1(B^0)\le\int|\nabla w|^2\le\liminf_n\int|\nabla w_n|^2
 \le\lambda\le\lambda_1(B^0)-\delta,
\]
which is impossible. Hence $\int bw^2>0$, the sequence $(\theta_n)$ is
bounded, and, passing to a subsequence, $\theta_n\to\theta\ge0$.

Since $w_n\ge0$, we have $-\Delta w_n\le\lambda_1(B^0)w_n$. By
Lemma~\ref{lem:linfty} with $\Lambda=\lambda_1(B^0)$,
$\|w_n\|_\infty\le C_1\|w_n\|_2=C_1$.
Since $w_n^{p_n-1}\le1+w_n$, the right-hand sides of \eqref{eq:wn} are
bounded in $L^\infty(\Omega)$. By the $L^q$ estimates
\cite[Theorem~9.15 and Lemma~9.17]{GT}, $(w_n)$ is bounded in
$W^{2,q}(\Omega)$ for every $q<\infty$ (the strong solution given by
\cite[Theorem~9.15]{GT} coincides with $w_n$, because weak solutions in
$H_0^1(\Omega)$ of the Dirichlet problem for $-\Delta$ are unique), and hence, taking $q>N$, in
$C^{1,\gamma}(\overline\Omega)$ for some $\gamma\in(0,1)$. By the
Arzel\`a--Ascoli theorem, a further subsequence converges to $w$ in
$C^1(\overline\Omega)$. Since $\sup_{0\le s\le C_1}|s^{p_n-1}-s|\to0$, we
have $w_n^{p_n-1}\to w$ uniformly in $\Omega$, and passing to the limit in
the weak form of \eqref{eq:wn} gives
\[
 -\Delta w+\theta bw=\lambda w,\qquad w\ge0,\qquad \int w^2=1,
\]
with $w\in W^{2,q}(\Omega)$ for every $q<\infty$. Since
$-\Delta w+\theta bw=\lambda w\ge0$ and $\theta b\ge0$, the strong maximum
principle \cite[Theorem~9.6]{GT} gives $w>0$ in $\Omega$. The Hopf
boundary lemma, whose proof in \cite[Lemma~3.4]{GT} applies to strong
solutions once \cite[Theorem~9.1]{GT} is used in place of the classical
weak maximum principle, gives $\partial w/\partial\nu<0$ on $\partial\Omega$.
Since $w\in C^1(\overline\Omega)$ and $\partial\Omega$ is compact, there
exists $c>0$ such that $w\ge2c\,d$ in $\Omega$, where
$d=\operatorname{dist}(\cdot,\partial\Omega)$.

Let $x\in\Omega$ and let $y\in\partial\Omega$ satisfy $|x-y|=d(x)$. The
segment from $x$ to $y$ lies in $\overline{B_{d(x)}(x)}\subset
\overline\Omega$, and $w_n-w$ vanishes at $y$. Hence
$|w_n(x)-w(x)|\le\|\nabla(w_n-w)\|_\infty\,d(x)$, and therefore
$w_n\ge c\,d>0$ in $\Omega$ for all large $n$. Moreover,
$\partial w_n/\partial\nu\to\partial w/\partial\nu$ uniformly on
$\partial\Omega$, so $\partial w_n/\partial\nu<0$ on $\partial\Omega$ for
all large $n$. Since $u_n$ is a positive multiple of $w_n$, this
contradicts the choice of $u_n$.

Finally, let $u\in\mathcal G_\lambda$, with $p$ and $\lambda$ as in (iv).
By Remark~\ref{rem:sign}, $u=\pm|u|$, and $|u|$ is a nonnegative ground
state, hence a nontrivial nonnegative solution of \eqref{eq:pde}. Thus
$|u|>0$ in $\Omega$. This proves (iv).

In each uniqueness interval of (i)--(iii), the absolute value of any ground state
is the unique nonnegative ground state. Theorem~\ref{th:derivatives}
therefore gives the formula for $c'$. Proposition~\ref{prop:compact}
and uniqueness imply that the nonnegative ground state depends
continuously on $\lambda$ in $H_0^1(\Omega)$, so $c'$ is continuous
there.\hfill\qedsymbol

\begin{proposition}\label{prop:deadcore-refuge}
Let $1<p<2$, and let $F$ be a compact subset of
$\Omega\setminus\overline{B^0}$. There exists $\delta>0$ such that every
nonnegative element of $\mathcal G_\lambda$ vanishes identically on $F$
whenever $\lambda_1(B^0)-\delta<\lambda<\lambda_1(B^0)$.
\end{proposition}
\begin{proof}
Choose $\rho>0$ such that the set $F_\rho$ of points at distance at most
$2\rho$ from $F$ is contained in $\Omega\setminus\overline{B^0}$, and let
$q_F=\min_{F_\rho}b>0$. Let $u$ be a nonnegative element of
$\mathcal G_\lambda$. By the Nehari identity and Lemma~\ref{lem:k}(b),
\[
 \int bu^p=\frac{2p}{2-p}\,c(\lambda)=k(\lambda)^{p/(p-2)},
\]
which tends to $0$ as $\lambda\uparrow\lambda_1(B^0)$ by
Lemma~\ref{lem:k}(d), since $p/(p-2)<0$.

Since $u\ge0$, we have $-\Delta u\le\lambda u\le\lambda_1(B^0)u$. Let
$y\in F$. For $N\ge3$, the local maximum principle for subsolutions
\cite[Theorem~8.17]{GT}, applied with the exponent $p>1$, gives
\[
 \sup_{B_\rho(y)}u\le C_2\rho^{-N/p}\|u\|_{L^p(B_{2\rho}(y))}
 \le C_2\rho^{-N/p}q_F^{-1/p}\left(\int bu^p\right)^{1/p}
 =:A_\lambda,
\]
where $C_2$ depends only on $N$, $p$ and $\lambda_1(B^0)\rho^2$. For
$N=1,2$, we apply the same estimate in three variables to the
function $(x_1,x_2,x_3)\mapsto u(x_1,\dots,x_N)$, which changes only the constant. Note that
$A_\lambda$ does not depend on $y$ or on the choice of $u$, and that
$A_\lambda\to0$ as $\lambda\uparrow\lambda_1(B^0)$. Put $\alpha=2/(2-p)$
and choose $\delta>0$ such that, for
$\lambda_1(B^0)-\delta<\lambda<\lambda_1(B^0)$,
\[
 q_FA_\lambda^{p-2}\ge\frac{\alpha(\alpha+N-2)}{\rho^2}+\lambda_1(B^0),
 \qquad (p-1)q_FA_\lambda^{p-2}\ge\lambda_1(B^0),
\]
which is possible because $p-2<0$. If $A_\lambda=0$, then $u=0$ on $F$.
Otherwise, $0\le u\le A_\lambda$ and $b\ge q_F$ in $B_\rho(y)$, and
Lemma~\ref{lem:barrier}, applied with $q=q_F$, $A=A_\lambda$ and
$R=\rho$, gives $u(y)=0$; its two conditions hold because
$\lambda<\lambda_1(B^0)$. Since $y\in F$ was arbitrary, the conclusion
follows.
\end{proof}

Related results were obtained by D\'iaz, Hern\'andez and Il'yasov
\cite{DHI26}, for the equation $-\Delta u=\lambda u+m(x)|u|^{\alpha-1}u$
with $m\le0$. With $m=-b$ and $\alpha=p-1$, every point of
$\mathcal N_\lambda$ is a maximum of the energy along its ray
(Lemma~\ref{lem:fiber}), so the positive-energy solutions $u_\lambda^-$
of \cite{DHI26}, which minimize the energy over such points, are
nonnegative ground states in our sense. Assuming that $B^0$ is connected,
they show that these solutions tend to zero as
$\lambda\uparrow\lambda_1(B^0)$, with normalized profiles converging to the
first eigenfunction of the refuge \cite[Theorem~5]{DHI26}; that they
vanish in a fixed neighborhood of $\partial\Omega$ if $b$ is bounded away
from zero near $\partial\Omega$ \cite[Theorem~2]{DHI26}; and that their
supports converge to $\overline{B^0}$ in the Hausdorff distance if $b$ is
bounded away from zero outside every neighborhood of $B^0$
\cite[Theorem~8]{DHI26}. For continuous $b$, the last condition means
that $b>0$ also on $\partial\Omega$. Explicit one-dimensional solutions
with compact support are given in \cite[Theorem~7]{DHI26}.
Proposition~\ref{prop:deadcore-refuge} gives a weaker localization, namely
vanishing on compact subsets of $\Omega\setminus\overline{B^0}$, but it
requires neither the connectedness of $B^0$ nor any condition on $b$ near
$\partial\Omega$.

\subsection{Proof of Theorem~\ref{th:positivity}}
\begin{proof}[Proof of Theorem~\ref{th:positivity}]
By elliptic regularity, nonnegative solutions belong to
$C^1(\overline\Omega)$. In particular their positivity sets are open.

(i) Let $u$ be a nontrivial nonnegative solution, and suppose that $u$
vanishes in $B'$. Then $u\in H_0^1(\Omega\setminus\overline{B'})$ by the trace
theorem, since $B'$ is smooth. Moreover, $\int bu^p>0$: otherwise $u=0$ a.e.\
in $\Omega\setminus\overline{B^0}$, so $u\in H_0^1(B^0)$, as in the proof of
Lemma~\ref{lem:fiber}, and $\lambda\int u^2=\int|\nabla u|^2\ge
\lambda_1(B^0)\int u^2$, which is impossible because $\lambda<\lambda_1(B^0)$.
Testing the equation with $u$, we obtain
\[
 \lambda\int u^2=\int|\nabla u|^2+\int bu^p
 >\lambda_1(\Omega\setminus\overline{B'})\int u^2,
\]
a contradiction. Thus $u\not\equiv0$ in $B'$. Since $B'$ is connected and
$-\Delta u=\lambda u\ge0$ there, the strong maximum principle yields $u>0$ in
$B'$. If $u$ vanished at a point of $\partial B'$, the Hopf boundary lemma on
$B'$ would give a nonzero normal derivative there, contradicting $\nabla u=0$
at an interior minimum of the nonnegative function $u$ in $\Omega$.
Positivity in a neighborhood of $\overline{B'}$ follows by continuity and
compactness.

(ii) Let $u\in\mathcal G_\lambda$ be nonnegative, and suppose that
$D$ is a connected component of $\{u>0\}$ and that $\{u>0\}\setminus D$
is nonempty. The restriction of $u$ to $D$, extended by zero, belongs
to $H_0^1(\Omega)$. Indeed, for $\varepsilon>0$ the function
$(u-\varepsilon)^+$ on $D$, extended by zero, has compact support in
$D$ and belongs to $H_0^1(D)$. These functions converge in
$H_0^1(\Omega)$ to the zero extension of $u|_D$, by the truncation
formula and dominated convergence. Denote this extension by $u_1$
and set $u_2=u-u_1$. Then $u_1,u_2$ are nonzero, $u_1u_2=0$ a.e.,
and $\nabla u_1\cdot\nabla u_2=0$ a.e., contrary to Lemma~\ref{lem:split}.

(iii) By Theorem~\ref{th:sub}, $\lambda>\lambda_2(\Omega)$.
If $\lambda\le\lambda_1(\Omega\setminus\overline{B'})$ for some
connected component $B'$ of $B^0$, part (i) implies that both $u$ and $v$
are positive in $B'$, contrary to $uv=0$. This completes the proof.
\end{proof}

\section{Nondifferentiability}\label{sec:corner}
By Theorem~\ref{th:derivatives}, the failure of differentiability
of $c$ at a parameter $\lambda$ is equivalent to the existence
of two ground states with different $L^2$ norms. By Remark~\ref{rem:sign}, the two states may be chosen
nonnegative. By
Theorem~\ref{th:sub}(i), all parameters of nondifferentiability in the
sublinear case are larger than $\lambda_2(\Omega)$. Moreover, by
Theorem~\ref{th:sub}(ii),
if $\lambda_1(B^0)$ is simple, all parameters of
nondifferentiability in the sublinear case lie in a compact subinterval
of $(\lambda_2(\Omega),\lambda_1(B^0))$, provided that this set of
parameters is nonempty.
Subsection~\ref{sec:criterion} gives a criterion for the existence of
such parameters, Subsection~\ref{sec:tworegions} derives from it a
two-region principle for general weights, and
Subsection~\ref{sec:example} uses them to prove
Theorem~\ref{th:explicit-corner} and Corollary~\ref{cor:balls}.

\subsection{A criterion for nondifferentiability}\label{sec:criterion}
Throughout this section, $I=(\lambda_1(\Omega),\lambda_1(B^0))$. For
$\lambda\in I$ put
\[
 S(\lambda)=\left\{\int v^2:\ v\in\mathcal M_\lambda\right\},
\]
where $\mathcal M_\lambda$ is the set of maximizers of $k(\lambda)$
(Lemma~\ref{lem:k}). By Lemma~\ref{lem:k}(b),
\[
 S(\lambda)=\left\{k(\lambda)^{-2/(p-2)}\int u^2:\
 u\in\mathcal G_\lambda\right\},
\]
so $S(\lambda)$ consists of the squared $L^2$ norms of the ground states at
$\lambda$, multiplied by a constant that depends only on $\lambda$. By the
proof of Theorem~\ref{th:derivatives}, $S(\lambda)$ is compact,
\begin{equation}\label{eq:kS}
 k'_+(\lambda)=\max S(\lambda)\qquad\text{and}\qquad
 k'_-(\lambda)=\min S(\lambda).
\end{equation}

\begin{proposition}\label{prop:gap}
Let $1<p<2^*$, $p\ne2$, let $\lambda_-<\lambda_+$ be points of $I$, and let
$0<m_1<m_2$. Suppose that
\begin{enumerate}
\item[(a)] $S(\lambda)\cap(m_1,m_2)=\emptyset$ for every
$\lambda\in[\lambda_-,\lambda_+]$;
\item[(b)] $S(\lambda_-)\subset(0,m_1]$;
\item[(c)] $S(\lambda_+)\subset[m_2,\infty)$.
\end{enumerate}
Then there exists a unique $\lambda_*\in(\lambda_-,\lambda_+)$ such that
\[
 S(\lambda)\subset(0,m_1]\ \text{ for }\lambda_-\le\lambda<\lambda_*,
 \qquad
 S(\lambda)\subset[m_2,\infty)\ \text{ for }\lambda_*<\lambda\le\lambda_+,
\]
and $S(\lambda_*)$ contains points of $(0,m_1]$ and points of
$[m_2,\infty)$. In particular,
\[
 k'_-(\lambda_*)\le m_1<m_2\le k'_+(\lambda_*),
\]
$c$ is not differentiable at $\lambda_*$, and there exist
$u_1,u_2\in\mathcal G_{\lambda_*}$ with
\[
 \int u_2^2\ge\frac{m_2}{m_1}\int u_1^2.
\]
\end{proposition}
\begin{proof}
We recall the properties of the one-sided derivatives of the convex
function $k$ that will be used; see, e.g., \cite[Theorem~24.1]{Rock}. At
each point the left derivative does not exceed the right derivative, and
the slope of the chord through two points lies between the right derivative
at the smaller point and the left derivative at the larger one: for
$\lambda<\lambda'$ in $I$,
\begin{equation}\label{eq:interlace}
 k'_-(\lambda)\le k'_+(\lambda)\le
 \frac{k(\lambda')-k(\lambda)}{\lambda'-\lambda}
 \le k'_-(\lambda')\le k'_+(\lambda').
\end{equation}
Moreover, $k'_+$ is right-continuous and $k'_-$ is left-continuous. Put
\[
 \lambda_*=\inf\{\lambda\in[\lambda_-,\lambda_+]:\ k'_+(\lambda)\ge m_2\}.
\]
By \eqref{eq:kS} and (c), $k'_+(\lambda_+)\ge m_2$, so this set is nonempty,
and $k'_+(\lambda_*)\ge m_2$ because $k'_+$ is right-continuous. By
\eqref{eq:kS} and (b), $k'_+(\lambda_-)\le m_1$, hence $\lambda_*>\lambda_-$.
Let $\lambda_-\le\lambda<\lambda_*$. Then $k'_+(\lambda)<m_2$, and, since
$k'_+(\lambda)\in S(\lambda)$, hypothesis (a) gives
$\max S(\lambda)=k'_+(\lambda)\le m_1$. Hence $k'_-(\lambda)\le m_1$ for
these $\lambda$ by \eqref{eq:interlace}, and, since $k'_-$ is
left-continuous, $k'_-(\lambda_*)\le m_1$. As
$k'_-(\lambda_+)=\min S(\lambda_+)\ge m_2$ by (c), we have
$\lambda_*<\lambda_+$. If $\lambda_*<\lambda\le\lambda_+$, then
$\min S(\lambda)=k'_-(\lambda)\ge k'_+(\lambda_*)\ge m_2$, where the first
inequality is \eqref{eq:interlace} with the pair $\lambda_*<\lambda$. Finally,
$k'_-(\lambda_*)$ and $k'_+(\lambda_*)$ belong to $S(\lambda_*)$. The parameter $\lambda_*$ is
unique: if $\lambda'<\lambda''$ both had the two properties in the
statement, then, for $\lambda\in(\lambda',\lambda'')$, the nonempty set
$S(\lambda)$ would be contained in $(0,m_1]\cap[m_2,\infty)=\emptyset$.

Since $c=\Gamma\circ k$ with $\Gamma'(k(\lambda_*))\ne0$ (see the proof of
Theorem~\ref{th:derivatives}), $c'_+(\lambda_*)\ne c'_-(\lambda_*)$. For the
last assertion, let $v_1,v_2\in\mathcal M_{\lambda_*}$ satisfy
$\int v_1^2=k'_-(\lambda_*)$ and $\int v_2^2=k'_+(\lambda_*)$, and put
$u_i=k(\lambda_*)^{1/(p-2)}v_i$. Then $u_i\in\mathcal G_{\lambda_*}$ and
$\int u_i^2=k(\lambda_*)^{2/(p-2)}\int v_i^2$, so both $L^2$ norms are
multiplied by the same factor, and
\[
 \frac{\int u_2^2}{\int u_1^2}=\frac{\int v_2^2}{\int v_1^2}
 \ge\frac{m_2}{m_1}.
\]
\end{proof}

Hypothesis (a) is a gap in the $L^2$ norms of the maximizers of $k(\lambda)$, that is, of the ground states rescaled
so that $\int b|u|^p=1$,
and (b) and (c) say that these norms lie on different sides of the gap at
the two endpoints. Nothing is assumed about the structure of the weight. For
$p>2$ the hypotheses cannot hold: by Subsection~\ref{sec:super},
$S(\lambda)$ is then a single point, which depends continuously on
$\lambda$. In
Proposition~\ref{prop:two-regions} the gap comes
from the confinement of ground states to one of two regions; see
Figure~\ref{fig:crossing}.

\subsection[Two competing regions]{Two competing regions}\label{sec:tworegions}

In this subsection we isolate the mechanism that produces the corner in
Theorem~\ref{th:explicit-corner}. Throughout, $1<p<2$, the weight $b$
satisfies~(H), and $G$ is an open set such that
\[
 \overline{B^0}\subset G\qquad\text{and}\qquad\overline G\subset\Omega.
\]
We compare the ground states with the solutions of the same maximization
problem in $G$ and in $\Omega\setminus\overline G$. For an open subset $U$ of
$\Omega$ and $\lambda\in I$, define
\[
 K_U(\lambda)=
 \sup\left\{\lambda\int_Uv^2-\int_U|\nabla v|^2:\
 v\in H_0^1(U),\ \int_Ub|v|^p=1\right\},
\]
and write
\[
 K_-=K_G,\qquad K_+=K_{\Omega\setminus\overline G}.
\]
We call $K_-$ and $K_+$ the restricted maxima; note that $K_\Omega=k$.
Functions in $H_0^1(U)$ are extended by zero to $\Omega$, so that
$K_\pm\le k$ on $I$. The admissible sets are nonempty, since
$G\setminus\overline{B^0}$ and $\Omega\setminus\overline G$ are nonempty open
sets in which $b>0$. As in the proof of Lemma~\ref{lem:k}(a), $K_-(\lambda)$
and $K_+(\lambda)$ are attained whenever they are positive, and replacing a
maximizer by its absolute value gives a nonnegative maximizer.

\begin{proposition}\label{prop:two-regions}
Let $1<p<2$, let $\lambda_-<\lambda_+$ be points of $I$, and let
$0<m_1<m_2$. Suppose that the following hold.
\begin{enumerate}
\item[(S)] \emph{Separation.} For every $\lambda\in[\lambda_-,\lambda_+]$,
every nonnegative $u\in\mathcal G_\lambda$ vanishes in a neighborhood of
$\partial G$.
\item[(E)] \emph{Exchange.} $K_-(\lambda_-)<K_+(\lambda_-)$ and
$K_-(\lambda_+)>K_+(\lambda_+)$.
\item[(M)] \emph{Mass gap.} Let $\lambda\in[\lambda_-,\lambda_+]$. If
$K_+(\lambda)>0$, every maximizer $v_+$ of $K_+(\lambda)$ satisfies
$\int v_+^2\le m_1$. If $K_-(\lambda)>0$ and
$K_-(\lambda)\ge K_+(\lambda)$, every maximizer $v_-$ of $K_-(\lambda)$
satisfies $\int v_-^2\ge m_2$.
\end{enumerate}
Then:
\begin{enumerate}
\item[(i)] For every $\lambda\in[\lambda_-,\lambda_+]$,
\[
 k(\lambda)=\max\{K_-(\lambda),K_+(\lambda)\},
\]
and every nonnegative $u\in\mathcal G_\lambda$ vanishes identically in $G$ or
in $\Omega\setminus\overline G$.
\item[(ii)] There exists a unique $\lambda_*\in(\lambda_-,\lambda_+)$ such
that every nonnegative ground state vanishes identically in $G$ for
$\lambda_-\le\lambda<\lambda_*$ and in $\Omega\setminus\overline G$ for
$\lambda_*<\lambda\le\lambda_+$. Moreover, $K_-<K_+$ on
$[\lambda_-,\lambda_*)$, $K_->K_+$ on $(\lambda_*,\lambda_+]$, and
$K_-(\lambda_*)=K_+(\lambda_*)=k(\lambda_*)$.
\item[(iii)] There exist nonnegative $u_-,u_+\in\mathcal G_{\lambda_*}$ such
that $u_-$ vanishes outside a compact subset of $G$, $u_+$ vanishes in a
neighborhood of $\overline G$, and
\[
 \operatorname{dist}(\operatorname{supp}u_-,\operatorname{supp}u_+)>0,
 \qquad\int_\Omega u_-^2\,dx\ge\frac{m_2}{m_1}\int_\Omega u_+^2\,dx.
\]
Moreover, $u_\pm=k(\lambda_*)^{1/(p-2)}v_\pm$, where $v_-$ is a maximizer of
$K_-(\lambda_*)$ and $v_+$ is a maximizer of $K_+(\lambda_*)$.
\item[(iv)] $c'_+(\lambda_*)<c'_-(\lambda_*)$ and
$\lambda_*>\max\{\lambda_2(\Omega),\lambda_1(G),
\lambda_1(\Omega\setminus\overline G)\}$.
\end{enumerate}
\end{proposition}
\begin{proof}
\emph{Step 1: splitting.} Let $\lambda\in[\lambda_-,\lambda_+]$ and let
$u\in\mathcal G_\lambda$ be nonnegative. Let $u_-$ and $u_+$ be the
restrictions of $u$ to $G$ and to $\Omega\setminus\overline G$, respectively,
extended by zero. By (S), $u$ vanishes in an open set $V\supset\partial G$.
Since $\overline G$ is a compact subset of $\Omega$, the set
$\overline G\setminus V$ is a compact subset of $G$, and multiplication of
$u$ by cut-off functions shows that $u_-\in H_0^1(G)$,
$u_+\in H_0^1(\Omega\setminus\overline G)$ and $u=u_-+u_+$.  Since $u_-$ and $u_+$ have disjoint
supports, Lemma~\ref{lem:split} shows that one of them vanishes, and, as
$u\ne0$,  exactly one of them is nonzero: either
$u=u_+$ vanishes identically in $G$, or $u=u_-$ vanishes identically in
$\Omega\setminus\overline G$.

\emph{Step 2: the hypotheses of Proposition~\ref{prop:gap}.} Let
$\lambda\in[\lambda_-,\lambda_+]$ and $v\in\mathcal M_\lambda$. By
Remark~\ref{rem:sign}, $v$ does not change sign, so we may assume $v\ge0$. By
Step~1, applied to $u=k(\lambda)^{1/(p-2)}v$, there are two cases. In the
first, $v$ vanishes identically in $G$ and
$v\in H_0^1(\Omega\setminus\overline G)$. Then $v$ is admissible for
$K_+(\lambda)$, so $K_+(\lambda)=k(\lambda)>0$, $v$ is a maximizer of
$K_+(\lambda)$, and $\int v^2\le m_1$ by (M). In the second, $v$ vanishes
identically in $\Omega\setminus\overline G$ and $v\in H_0^1(G)$. Then
$K_-(\lambda)=k(\lambda)\ge K_+(\lambda)$, $v$ is a maximizer of
$K_-(\lambda)$, and $\int v^2\ge m_2$ by (M). This proves (i), and shows that
\[
 S(\lambda)\cap(m_1,m_2)=\emptyset\qquad
 \text{for every }\lambda\in[\lambda_-,\lambda_+],
\]
which is hypothesis (a) of Proposition~\ref{prop:gap}. Moreover, since
$m_1<m_2$, we have $S(\lambda)\subset(0,m_1]$ if and only if every
nonnegative ground state at $\lambda$ vanishes identically in $G$, and
$S(\lambda)\subset[m_2,\infty)$ if and only if every nonnegative ground state
at $\lambda$ vanishes identically in $\Omega\setminus\overline G$. For
$\lambda=\lambda_-$ the second case is impossible, because it would give
$K_-(\lambda_-)\ge K_+(\lambda_-)$, contrary to (E); this is hypothesis (b).
For $\lambda=\lambda_+$ the first case is impossible, because it would give
$K_+(\lambda_+)=k(\lambda_+)\ge K_-(\lambda_+)$; this is hypothesis (c).

\emph{Step 3: conclusion.} Let $\lambda_*\in(\lambda_-,\lambda_+)$ be given
by Proposition~\ref{prop:gap}. By Step~2, every nonnegative ground state
vanishes identically in $G$ for $\lambda_-\le\lambda<\lambda_*$ and in
$\Omega\setminus\overline G$ for $\lambda_*<\lambda\le\lambda_+$, and
$\lambda_*$ is the only parameter with these two properties. Let
$\lambda_-\le\lambda<\lambda_*$. If $K_-(\lambda)\ge K_+(\lambda)$, then
$K_-(\lambda)=k(\lambda)>0$ by (i), and a nonnegative maximizer of
$K_-(\lambda)$ would be an element of $\mathcal M_\lambda$ that does not
vanish identically in $G$, which is impossible. Hence
$K_-(\lambda)<K_+(\lambda)$, and similarly $K_-(\lambda)>K_+(\lambda)$ for
$\lambda_*<\lambda\le\lambda_+$. By Proposition~\ref{prop:gap}, there exist
$v_+,v_-\in\mathcal M_{\lambda_*}$, which we may take nonnegative, with
$\int v_+^2\le m_1$ and $\int v_-^2\ge m_2$. By Step~2, $v_+$ vanishes
identically in $G$ and is a maximizer of $K_+(\lambda_*)$, and $v_-$
vanishes identically in $\Omega\setminus\overline G$ and is a maximizer of
$K_-(\lambda_*)$; hence $K_+(\lambda_*)=K_-(\lambda_*)=k(\lambda_*)$. This
proves (ii). The functions
\[
 u_\pm=k(\lambda_*)^{1/(p-2)}v_\pm
\]
belong to $\mathcal G_{\lambda_*}$ and satisfy
$\int u_-^2\ge(m_2/m_1)\int u_+^2$. By (S), both vanish in an open set
$V\supset\partial G$. Hence $u_-$ vanishes outside the compact set
$\overline G\setminus V\subset G$, and $u_+$ vanishes in $G\cup V$, which is
a neighborhood of $\overline G$. The supports of $u_-$ and $u_+$ are
contained in the compact set $\overline G\setminus V$ and in the closed set
$\overline\Omega\setminus(G\cup V)$, which are disjoint; hence their distance
is positive. This proves (iii).

By Proposition~\ref{prop:gap}, $c'_+(\lambda_*)\ne c'_-(\lambda_*)$, hence
$c'_+(\lambda_*)<c'_-(\lambda_*)$ by Theorem~\ref{th:derivatives}. Since
$u_+\in H_0^1(\Omega\setminus\overline G)$ belongs to
$\mathcal N_{\lambda_*}$, we have $\int bu_+^p>0$ by Lemma~\ref{lem:fiber},
and the Nehari identity gives $\int|\nabla u_+|^2<\lambda_*\int u_+^2$, so
$\lambda_1(\Omega\setminus\overline G)<\lambda_*$. Similarly,
$\int|\nabla u_-|^2<\lambda_*\int u_-^2$ and $\lambda_1(G)<\lambda_*$. Since
$u_+$ and $u_-$ have disjoint supports, every $w\ne0$ in their span satisfies
$\int|\nabla w|^2<\lambda_*\int w^2$, and the min--max characterization of
$\lambda_2(\Omega)$ gives $\lambda_2(\Omega)<\lambda_*$. This proves (iv).
\end{proof}

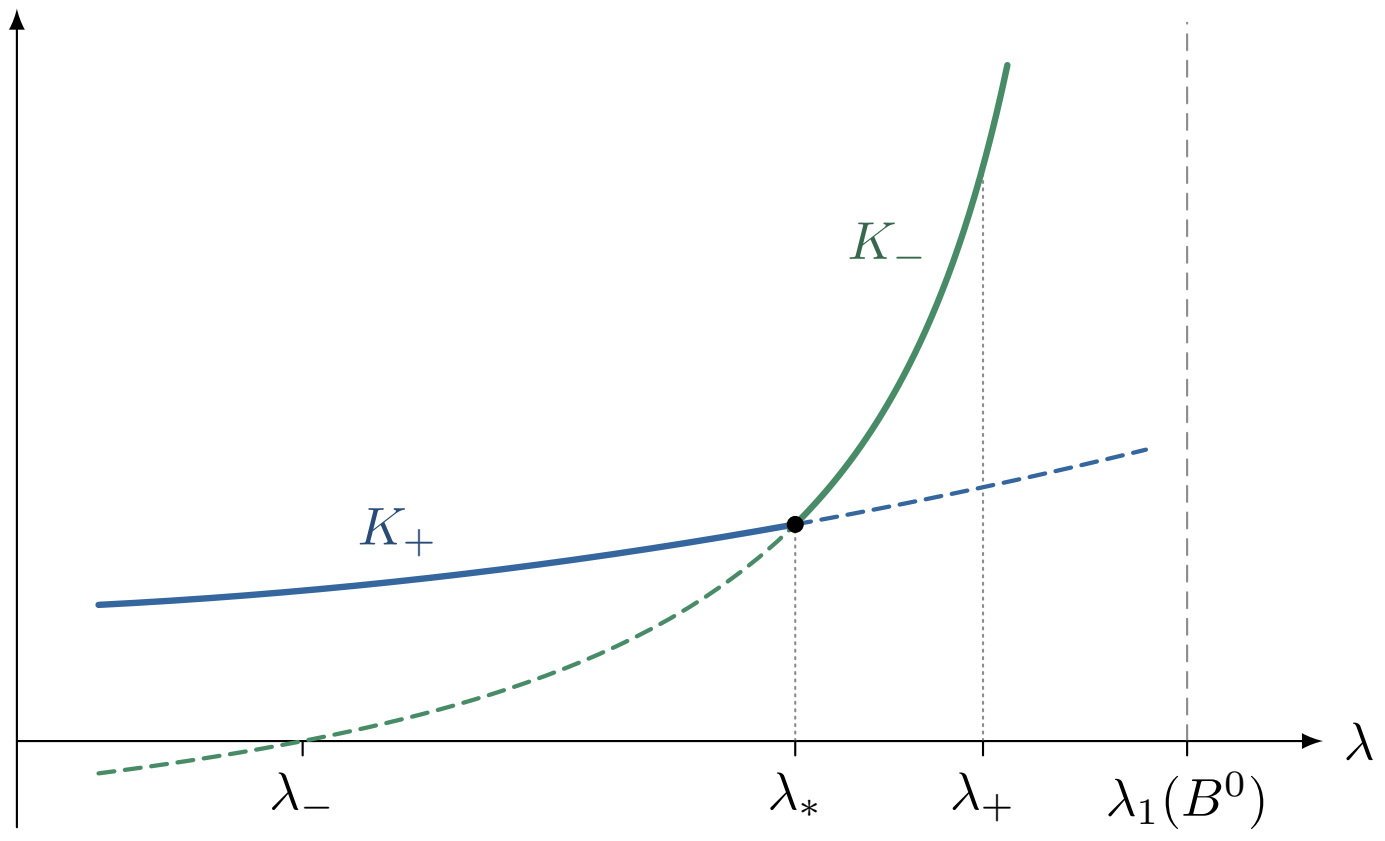
\begin{figure}[t]
\centering
\begin{tikzpicture}[font=\small,>=latex,line cap=round,line join=round,x=9cm,y=1.9cm]
\definecolor{exterior}{RGB}{53,102,158}
\definecolor{interior}{RGB}{72,139,103}
\draw[->] (0.14,0)--(1.1,0) node[right] {$\lambda$};
\draw[->] (0.14,-0.3)--(0.14,2.55);
\draw[black!45,densely dashed] (1,0)--(1,2.5);
\draw[black!45,densely dotted] (0.712,0)--(0.712,0.754);
\draw[black!45,densely dotted] (0.85,0)--(0.85,2.0);
\draw[interior,thick,densely dashed,domain=0.2:0.712,samples=40] plot (\x,{0.6*(\x-0.35)/(1-\x)});
\draw[exterior,thick,densely dashed,domain=0.712:0.97,samples=20] plot (\x,{0.45+0.6*\x*\x});
\draw[exterior,very thick,domain=0.2:0.712,samples=20] plot (\x,{0.45+0.6*\x*\x});
\draw[interior,very thick,domain=0.712:0.868,samples=40] plot (\x,{0.6*(\x-0.35)/(1-\x)});
\fill (0.712,0.754) circle (1.6pt);
\node[exterior!75!black,above] at (0.42,0.57) {$K_+$};
\node[interior!75!black,left] at (0.825,1.72) {$K_-$};
\foreach \xx/\lab in {0.35/{\lambda_-},0.712/{\lambda_*},0.85/{\lambda_+},1/{\lambda_1(B^0)}} {
\draw (\xx,0)--(\xx,-0.05);
\node[below,inner sep=3pt] at (\xx,-0.05) {$\lab$};}
\end{tikzpicture}
\caption{Schematic graphs of the restricted maxima $K_-$ and $K_+$
under the hypotheses of Proposition~\ref{prop:two-regions}. The thick curve
is $k=\max\{K_-,K_+\}$ on $[\lambda_-,\lambda_+]$. Maximizers of $K_+$
satisfy $\int v^2\le m_1$, whereas maximizers of $K_-$ satisfy
$\int v^2\ge m_2$ where $K_-\ge K_+$; hence the slope of $k$ jumps at
$\lambda_*$. For $\lambda<\lambda_*$ the nonnegative ground states vanish in
$G$, and for $\lambda>\lambda_*$ they vanish in $\Omega\setminus\overline G$.
In the proof of Theorem~\ref{th:explicit-corner}, $\lambda_-=\lambda_1(G)$
and $\lambda_+=\beta$.}
\label{fig:crossing}
\end{figure}

Thus a corner appears as soon as the ground states are confined to one of
two regions, the region that carries them changes between $\lambda_-$ and
$\lambda_+$, and the two kinds of maximizers have different $L^2$ norms; see
Figure~\ref{fig:crossing}. By (ii), the restricted maxima cross exactly once
in $[\lambda_-,\lambda_+]$. Hypothesis (M) is what excludes a tangential
crossing: two convex functions may cross tangentially, and then their
maximum is differentiable at the crossing. The next subsection gives a
weight for which (S), (E) and (M) hold.

\subsection[A weight with two competing regions: proof of Theorem~\ref{th:explicit-corner}]{A weight with two competing regions: proof of Theorem~\ref{th:explicit-corner}}\label{sec:example}
If $\Omega$ were allowed to be disconnected, a corner would be easy to
produce: one could place the two competing regions in different connected
components and arrange that the restricted maxima cross. The point of the
construction below is that $\Omega$ is connected and the two regions are
separated only by a thin layer of strong absorption.
We construct a weight and a set $G$ that satisfy the hypotheses of
Proposition~\ref{prop:two-regions}.

Throughout this subsection $1<p<2$, and $\Omega$ and $B^0$ are as in
Theorem~\ref{th:explicit-corner}; in particular, \eqref{eq:spectral} holds.
Let
\[
 d(x)=\operatorname{dist}(x,\overline{B^0})\quad(x\in\overline\Omega),
 \qquad d_0=\operatorname{dist}(\overline{B^0},\partial\Omega)>0.
\]
The function $d$ is Lipschitz continuous with constant~$1$, and $d(x)=0$ if
and only if $x\in\overline{B^0}$. For $0<s<d_0/5$, to be fixed below, and
$M\ge1$, define
\[
 \begin{split}
 b_0(x)&=\min\left\{1,\frac{d(x)}{s}\right\},\\
 b_M(x)&=b_0(x)+M\left(1-\frac{|d(x)-4s|}{s}\right)^+,
 \qquad x\in\overline\Omega,
 \end{split}
\]
where $t^+=\max\{t,0\}$, and put
\[
 G=\{x\in\Omega:\ d(x)<4s\}.
\]
Then $b_0$ and $b_M$ are continuous and nonnegative on $\overline\Omega$ and
vanish exactly on $\overline{B^0}$. Since $B^0$ is smooth,
$\operatorname{int}\overline{B^0}=B^0$; thus $b_0$ and $b_M$ satisfy~(H) with
the refuge $B^0$. Moreover, $\overline{B^0}\subset G$, and
$\overline G\subset\{d\le4s\}$ is a compact subset of $\Omega$, because
$4s<d_0$. We shall use that
\begin{equation}\label{eq:bM}
 \begin{gathered}
 b_M=b_0\ \text{ in }\{d<3s\},\qquad
 b_M\ge1\ \text{ in }\{d\ge s\}\supset\Omega\setminus G,\\
 b_M\ge\frac M2\ \text{ in }\{|d-4s|\le s/2\}.
 \end{gathered}
\end{equation}
Thus $b_M$ is the sum of $b_0$, which increases from $0$ to $1$ near the
refuge, and of a layer of height $M$ and width $2s$ around $\partial G$.

By \eqref{eq:spectral} and the density of
$C_c^\infty(\Omega\setminus\overline{B^0})$ in
$H_0^1(\Omega\setminus\overline{B^0})$, there exists
$\zeta\in C_c^\infty(\Omega\setminus\overline{B^0})$ such that
\[
 \int|\zeta|^p=1,\qquad
 \rho:=\frac{\int|\nabla\zeta|^2}{\int\zeta^2}<\lambda_1(B^0).
\]
Since $\zeta$ has compact support in $\Omega$, it is not a first
eigenfunction of $\Omega$, so $\rho>\lambda_1(\Omega)$. We fix
$\lambda_0\in(\rho,\lambda_1(B^0))$ and $s_0\in(0,d_0/5)$ such that $d>5s_0$
on the support of $\zeta$. From now on, $0<s\le s_0$. Then the support of
$\zeta$ is contained in $\Omega\setminus\overline G$, and $b_M=1$ there.

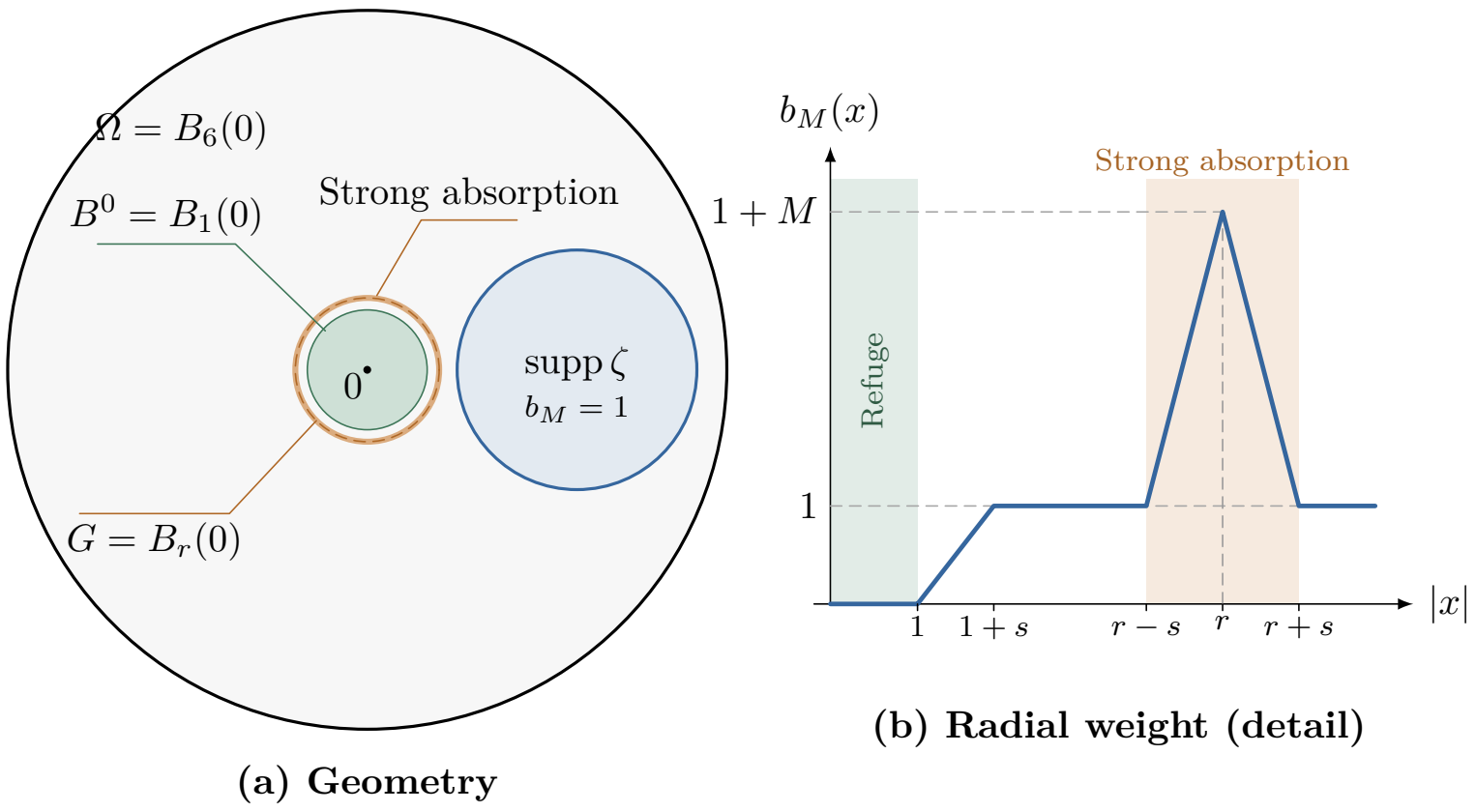
\begin{figure}[t]
\centering
\begingroup
\setlength{\fboxsep}{5pt}%
\resizebox{.82\textwidth}{!}{%
\colorbox{white}{%
\begin{tikzpicture}[font=\small,>=latex, line cap=round, line join=round]
\definecolor{refuge}{RGB}{72,139,103}
\definecolor{barrier}{RGB}{195,116,42}
\definecolor{exterior}{RGB}{53,102,158}
\begin{scope}[x=.55cm,y=.55cm]
\fill[black!3] (0,0) circle (6);
\draw[thick] (0,0) circle (6);
\fill[exterior!14] (3.5,0) circle (2);
\draw[exterior,thick] (3.5,0) circle (2);
\fill[refuge!27] (0,0) circle (1);
\draw[refuge!85!black] (0,0) circle (1);
\fill[barrier!60,even odd rule] (0,0) circle (1.25) (0,0) circle (1.15);
\draw[barrier!90!black,densely dashed] (0,0) circle (1.2);
\fill (0,0) circle (.065);
\node[below left,inner sep=1pt] at (0,0) {$0$};
\node[font=\small] at (3.5,.1) {$\operatorname{supp}\zeta$};
\node[font=\scriptsize] at (3.5,-.65) {$b_M=1$};
\node at (-3.1,4.0) {$\Omega=B_6(0)$};
\draw[refuge!85!black,thin] (-.7,.65)--(-2.2,2.1)--(-4.5,2.1);
\node[above,align=center,inner sep=2pt] at (-3.35,2.1) {$B^0=B_1(0)$};
\draw[barrier!90!black,thin] (-.8485,-.8485)--(-2.3,-2.4)--(-4.8,-2.4);
\node[below,align=center,inner sep=2pt] at (-3.55,-2.4) {$G=B_r(0)$};
\draw[barrier!90!black,thin] (.16,1.24)--(.9,2.5)--(2.5,2.5);
\node[above,align=center,inner sep=2pt] at (1.7,2.5) {Strong absorption};
\node[below,font=\small\bfseries] at (0,-6.35) {(a) Geometry};
\end{scope}
\begin{scope}[shift={(4.05cm,-2.15cm)},x=1cm,y=1cm]
\fill[refuge!16] (.2,0) rectangle (1,3.9);
\fill[barrier!15] (3.1,0) rectangle (4.5,3.9);
\draw[->] (.05,0)--(5.55,0) node[right] {$|x|$};
\draw[->] (.2,0)--(.2,4.2) node[above] {$b_M(x)$};
\draw[black!35,densely dashed] (.2,.9)--(5.2,.9);
\draw[black!35,densely dashed] (.2,3.6)--(3.8,3.6);
\draw[black!40,densely dashed] (3.8,0)--(3.8,3.6);
\draw[very thick,exterior] (.2,0)--(1,0)--(1.7,.9)--(3.1,.9)--(3.8,3.6)--(4.5,.9)--(5.2,.9);
\node[left,inner sep=3pt] at (.2,.9) {$1$};
\node[left,inner sep=3pt] at (.2,3.6) {$1+M$};
\foreach \xx/\lab in {1/1,1.7/{1+s},3.1/{r-s},3.8/r,4.5/{r+s}} {
\draw (\xx,0)--(\xx,-.06);
\node[below,inner sep=3pt,font=\scriptsize] at (\xx,0) {$\lab$};}
\node[align=center,font=\scriptsize,refuge!65!black] at (.61,2.05) {\rotatebox{90}{Refuge}};
\node[align=center,font=\scriptsize,barrier!85!black] at (3.8,4.05) {Strong absorption};
\node[below,font=\small\bfseries] at (2.85,-.83) {(b) Radial weight (detail)};
\end{scope}
\end{tikzpicture}%
}%
}
\endgroup
\caption{The setting of Corollary~\ref{cor:balls} for $R=6$: the domain $\Omega$, the refuge $B^0$, the set $G=B_r(0)$, the disc
on the right, which contains the support of $\zeta$, and the annulus where the term
$M\left(1-\big||x|-r\big|/s\right)^+$ is positive. The drawing is schematic.
For $N=1$, the set $\Omega\setminus\overline{G}$ has two components;
the construction is the same.}
\label{fig:geometry}
\end{figure}

In the setting of Corollary~\ref{cor:balls} we have $d(x)=(|x|-1)^+$, so
that $G=B_r(0)$ with $r=1+4s$, and
\[
 b_M(x)=\min\left\{1,\frac{(|x|-1)^+}{s}\right\}
 +M\left(1-\frac{\big||x|-r\big|}{s}\right)^+
\]
is radial. Figure~\ref{fig:geometry} illustrates this case.

For the weight $b_M$ and the set $G$ just defined, we write
$K_{-,M}$, $K_{+,M}$ and $K_M$ for the functions $K_-$, $K_+$ and $k$ of
Subsection~\ref{sec:tworegions}. In the rest of this subsection, $c$ and
$\mathcal G_\lambda$ refer to the weight $b_M$; thus
$u=K_M(\lambda)^{1/(p-2)}v\in\mathcal G_\lambda$ for every maximizer $v$ of
$K_M(\lambda)$, by Lemma~\ref{lem:k}.

\subsubsection[Estimates for the restricted maxima]{Estimates for the restricted maxima}
We first establish estimates for the two restricted maxima and then choose
$s$ so that, where the two maxima compete, their maximizers have well
separated $L^2$ norms.

\begin{lemma}\label{lem:eig-conv}
For $0<s\le s_0$, $\lambda_1(\{x\in\Omega:d(x)<4s\})<\lambda_1(B^0)$, and
$\lambda_1(\{x\in\Omega:d(x)<4s\})\to\lambda_1(B^0)$ as $s\downarrow0$.
\end{lemma}
\begin{proof}
By \cite[Theorem~3.2]{LGS}, applied to each connected component $B'$
of $B^0$, the first eigenvalue of
$\{x:\operatorname{dist}(x,\overline{B'})<\delta\}$ is smaller than
$\lambda_1(B')$ for small $\delta>0$ and tends to $\lambda_1(B')$ as
$\delta\downarrow0$. For small $s$, the set $\{d<4s\}$ is the disjoint union
of these sets with $\delta=4s$, and it increases with $s$; both assertions
follow.
\end{proof}

\begin{lemma}\label{lem:right-estimate}
There exist $k_0,C>0$, independent of $M\ge1$, $s\in(0,s_0]$ and
$\lambda\in[\lambda_0,\lambda_1(B^0))$, such that
\[
 k_0\le K_{+,M}(\lambda)\le\lambda_1(B^0)C.
\]
Every maximizer $v_+$ of $K_{+,M}(\lambda)$ satisfies
$\int_{\Omega\setminus\overline{G}}v_+^2\le C$.
\end{lemma}
\begin{proof}
For a fixed weight these facts are standard; the point is that the
constants do not depend on $s$ and $M$. Since $\zeta$ is admissible for
$K_{+,M}(\lambda)$ and $b_M=1$ on its support,
$K_{+,M}(\lambda)\ge(\lambda-\rho)\int\zeta^2\ge(\lambda_0-\rho)\int\zeta^2
=:k_0$. For $\mu>\lambda_1(\Omega)$ let $\kappa(\mu)$ be the supremum of
$\mu\int v^2-\int|\nabla v|^2$ over $v\in H_0^1(\Omega)$ with $\int|v|^p=1$;
it is finite by \cite[Lemma~2.2 and~(38)]{DHI15}. Since $b_M\ge1$ in
$\Omega\setminus G$ by \eqref{eq:bM}, every $v$ admissible for
$K_{+,M}(\lambda)$ satisfies $\int|v|^p\le1$, hence
$\mu\int v^2-\int|\nabla v|^2\le\kappa(\mu)$ by homogeneity. For a maximizer
$v_+$ of $K_{+,M}(\lambda)$ and $\mu=\lambda+1$ this gives
$\int v_+^2\le\kappa(\lambda+1)-K_{+,M}(\lambda)\le
\kappa(\lambda_1(B^0)+1)=:C$, and
$K_{+,M}(\lambda)\le\lambda\int v_+^2\le\lambda_1(B^0)C$.
\end{proof}

\begin{lemma}\label{lem:left-estimate}
For every fixed $s\in(0,s_0]$,
\[
 K_{-,M}(\lambda)\longrightarrow+\infty
 \quad\text{as }\lambda\uparrow\lambda_1(B^0),
\]
where the convergence is uniform for $M\ge1$.
\end{lemma}
\begin{proof}
For fixed $s$ and $M$ this is proved as Lemma~\ref{lem:k}(d); the point
is the uniformity in $M$. In the proof of the second limit in
Lemma~\ref{lem:k}(d), choose $\psi$ with support in $\{d<3s\}$. Then the
functions $v_t=\varphi+t\psi$ of that proof belong to $H_0^1(G)$, and
$\int b_M|v_t|^p=\int b_0|v_t|^p$ by \eqref{eq:bM}. Hence the constants $C_0$
and $\delta_0$ of that proof depend on $s$ but not on $M$, and
$K_{-,M}(\lambda)\ge C_0/(\lambda_1(B^0)-\lambda)$ for
$\lambda_1(B^0)-\delta_0<\lambda<\lambda_1(B^0)$.
\end{proof}

\begin{proposition}\label{prop:finite-crossing}
Let $k_0$ and $C$ be as in Lemma~\ref{lem:right-estimate}. There exist
$s\in(0,s_0]$ and, for the set $G$ defined by this $s$, a number
$\beta\in(\lambda_1(G),\lambda_1(B^0))$ such that
$\lambda_1(\Omega)<\lambda_0<\lambda_1(G)$ and, for every $M\ge1$:
\begin{enumerate}
\item[(i)] $K_{-,M}(\lambda_1(G))\le0<K_{+,M}(\lambda_1(G))$ and
$K_{-,M}(\beta)>K_{+,M}(\beta)$;
\item[(ii)] if $\lambda\in[\lambda_1(G),\beta]$,
$K_{-,M}(\lambda)\ge K_{+,M}(\lambda)$ and $v_-$ is a maximizer of
$K_{-,M}(\lambda)$, then
\[
 \int_Gv_-^2>2C\ge2\int_{\Omega\setminus\overline G}v_+^2
\]
for every maximizer $v_+$ of $K_{+,M}(\lambda)$.
\end{enumerate}
\end{proposition}
\begin{proof}
By Lemma~\ref{lem:eig-conv}, we can fix $s\in(0,s_0]$ such that
\[
 \lambda_1(B^0)-\lambda_1(G)<\min\left\{\frac{k_0}{2C},\,
 \lambda_1(B^0)-\lambda_0\right\}.
\]
Then $\lambda_1(G)>\lambda_0>\rho>\lambda_1(\Omega)$, and
$\lambda_1(G)<\lambda_1(B^0)$ by Lemma~\ref{lem:eig-conv}. Poincar\'e's inequality
in $H_0^1(G)$ and Lemma~\ref{lem:right-estimate} give
\[
 K_{-,M}(\lambda_1(G))\le0<k_0\le K_{+,M}(\lambda_1(G)).
\]
By Lemma~\ref{lem:left-estimate}, we can choose
$\beta\in(\lambda_1(G),\lambda_1(B^0))$, independently of $M$, such that
\[
 K_{-,M}(\beta)>\lambda_1(B^0)C\ge K_{+,M}(\beta).
\]
This proves (i). Let $\lambda$ and $v_-$ be as in (ii). Since
$\lambda\ge\lambda_0$, Lemma~\ref{lem:right-estimate} and Poincar\'e's
inequality give
\begin{align*}
 k_0&\le K_{+,M}(\lambda)\le K_{-,M}(\lambda)
 =\lambda\int_Gv_-^2-\int_G|\nabla v_-|^2\\
 &\le(\lambda-\lambda_1(G))\int_Gv_-^2
 \le(\lambda_1(B^0)-\lambda_1(G))\int_Gv_-^2.
\end{align*}
By the choice of $s$, $\int_Gv_-^2>2C$, and
$\int_{\Omega\setminus\overline G}v_+^2\le C$ by
Lemma~\ref{lem:right-estimate}.
\end{proof}

\subsubsection{Exact separation and nondifferentiability}
Fix $s$ and $\beta$ as in Proposition~\ref{prop:finite-crossing}. We first prove that, for sufficiently large
$M$, every nonnegative ground state vanishes in a neighborhood of $\partial G$.

\begin{lemma}\label{lem:example-uniform}
There exists $A>0$, independent of $M\ge1$ and $\lambda\in[\lambda_1(G),\beta]$, such that
$\|u\|_\infty\le A$ for every nonnegative $u\in\mathcal G_\lambda$
corresponding to the weight $b_M$.
\end{lemma}
\begin{proof}
The point is that $A$ does not depend on $M$. Let $u$ be such a ground
state and $v$ the corresponding maximizer of $K_M(\lambda)$, so that
$u=K_M(\lambda)^{1/(p-2)}v$, and
$K_M(\lambda)\ge K_{+,M}(\lambda)\ge k_0$ by
Lemma~\ref{lem:right-estimate}. The weight $b_0$ satisfies~(H) with the
refuge $B^0$, and $b_0\le b_M$. Hence Lemma~\ref{lem:refuge}, applied to
$b_0$, with $\Lambda=\beta$, and to $v/\|\nabla v\|_2$,
gives $1=\int b_Mv^p\ge\delta\|\nabla v\|_2^p$, where $\delta>0$ does not
depend on $M$ or $\lambda$, and therefore
$\|\nabla u\|_2\le k_0^{1/(p-2)}\delta^{-1/p}$. Since $u\ge0$ is a weak
solution, $-\Delta u\le\lambda_1(B^0)u$, and Lemma~\ref{lem:linfty} gives $\|u\|_\infty\le C_1\|u\|_2$, where $C_1$
depends only on $\Omega$ and $\lambda_1(B^0)$. The conclusion follows from
Poincar\'e's inequality.
\end{proof}

\begin{lemma}\label{lem:example-dead-core}
For sufficiently large $M$, every nonnegative $u\in\mathcal G_\lambda$
corresponding to the weight $b_M$, with $\lambda\in[\lambda_1(G),\beta]$, satisfies
\[
 u=0\quad\text{on }\{x\in\Omega:|d(x)-4s|\le s/4\}.
\]
\end{lemma}
\begin{proof}
Let $u_M$ be a nonnegative ground state with $\lambda\in[\lambda_1(G),\beta]$ and let $A$ be
as in Lemma~\ref{lem:example-uniform}. For each fixed $M$, the right-hand
side of the equation is bounded; elliptic regularity gives continuity
of $u_M$ in $\Omega$.

Set $R=s/4$ and $\alpha=2/(2-p)$. If $|d(y)-4s|\le s/4$,
then $\overline{B_R(y)}\subset\Omega$, because
$\operatorname{dist}(y,\partial\Omega)\ge d_0-d(y)>s/4$, and, since $d$
is Lipschitz continuous with constant~$1$, for $x\in B_R(y)$,
\[
 |d(x)-4s|\le |x-y|+|d(y)-4s|\le s/2,
 \qquad b_M(x)\ge M/2,
\]
by \eqref{eq:bM}.
Choose $M\ge1$ so large that
\[
 \frac M2 A^{p-2}\ge\frac{\alpha(\alpha+N-2)}{R^2}+\beta,
 \qquad (p-1)\frac M2 A^{p-2}\ge\beta.
\]
By Lemma~\ref{lem:barrier} in Appendix~\ref{app:barrier}, applied
with $q=M/2$, we have
$u_M(y)=0$. Since $y$ was arbitrary, the conclusion follows.
\end{proof}

Dead cores forced by a large negative part of the weight also appear
in \cite[Theorem~1.8]{KRQU21}, for sign-changing weights and, in the
semilinear case, for $\lambda\le\lambda_1(\Omega)$; for solutions
with $\int a|u|^q>0$, which have negative energy, the semilinear case is
extended to $\lambda<\lambda_*(a)$ in \cite[Proposition~5.2]{KRQU21},
where
$\lambda_*(a)=\inf\{\int|\nabla u|^2:\int u^2=1,\ a^-u\equiv0\}$; for
$a=-b$ this threshold would be $\lambda_1(B^0)$, but \cite{KRQU21} requires
$a$ to change sign.
Here $\lambda>\lambda_1(\Omega)$, the weight $-b_M$ is nonpositive and
the ground states have positive energy, and the linear term is handled by
the second condition in Lemma~\ref{lem:barrier}.

Of the weight $b_M$, the preceding lemmas use only the properties
\eqref{eq:bM} and the inequality $b_M\ge b_0$:
Lemma~\ref{lem:right-estimate} uses that $b_M\ge1$ outside $G$ and that
$b_M=1$ on the support of $\zeta$; Lemma~\ref{lem:left-estimate} uses that
$b_M=b_0$ in $\{d<3s\}$; Lemma~\ref{lem:example-uniform} uses that
$b_M\ge b_0$; and Lemma~\ref{lem:example-dead-core} uses that $b_M\ge M/2$ in
the layer $\{|d-4s|\le s/2\}$.

\begin{proof}[Proof of Theorem~\ref{th:explicit-corner}]
Fix $s$ and $\beta$ as in Proposition~\ref{prop:finite-crossing} and $M$
so large that Lemma~\ref{lem:example-dead-core} applies, and take $b=b_M$ and
$G=\{x\in\Omega:d(x)<4s\}$. We verify the hypotheses of
Proposition~\ref{prop:two-regions} with $\lambda_-=\lambda_1(G)$,
$\lambda_+=\beta$, $m_1=C$ and $m_2=2C$, where $C$ is the constant of
Lemma~\ref{lem:right-estimate}. By Proposition~\ref{prop:finite-crossing},
$\lambda_1(\Omega)<\lambda_1(G)<\beta<\lambda_1(B^0)$. Hypothesis (S) holds
by Lemma~\ref{lem:example-dead-core}, because
$\partial G\subset\{d=4s\}$, so that $\{|d-4s|<s/4\}$ is a neighborhood of
$\partial G$. Hypothesis (E) is
Proposition~\ref{prop:finite-crossing}(i). The first part of (M) holds by
Lemma~\ref{lem:right-estimate}, since $\lambda_1(G)>\lambda_0$, and the
second part by Proposition~\ref{prop:finite-crossing}(ii).

Let $\lambda_*\in(\lambda_1(G),\beta)$ be the parameter given by
Proposition~\ref{prop:two-regions}. Assertion (ii) of the theorem is
Proposition~\ref{prop:two-regions}(ii). By
Proposition~\ref{prop:two-regions}(iii), there exist nonnegative
$u_-,u_+\in\mathcal G_{\lambda_*}$ such that $u_-$ vanishes outside a compact
subset of $G$, $u_+$ vanishes in a neighborhood of $\overline G$, and their
supports have positive distance; moreover,
$u_\pm=K_M(\lambda_*)^{1/(p-2)}v_\pm$, where $v_-$ and $v_+$ are maximizers
of $K_{-,M}(\lambda_*)$ and $K_{+,M}(\lambda_*)$, and
$K_{-,M}(\lambda_*)=K_{+,M}(\lambda_*)$. Hence $\int v_-^2>2C\ge2\int v_+^2$
by Proposition~\ref{prop:finite-crossing}(ii), that is,
$\int u_-^2>2\int u_+^2$. This proves (i). More precisely, both functions
vanish on $\{|d-4s|\le s/4\}$ by Lemma~\ref{lem:example-dead-core}, so $u_-$
vanishes outside $\{d\le15s/4\}$, $u_+$ vanishes in $\{d<17s/4\}$, and,
since $d$ is Lipschitz continuous with constant~$1$, the supports have
distance at least $s/2$. Assertion (iii) follows from
Proposition~\ref{prop:two-regions}(iv), since
$\lambda_1(\Omega\setminus\overline G)\ge
\lambda_1(\Omega\setminus\overline{B^0})$, because
$\Omega\setminus\overline G\subset\Omega\setminus\overline{B^0}$. Finally,
the last assertion of the theorem follows from
Theorem~\ref{th:positivity}(iii), and so does its extension to a general
refuge.
\end{proof}

\begin{proof}[Proof of Corollary~\ref{cor:balls}]
Let $e_1=(1,0,\ldots,0)$. The set
$\Omega\setminus\overline{B^0}=\{1<|x|<R\}$ contains the ball
$B_{(R-1)/2}((R+1)e_1/2)$, whose radius is larger than $1$ because $R>3$.
By domain monotonicity and scaling,
\[
 \lambda_1(\Omega\setminus\overline{B^0})\le\frac{4\lambda_1(B^0)}{(R-1)^2}
 <\lambda_1(B^0),
\]
which is \eqref{eq:spectral}. In the construction above,
$d(x)=(|x|-1)^+$, so that $G=B_r(0)$ with $r=1+4s<R$, and $b_M$ is radial.
\end{proof}

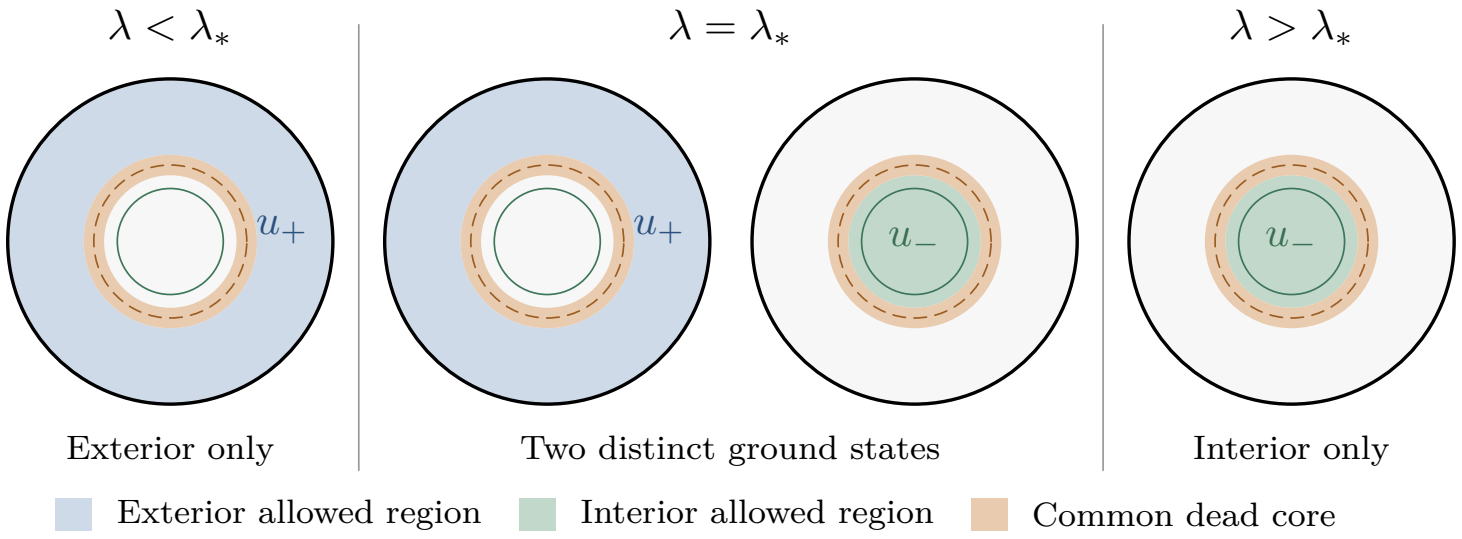
\begin{figure}[t]
\centering
\begingroup
\setlength{\fboxsep}{5pt}%
\resizebox{.78\textwidth}{!}{%
\colorbox{white}{%
\begin{tikzpicture}[font=\small,>=latex,line cap=round,line join=round]
\definecolor{refuge}{RGB}{72,139,103}
\definecolor{barrier}{RGB}{195,116,42}
\definecolor{exterior}{RGB}{53,102,158}
\definecolor{interior}{RGB}{72,139,103}
\newcommand{\habitat}[2]{%
\begin{scope}[shift={(#1,0)}]
\fill[black!3] (0,0) circle (1.35);
\ifnum#2=1
\fill[exterior!24,even odd rule] (0,0) circle (1.35) (0,0) circle (.72);
\else
\fill[interior!34] (0,0) circle (.55);
\fi
\fill[barrier!37,even odd rule] (0,0) circle (.72) (0,0) circle (.55);
\draw[barrier!80!black,densely dashed] (0,0) circle (.635);
\draw[refuge!85!black,thin] (0,0) circle (.44);
\draw[thick] (0,0) circle (1.35);
\ifnum#2=1
\node[exterior!80!black] at (.93,.1) {$u_+$};
\else
\node[interior!80!black] at (0,0) {$u_-$};
\fi
\end{scope}}
\habitat{0}{1}
\habitat{3.13}{1}
\habitat{6.18}{0}
\habitat{9.31}{0}
\node[above,align=center] at (0,1.49) {$\lambda<\lambda_*$};
\node[above,align=center] at (4.65,1.49) {$\lambda=\lambda_*$};
\node[above,align=center] at (9.31,1.49) {$\lambda>\lambda_*$};
\node[below,align=center,font=\scriptsize] at (0,-1.48) {Exterior only};
\node[below,align=center,font=\scriptsize] at (4.65,-1.48) {Two distinct ground states};
\node[below,align=center,font=\scriptsize] at (9.31,-1.48) {Interior only};
\draw[black!40,thin] (1.565,-1.9)--(1.565,1.8);
\draw[black!40,thin] (7.745,-1.9)--(7.745,1.8);
\fill[exterior!24] (-.95,-2.4) rectangle (-.65,-2.13);
\node[anchor=west,font=\scriptsize] at (-.58,-2.265) {Exterior allowed region};
\fill[interior!34] (2.9,-2.4) rectangle (3.2,-2.13);
\node[anchor=west,font=\scriptsize] at (3.27,-2.265) {Interior allowed region};
\fill[barrier!37] (6.65,-2.4) rectangle (6.95,-2.13);
\node[anchor=west,font=\scriptsize] at (7.02,-2.265) {Common dead core};
\end{tikzpicture}%
}%
}
\endgroup
\caption{Schematic location of the nonnegative ground states for
$\lambda\in[\lambda_1(G),\beta]$, in the setting of Corollary~\ref{cor:balls}. For $\lambda<\lambda_*$ they are supported in
$\Omega\setminus\overline{G}$; for $\lambda>\lambda_*$ they are supported in
$G$; at $\lambda=\lambda_*$ both types occur.}
\label{fig:transition}
\end{figure}

Figure~\ref{fig:transition} summarizes the location of the nonnegative
ground states on the interval $[\lambda_1(G),\beta]$, in the setting of
Corollary~\ref{cor:balls}.

\begin{remark}
Multiplication of the weight by a constant $\kappa>0$ does not change
the multiplicity or positivity sets of nonnegative
ground states: the map $u\mapsto\kappa^{1/(2-p)}u$ maps the ground states
for the weight $b$ onto those for the weight $\kappa b$, identifies the two Nehari
minimization problems, and multiplies the energy by $\kappa^{2/(2-p)}$.
Since all $L^2$ norms are multiplied by the same factor, the corner at
$\lambda_*$ persists. In particular, Theorem~\ref{th:explicit-corner} also
holds with the weight $b_M/(1+M)$, which takes values in $[0,1]$. Thus the
nondifferentiability is caused by the shape of the weight, not by its size.
\end{remark}

\section{Connection with normalized solutions}\label{sec:normalized}
For $\mu>0$ put
\[
 F(u)=\frac12\int|\nabla u|^2+\frac1p\int b|u|^p
\]
and
\[
 e(\mu)=\inf\left\{F(u):\ u\in H_0^1(\Omega),\ \int u^2=\mu\right\},
\]
so that $E_\lambda(u)=F(u)-\frac\lambda2\int u^2$. Since $F$ is coercive
and weakly lower semicontinuous on $H_0^1(\Omega)$ and the constraint
passes to weak limits, $e(\mu)$ is attained. We call its minimizers
\emph{normalized ground states} of mass $\mu$; replacing $u$ by $|u|$, we
may assume $u\ge0$. Every normalized ground state $u$ of mass $\mu$ is a
weak solution of \eqref{eq:pde} for the Lagrange multiplier
\[
 \lambda=\frac1\mu\left(\int|\nabla u|^2+\int b|u|^p\right),
\]
so $u\in\mathcal N_\lambda$. Moreover $\lambda>\lambda_1(\Omega)$, since
$\int|\nabla u|^2\ge\lambda_1(\Omega)\mu$, with equality only for
multiples of the first eigenfunction of $\Omega$, for which
$\int b|u|^p>0$. The results below parallel those of Dovetta, Serra and
Tilli~\cite{DST} for the nonlinear Schr\"odinger equation, and the
arguments are adapted from there.

\begin{lemma}\label{lem:multiplier}
Let $1<p<2$. Then $e(\mu)<\lambda_1(B^0)\mu/2$ for every $\mu>0$, and the
Lagrange multiplier of every normalized ground state lies in
$(\lambda_1(\Omega),\lambda_1(B^0))$.
\end{lemma}
\begin{proof}
Let $\lambda'\in(\lambda_1(\Omega),\lambda_1(B^0))$ and
$w\in\mathcal N_{\lambda'}$, and let $s>0$ satisfy $s^2\int w^2=\mu$. By
Lemma~\ref{lem:fiber}, $t\mapsto E_{\lambda'}(tw)$ has a strict global
maximum at $t=1$. Hence
\begin{equation}\label{eq:scaling}
 E_{\lambda'}(w)\ge E_{\lambda'}(sw)=F(sw)-\frac{\lambda'}2\,\mu
 \ge e(\mu)-\frac{\lambda'}2\,\mu,
\end{equation}
with equality in the first inequality only if $s=1$. Taking the infimum
over $w$, we obtain
\begin{equation}\label{eq:e-upper}
 e(\mu)\le c(\lambda')+\frac{\lambda'}2\,\mu
 \qquad\text{for every }\lambda'\in(\lambda_1(\Omega),\lambda_1(B^0)).
\end{equation}
By Remark~\ref{rem:rate}, $c(\lambda')=o(\lambda_1(B^0)-\lambda')$ as
$\lambda'\uparrow\lambda_1(B^0)$. Hence
$c(\lambda')<(\lambda_1(B^0)-\lambda')\mu/2$ for $\lambda'$ close to
$\lambda_1(B^0)$, and \eqref{eq:e-upper} gives $e(\mu)<\lambda_1(B^0)\mu/2$.

Let $u$ be a normalized ground state of mass $\mu$ with multiplier
$\lambda$. We already know that $\lambda>\lambda_1(\Omega)$. Since $1<p<2$, we have $1/2<1/p$, and therefore
\[
 \frac{\lambda\mu}2=\frac12\int|\nabla u|^2+\frac12\int b|u|^p
 \le F(u)=e(\mu)<\frac{\lambda_1(B^0)\mu}2.
\]
Consequently, $\lambda<\lambda_1(B^0)$.
\end{proof}

\begin{proposition}\label{prop:normalized-sub}
Let $1<p<2$, and let $u$ be a normalized ground state of mass $\mu$ with
Lagrange multiplier $\lambda$. Then $u\in\mathcal G_\lambda$, and every
$v\in\mathcal G_\lambda$ satisfies $\int v^2=\mu$; in particular, $c$ is
differentiable at $\lambda$. Moreover, for every $\mu>0$,
\begin{equation}\label{eq:duality}
 e(\mu)=\min_{\lambda'\in(\lambda_1(\Omega),\lambda_1(B^0))}
 \left(c(\lambda')+\frac{\lambda'}2\,\mu\right),
\end{equation}
and the minimum is attained exactly at the Lagrange multipliers of the
normalized ground states of mass $\mu$. In particular, every $\mu>0$ is
the mass of some ground state.
\end{proposition}
\begin{proof}
By Lemma~\ref{lem:multiplier}, $\lambda\in(\lambda_1(\Omega),\lambda_1(B^0))$.

By \eqref{eq:e-upper}, $c(\lambda')+\lambda'\mu/2\ge e(\mu)$ for every
$\lambda'\in(\lambda_1(\Omega),\lambda_1(B^0))$; inequality
\eqref{eq:scaling} was proved for every such $\lambda'$ and every
$w\in\mathcal N_{\lambda'}$. For $\lambda'=\lambda$,
we have $e(\mu)-\lambda\mu/2=F(u)-\lambda\mu/2=E_\lambda(u)$, and
$u\in\mathcal N_\lambda$. Hence $E_\lambda(u)=c(\lambda)$, that is,
$u\in\mathcal G_\lambda$, and the minimum in \eqref{eq:duality} is
attained at $\lambda$. If $v\in\mathcal G_\lambda$, then
\eqref{eq:scaling} with $w=v$ gives
$c(\lambda)=E_\lambda(v)\ge E_\lambda(sv)\ge E_\lambda(u)=c(\lambda)$, so
$s=1$, that is, $\int v^2=\mu$. Theorem~\ref{th:derivatives} gives the
differentiability of $c$ at $\lambda$.

Since normalized ground states exist for every mass, \eqref{eq:duality}
holds for every $\mu>0$. Conversely, suppose that the minimum in
\eqref{eq:duality} is attained at $\lambda'$, and let
$v\in\mathcal G_{\lambda'}$. Then equality holds throughout
\eqref{eq:scaling} with $w=v$, so $s=1$ and $F(v)=e(\mu)$. Thus $v$ is a
normalized ground state of mass $\mu$, and its Lagrange multiplier is
$\lambda'$, because $v$ solves \eqref{eq:pde} with $\lambda=\lambda'$.
\end{proof}

For the next result, let $I=(\lambda_1(\Omega),\lambda_1(B^0))$ and let
$c^{**}$ be the convex envelope of $c$ on $I$, that is, the supremum of the
affine functions $\ell$ with $\ell\le c$ on $I$. Since $c>0$, the constant
$0$ is such a function, so $0\le c^{**}\le c$; being convex and finite on the
open interval $I$, $c^{**}$ is continuous there.
By \eqref{eq:duality}, $c^{**}$ can be written in terms of $e$:
\begin{equation}\label{eq:envelope}
 c^{**}(\lambda)=\sup_{\mu>0}\left(e(\mu)-\frac\lambda2\,\mu\right),
 \qquad\lambda\in I.
\end{equation}
Indeed, by \eqref{eq:duality}, each function $\lambda\mapsto e(\mu)-\lambda\mu/2$
is affine and lies below $c$ on $I$, which gives the inequality $\ge$.
Conversely, let $\ell(\lambda)=a+\sigma\lambda$ satisfy $\ell\le c$ on $I$. If
$\sigma<0$, put $\mu=-2\sigma$; then $a\le c(\lambda')+\lambda'\mu/2$ for every
$\lambda'\in I$, so $a\le e(\mu)$ by \eqref{eq:duality}, and
$\ell(\lambda)\le e(\mu)-\lambda\mu/2$. If $\sigma\ge0$, letting
$\lambda'\uparrow\lambda_1(B^0)$ in $\ell(\lambda')\le c(\lambda')$ and using
$c(\lambda')\to0$ (Lemma~\ref{lem:k}) gives $\ell\le0$ on $I$; on the other
hand, $e\ge0$ gives $e(\mu)-\lambda\mu/2\ge-\lambda\mu/2\to0$ as $\mu\to0$,
so $\sup_{\mu>0}(e(\mu)-\lambda\mu/2)\ge0\ge\ell(\lambda)$. This proves
\eqref{eq:envelope}.

\begin{proposition}\label{prop:multipliers}
Let $1<p<2$, and let $\Lambda\subset I$ be the set of Lagrange multipliers
of normalized ground states of all masses. Then
\[
 \Lambda=\{\lambda\in I:\ c(\lambda)=c^{**}(\lambda)\}.
\]
In particular, $\Lambda$ is closed in $I$, and $c$ is differentiable at every
point of $\Lambda$.
\end{proposition}
\begin{proof}
Let $\lambda\in\Lambda$ be the multiplier of a normalized ground state of
mass $\mu$. By Proposition~\ref{prop:normalized-sub}, the affine function
$\ell(\lambda')=e(\mu)-\lambda'\mu/2$ satisfies $\ell\le c$ on $I$ and
$\ell(\lambda)=c(\lambda)$. Hence $c(\lambda)=\ell(\lambda)\le
c^{**}(\lambda)\le c(\lambda)$.

Conversely, let $c(\lambda)=c^{**}(\lambda)$. Since $c^{**}$ is convex and
finite on $I$, it has a subgradient $\sigma$ at $\lambda$, and the affine
function $\ell(\lambda')=c(\lambda)+\sigma(\lambda'-\lambda)$ satisfies
$\ell\le c^{**}\le c$ on $I$. Letting $\lambda'\uparrow\lambda_1(B^0)$ and
using $c(\lambda')\to0$ (Lemma~\ref{lem:k}), we obtain
$c(\lambda)+\sigma(\lambda_1(B^0)-\lambda)\le0$, so $\sigma<0$. With
$\mu=-2\sigma>0$, the inequality $\ell\le c$ reads
\[
 c(\lambda')+\frac{\lambda'}2\,\mu\ \ge\ c(\lambda)+\frac{\lambda}2\,\mu
 \qquad\text{for all }\lambda'\in I,
\]
so the minimum in \eqref{eq:duality} is attained at $\lambda$. By
Proposition~\ref{prop:normalized-sub}, $\lambda$ is the multiplier of a
normalized ground state of mass $\mu$.

Since $c$ and $c^{**}$ are continuous on $I$, $\Lambda$ is closed in $I$, and
$c$ is differentiable on $\Lambda$ by Proposition~\ref{prop:normalized-sub}.
\end{proof}

In particular, if $c$ is not differentiable at some $\lambda\in I$, then
$\lambda\notin\Lambda$, that is, $c(\lambda)>c^{**}(\lambda)$, and, since
$\Lambda$ is closed in $I$, no point of an open interval around $\lambda$ is
the Lagrange multiplier of a normalized ground state, whatever its mass. By
Theorem~\ref{th:explicit-corner}(iii), this applies to $\lambda_*$; see
Corollary~\ref{cor:e-corner} below.

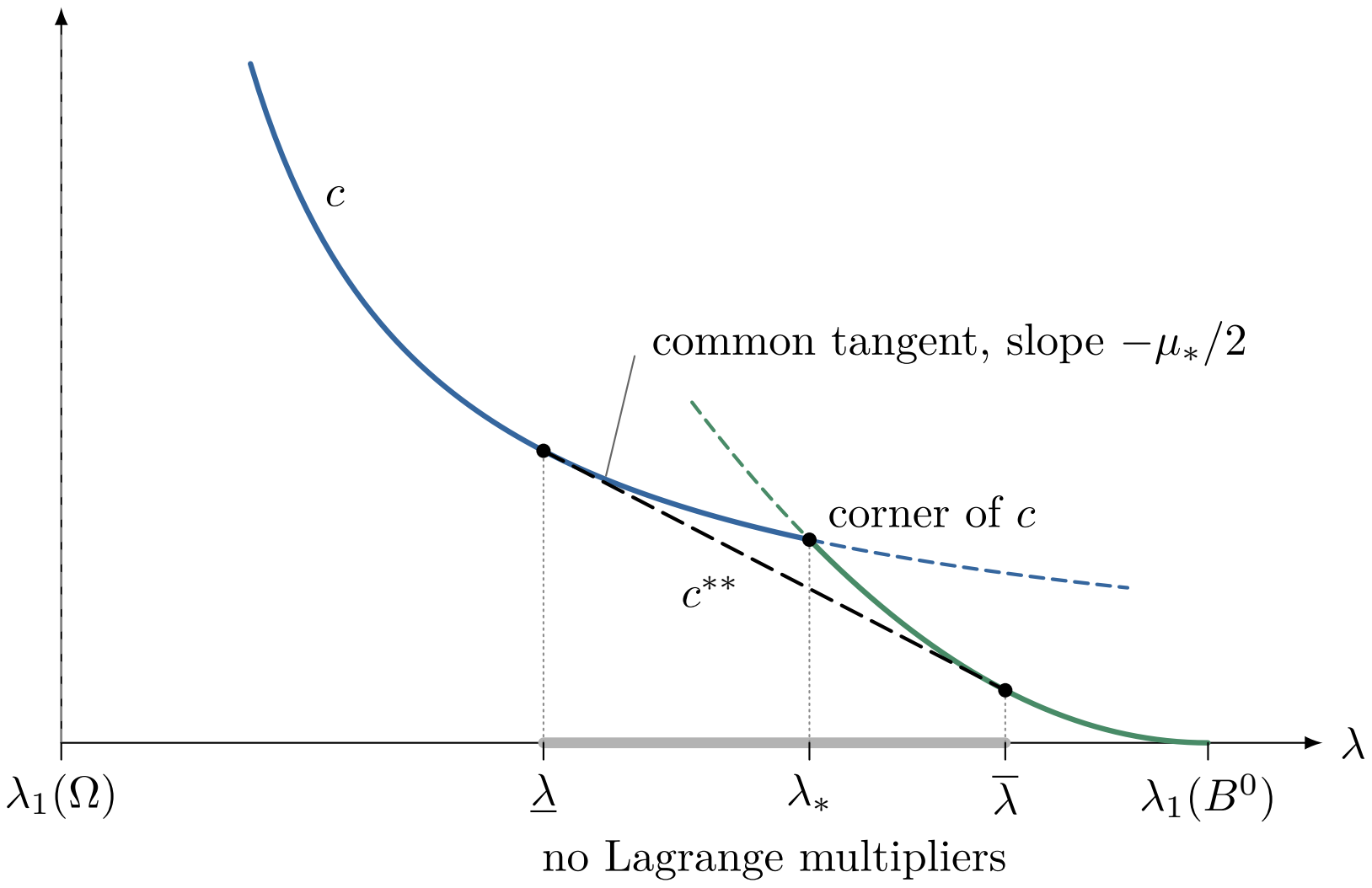
\begin{figure}[t]
\centering
\begin{tikzpicture}[font=\small,>=latex,line cap=round,line join=round,x=9cm,y=3.3cm]
\definecolor{exterior}{RGB}{53,102,158}
\definecolor{interior}{RGB}{72,139,103}
\draw[->] (0,0)--(1.1,0) node[right] {$\lambda$};
\draw[->] (0,0)--(0,1.75);
\draw[black!45,densely dashed] (0,0)--(0,1.7);
\draw[line width=2.4pt,black!30] (0.4205,0)--(0.8232,0);
\draw[black!45,densely dotted] (0.4205,0)--(0.4205,0.6946) (0.6524,0)--(0.6524,0.4832) (0.8232,0)--(0.8232,0.125);
\draw[exterior,thick,densely dashed,domain=0.6524:0.93,samples=20] plot (\x,{0.25/\x+0.1});
\draw[interior,thick,densely dashed,domain=0.55:0.6524,samples=10] plot (\x,{4*(1-\x)*(1-\x)});
\draw[exterior,very thick,domain=0.165:0.6524,samples=70] plot (\x,{0.25/\x+0.1});
\draw[interior,very thick,domain=0.6524:1,samples=40] plot (\x,{4*(1-\x)*(1-\x)});
\draw[black,thick,dash pattern=on 5pt off 2.5pt] (0.4205,0.6946)--(0.8232,0.125);
\fill (0.4205,0.6946) circle (1.6pt) (0.8232,0.125) circle (1.6pt) (0.6524,0.4832) circle (1.6pt);
\node[right] at (0.215,1.3) {$c$};
\node[below left,inner sep=2pt] at (0.6,0.42) {$c^{**}$};
\node[above right,inner sep=2pt] at (0.66,0.49) {corner of $c$};
\node[right] at (0.5,0.95) {common tangent, slope $-\mu_*/2$};
\draw[black!60,thin] (0.5,0.92)--(0.475,0.635);
\foreach \xx/\lab in {0/{\lambda_1(\Omega)},0.4205/{\underline\lambda},0.6524/{\lambda_*},0.8232/{\overline\lambda},1/{\lambda_1(B^0)}} {
\draw (\xx,0)--(\xx,-0.04);
\node[below,inner sep=3pt] at (\xx,-0.04) {$\lab$};}
\node[below] at (0.6219,-0.19) {no Lagrange multipliers};
\end{tikzpicture}
\caption{Schematic graph of $c$ and of its convex envelope $c^{**}$ in
the situation of Theorem~\ref{th:explicit-corner}. Near $\lambda_*$, $c$ is
the smaller of the levels of the two restricted problems (dashed
continuations), and it has a corner at $\lambda_*$. On
$[\underline\lambda,\overline\lambda]$ the envelope $c^{**}$ is the common
tangent of Corollary~\ref{cor:e-corner}(iii), and no point of
$(\underline\lambda,\overline\lambda)$ is the Lagrange multiplier of a
normalized ground state (Proposition~\ref{prop:multipliers}); in this
picture $c^{**}=c$ outside this interval.}
\label{fig:envelope}
\end{figure}

Thus, for the weight of Theorem~\ref{th:explicit-corner}, as the mass varies, the Lagrange multipliers of the normalized ground
states skip an open interval containing the
value $\lambda_*$ at which the ground states jump from
$\Omega\setminus\overline{G}$ to $G$; see
Figure~\ref{fig:envelope}.
 Nevertheless, by
Proposition~\ref{prop:normalized-sub}, every mass, including those between
$\int u_+^2$ and $\int u_-^2$, is the mass of a ground state at a frequency
outside this interval. Proposition~\ref{prop:normalized-sub} is the
analogue of \cite[Theorem~1.3]{DST}; moreover, \eqref{eq:scaling} is the
analogue of \cite[Proposition~2.3]{DST}, and \eqref{eq:duality} is the
analogue of the duality in \cite[Theorem~1.2]{DST}. The fact that
every $\mu>0$ is the mass of a ground state is the analogue of
\cite[Theorem~1.1(i)]{DDGS}, which characterizes the masses of action
ground states in the $L^2$-subcritical case.
 The key point is the
same: for $1<p<2$, as for the focusing Schr\"odinger equation, the Nehari
points are maxima along the rays. The
weight of Theorem~\ref{th:explicit-corner}
realizes the situation described after \cite[Theorem~1.4]{DST}, where two
action ground states with different masses at the same frequency exclude
energy ground states with that frequency. Moreover, since
$c'_+(\lambda_*)<c'_-(\lambda_*)$, the function $c$ is not convex near
$\lambda_*$, in analogy with the loss of convexity of the action ground
state level in \cite[Theorem~1.4]{DST}. More precisely, the inequality
$c(\lambda_*)>c^{**}(\lambda_*)$ of Corollary~\ref{cor:e-corner} is the
analogue of the inequality $J(\bar\lambda)>J^{**}(\bar\lambda)$ proved there,
since \eqref{eq:envelope} is the counterpart of the formula
$J^{**}(\bar\lambda)=\sup_{\mu\ge0}(\bar\lambda\mu+E(\mu))$ in
\cite[(10)]{DST},
and Proposition~\ref{prop:multipliers} shows that the frequencies of energy
ground states are exactly the points where the action ground state level
coincides with its convex envelope.

The duality \eqref{eq:duality} also describes the function $e$. For $\mu>0$,
let $\Lambda(\mu)\subset I$ be the set of Lagrange multipliers of the
normalized ground states of mass $\mu$, so that
$\Lambda=\bigcup_{\mu>0}\Lambda(\mu)$. By
Proposition~\ref{prop:normalized-sub}, $\lambda\in\Lambda(\mu)$ if and only
if $c(\lambda)+\lambda\mu/2=e(\mu)$.

\begin{proposition}\label{prop:e-concave}
Let $1<p<2$.
\begin{enumerate}
\item[(i)] The function $e$ is concave, continuous and strictly increasing on
$(0,\infty)$, and $e(\mu)\to0$ as $\mu\to0$.
\item[(ii)] If $0<\mu'<\mu''$, $\lambda'\in\Lambda(\mu')$ and
$\lambda''\in\Lambda(\mu'')$, then $\lambda'\ge\lambda''$. Moreover,
$\inf\Lambda(\mu)\to\lambda_1(B^0)$ as $\mu\to0$, and
$\sup\Lambda(\mu)\to\lambda_1(\Omega)$ as $\mu\to\infty$.
\item[(iii)] For every $\mu>0$, $\Lambda(\mu)$ is a nonempty compact subset
of $I$, and
\[
 e'_+(\mu)=\frac12\min\Lambda(\mu),\qquad
 e'_-(\mu)=\frac12\max\Lambda(\mu).
\]
In particular, $e$ is differentiable at $\mu$ if and only if all normalized
ground states of mass $\mu$ have the same Lagrange multiplier, and this
holds for all but countably many $\mu>0$.
\end{enumerate}
\end{proposition}
\begin{proof}
(i) By \eqref{eq:duality}, $e$ is the infimum of the affine functions
$\mu\mapsto c(\lambda)+\lambda\mu/2$, $\lambda\in I$; hence it is concave,
and, being finite, it is continuous on $(0,\infty)$. If $\mu'<\mu''$ and
$\lambda''\in\Lambda(\mu'')$, then
$e(\mu'')=c(\lambda'')+\lambda''\mu''/2>c(\lambda'')+\lambda''\mu'/2\ge
e(\mu')$. Finally, $F\ge0$ and \eqref{eq:duality} give
$0\le e(\mu)\le c(\lambda)+\lambda\mu/2$ for every $\lambda\in I$, so
$\limsup_{\mu\to0}e(\mu)\le c(\lambda)$, and $c(\lambda)\to0$ as
$\lambda\uparrow\lambda_1(B^0)$ by Lemma~\ref{lem:k}.

(ii) The minimality in \eqref{eq:duality} at $\mu'$ and at $\mu''$ gives
\[
 c(\lambda')+\frac{\lambda'}2\,\mu'\le c(\lambda'')+\frac{\lambda''}2\,\mu',
 \qquad
 c(\lambda'')+\frac{\lambda''}2\,\mu''\le c(\lambda')+\frac{\lambda'}2\,\mu''.
\]
Adding these inequalities, we obtain $(\lambda'-\lambda'')(\mu'-\mu'')\le0$,
that is, $\lambda'\ge\lambda''$. If $\lambda\in\Lambda(\mu)$, then
$c(\lambda)\le e(\mu)$, which tends to $0$ as $\mu\to0$ by (i). Since $c$
is a decreasing bijection of $I$ onto $(0,\infty)$ (Lemma~\ref{lem:k}), it
follows that $\inf\Lambda(\mu)\to\lambda_1(B^0)$ as $\mu\to0$. For fixed
$\lambda'\in I$ and $\lambda\in\Lambda(\mu)$, the inequality
$c(\lambda)+\lambda\mu/2\le c(\lambda')+\lambda'\mu/2$ gives
$\lambda\le\lambda'+2c(\lambda')/\mu$. Hence
$\limsup_{\mu\to\infty}\sup\Lambda(\mu)\le\lambda'$ for every
$\lambda'\in I$, which proves the last assertion.

(iii) Normalized ground states exist for every mass, so $\Lambda(\mu)$ is
nonempty. Let $\mu_n\to\mu>0$, and let $\lambda_n\in\Lambda(\mu_n)$ be the
multiplier of a normalized ground state $u_n$ of mass $\mu_n$. Since
$F(u_n)=e(\mu_n)\to e(\mu)$ by (i), $(u_n)$ is bounded in $H_0^1(\Omega)$,
and a subsequence converges weakly in $H_0^1(\Omega)$ and strongly in
$L^2(\Omega)$ and $L^p(\Omega)$ to some $u$ with $\int u^2=\mu$ and
$F(u)\le\liminf_nF(u_n)=e(\mu)$. Thus $u$ is a normalized ground state of
mass $\mu$, $F(u_n)\to F(u)$, and, since $\int b|u_n|^p\to\int b|u|^p$, also
$\int|\nabla u_n|^2\to\int|\nabla u|^2$. By the formula for the Lagrange
multiplier, $\lambda_n$ converges to the multiplier of $u$, which belongs to
$\Lambda(\mu)$. Taking $\mu_n=\mu$, we see that $\Lambda(\mu)$ is compact.

Let $\lambda\in\Lambda(\mu)$. For every $\mu'>0$, \eqref{eq:duality} gives
$e(\mu')\le c(\lambda)+\lambda\mu'/2=e(\mu)+\lambda(\mu'-\mu)/2$. Hence
$e'_+(\mu)\le\frac12\min\Lambda(\mu)$ and
$e'_-(\mu)\ge\frac12\max\Lambda(\mu)$. Conversely, for small $h\ne0$ let
$\lambda_h\in\Lambda(\mu+h)$. Then
$e(\mu)\le c(\lambda_h)+\lambda_h\mu/2=e(\mu+h)-\lambda_hh/2$, that is,
$e(\mu+h)-e(\mu)\ge\lambda_hh/2$. By the first part of the proof, every
sequence $h_n\to0$ has a subsequence along which $\lambda_{h_n}$ converges
to an element of $\Lambda(\mu)$. Dividing by $h>0$ and by $h<0$, we obtain
$e'_+(\mu)\ge\frac12\min\Lambda(\mu)$ and
$e'_-(\mu)\le\frac12\max\Lambda(\mu)$. The last assertion holds because a
concave function is differentiable outside a countable set.
\end{proof}

Part~(i) is the analogue of the concavity of the energy ground state level
that follows from \cite[Theorem~1.2]{DST}, and part~(iii) is the counterpart
of Theorem~\ref{th:derivatives}, with the roles of masses and Lagrange
multipliers exchanged.

\begin{corollary}\label{cor:e-corner}
Let $b$ and $\lambda_*$ be as in Theorem~\ref{th:explicit-corner}. Then
$\lambda_*\notin\Lambda$, so that $c(\lambda_*)>c^{**}(\lambda_*)$. Let
$(\underline\lambda,\overline\lambda)$ be the connected component of $I\setminus\Lambda$ that
contains $\lambda_*$. Then $\lambda_1(\Omega)<\underline\lambda<\lambda_*<\overline\lambda<
\lambda_1(B^0)$, and there exists $\mu_*>0$ such that
$\underline\lambda,\overline\lambda\in\Lambda(\mu_*)$. Consequently:
\begin{enumerate}
\item[(i)] there are two normalized ground states of mass $\mu_*$, with
Lagrange multipliers $\underline\lambda$ and $\overline\lambda$; in particular, they do not
coincide up to sign;
\item[(ii)] $e$ is not differentiable at $\mu_*$:
$e'_+(\mu_*)\le\underline\lambda/2<\overline\lambda/2\le e'_-(\mu_*)$;
\item[(iii)] $c$ is differentiable at $\underline\lambda$ and at $\overline\lambda$, with
$c'(\underline\lambda)=c'(\overline\lambda)=-\mu_*/2$, and
$c^{**}(\lambda)=e(\mu_*)-\lambda\mu_*/2$ for $\underline\lambda\le\lambda\le\overline\lambda$.
Thus this line lies below the graph of $c$ and is tangent to it at
$\underline\lambda$ and at $\overline\lambda$.
\end{enumerate}
\end{corollary}
\begin{proof}
Since $c$ is not differentiable at
$\lambda_*$, Proposition~\ref{prop:multipliers} gives
$\lambda_*\notin\Lambda$, hence $c(\lambda_*)>c^{**}(\lambda_*)$, and $\Lambda$ is
closed in $I$, so $(\underline\lambda,\overline\lambda)$ is well defined. Since every
$\Lambda(\mu)$ is nonempty, Proposition~\ref{prop:e-concave}(ii) shows that
$\Lambda$ contains points arbitrarily close to $\lambda_1(\Omega)$ and to
$\lambda_1(B^0)$. Hence $\lambda_1(\Omega)<\underline\lambda$ and $\overline\lambda<\lambda_1(B^0)$,
and $\underline\lambda,\overline\lambda\in\Lambda$. Choose $\mu_1$ and $\mu_2$ with
$\underline\lambda\in\Lambda(\mu_1)$ and $\overline\lambda\in\Lambda(\mu_2)$. Since
$\underline\lambda<\overline\lambda$, Proposition~\ref{prop:e-concave}(ii) gives
$\mu_2\le\mu_1$, and, for $\mu_2<\mu<\mu_1$, it gives
$\Lambda(\mu)\subset[\underline\lambda,\overline\lambda]$, hence $\Lambda(\mu)\subset\{\underline\lambda,\overline\lambda\}$
because $\Lambda(\mu)\subset\Lambda$. Therefore the sets
\[
 A_1=\{\mu\in[\mu_2,\mu_1]:\underline\lambda\in\Lambda(\mu)\},\qquad
 A_2=\{\mu\in[\mu_2,\mu_1]:\overline\lambda\in\Lambda(\mu)\}
\]
cover $[\mu_2,\mu_1]$, and $\mu_1\in A_1$,
$\mu_2\in A_2$. Both sets are closed, because
$\lambda\in\Lambda(\mu)$ if and only if $c(\lambda)+\lambda\mu/2=e(\mu)$, and
$e$ is continuous. Since $[\mu_2,\mu_1]$ is connected, there exists
$\mu_*\in A_1\cap A_2$.

Part~(i) follows from the definition of $\Lambda(\mu_*)$, since $u$ and
$-u$ have the same Lagrange multiplier, and part~(ii) from
Proposition~\ref{prop:e-concave}(iii). For (iii), every element of
$\mathcal G_{\underline\lambda}$ and of $\mathcal G_{\overline\lambda}$ has mass $\mu_*$ by
Proposition~\ref{prop:normalized-sub}, so Theorem~\ref{th:derivatives} gives
$c'(\underline\lambda)=c'(\overline\lambda)=-\mu_*/2$. The affine function
$\ell(\lambda)=e(\mu_*)-\lambda\mu_*/2$ satisfies $\ell\le c^{**}\le c$ on
$I$, by \eqref{eq:envelope}, and $\ell=c$ at $\underline\lambda$ and at $\overline\lambda$. Since
$c^{**}$ is convex, it lies below its chord on $[\underline\lambda,\overline\lambda]$, which is
$\ell$. Hence $c^{**}=\ell$ on $[\underline\lambda,\overline\lambda]$.
\end{proof}

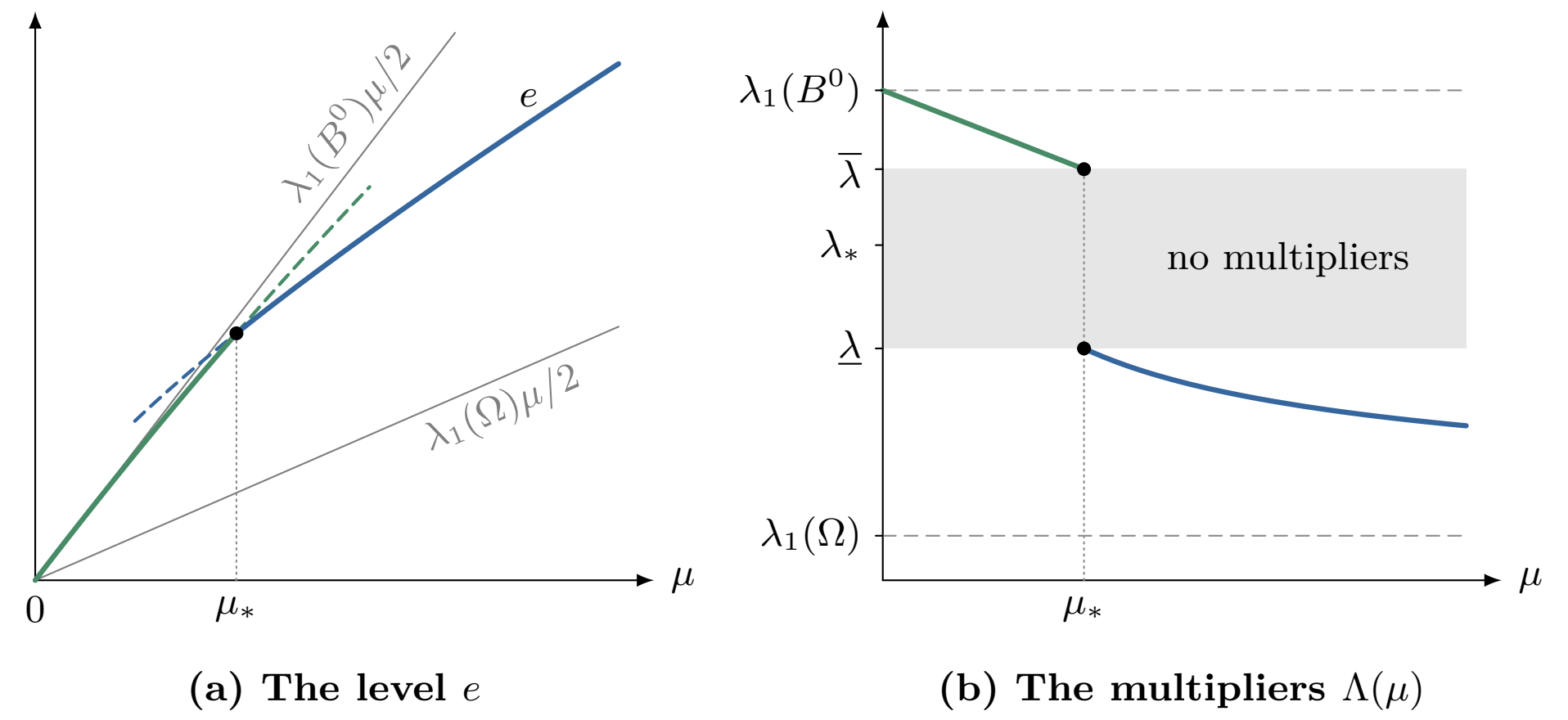
\begin{figure}[t]
\centering
\begin{tikzpicture}[font=\footnotesize,>=latex,line cap=round,line join=round]
\definecolor{exterior}{RGB}{53,102,158}
\definecolor{interior}{RGB}{72,139,103}
\begin{scope}[x=1.15cm,y=1.0cm]
\draw[->] (0,0)--(4.35,0) node[right] {$\mu$};
\draw[->] (0,0)--(0,4.6);
\draw[black!50,thin] (0,0)--(2.95,4.425) node[pos=0.8,sloped,above,inner sep=2pt] {$\lambda_1(B^0)\mu/2$};
\draw[black!50,thin] (0,0)--(4.1,2.05) node[pos=0.78,sloped,below,inner sep=2pt] {$\lambda_1(\Omega)\mu/2$};
\draw[black!45,densely dotted] (1.414,0)--(1.414,1.996);
\draw[interior,thick,densely dashed,domain=1.414:2.35,samples=10] plot (\x,{1.5*\x-\x*\x/16});
\draw[exterior,thick,densely dashed,domain=0.7:1.414,samples=10] plot (\x,{sqrt(\x)+0.1+\x/2});
\draw[interior,very thick,domain=0:1.414,samples=20] plot (\x,{1.5*\x-\x*\x/16});
\draw[exterior,very thick,domain=1.414:4.1,samples=40] plot (\x,{sqrt(\x)+0.1+\x/2});
\fill (1.414,1.996) circle (1.6pt);
\node[below] at (1.414,0) {$\mu_*$};
\node[below] at (0,0) {$0$};
\node[above left,inner sep=2pt] at (3.6,3.75) {$e$};
\node[below,font=\footnotesize\bfseries] at (2.1,-0.6) {(a) The level $e$};
\end{scope}
\begin{scope}[xshift=6.85cm,x=1.15cm,y=1.8cm]
\fill[black!10] (0,1.041) rectangle (4.1,1.846);
\draw[->] (0,0)--(4.35,0) node[right] {$\mu$};
\draw[->] (0,0)--(0,2.56);
\draw[black!45,densely dashed] (0,2.2)--(4.1,2.2);
\draw[black!45,densely dashed] (0,0.2)--(4.1,0.2);
\draw[black!45,densely dotted] (1.414,0)--(1.414,1.846);
\draw[interior,very thick,domain=0:1.414,samples=10] plot (\x,{2.2-\x/4});
\draw[exterior,very thick,domain=1.414:4.1,samples=40] plot (\x,{0.2+1/sqrt(\x)});
\fill (1.414,1.846) circle (1.6pt) (1.414,1.041) circle (1.6pt);
\foreach \yy/\lab in {2.2/{\lambda_1(B^0)},1.846/{\overline\lambda},1.505/{\lambda_*},1.041/{\underline\lambda},0.2/{\lambda_1(\Omega)}} {
\draw (0,\yy)--(-0.05,\yy);
\node[left,inner sep=3pt] at (-0.05,\yy) {$\lab$};}
\node[below] at (1.414,0) {$\mu_*$};
\node at (2.85,1.44) {no multipliers};
\node[below,font=\footnotesize\bfseries] at (2.1,-0.333) {(b) The multipliers $\Lambda(\mu)$};
\end{scope}
\end{tikzpicture}
\caption{Schematic illustration of Proposition~\ref{prop:e-concave} and
Corollary~\ref{cor:e-corner}, for the function $c$ of
Figure~\ref{fig:envelope}. (a) The level $e$ is concave and increasing, lies
between the lines $\lambda_1(\Omega)\mu/2$ and $\lambda_1(B^0)\mu/2$, and has
a corner at $\mu_*$, with
$e'_+(\mu_*)\le\underline\lambda/2<\overline\lambda/2\le e'_-(\mu_*)$. (b) The Lagrange multipliers of the
normalized ground states of mass $\mu$ are nonincreasing in $\mu$, tend to
$\lambda_1(B^0)$ as $\mu\to0$ and to $\lambda_1(\Omega)$ as $\mu\to\infty$,
and jump from $\overline\lambda$ to $\underline\lambda$ at $\mu_*$; no
multiplier lies in the shaded strip, which contains $\lambda_*$.}
\label{fig:e}
\end{figure}

Thus the corner of $c$ at $\lambda_*$ produces a corner of $e$ at $\mu_*$,
and at this mass the normalized ground states are not unique up to sign:
one has Lagrange multiplier $\underline\lambda<\lambda_*$, the other $\overline\lambda>\lambda_*$.
This contrasts with the case $p>2$, where for every mass there is exactly
one positive normalized ground state
(Proposition~\ref{prop:normalized-super}). On $[\underline\lambda,\overline\lambda]$, the convex
envelope replaces $c$ by the common tangent of
Corollary~\ref{cor:e-corner}(iii). Figures~\ref{fig:envelope}
and~\ref{fig:e} illustrate these results.

For $p>2$ the Nehari points are minima along the rays, and the relation
between the two notions of ground state is reversed.

\begin{proposition}\label{prop:normalized-super}
Let $2<p<2^*$. Then
\[
 c(\lambda)=\inf_{\mu>0}\left(e(\mu)-\frac\lambda2\,\mu\right)
 \qquad\text{for every }\lambda\in(\lambda_1(\Omega),\lambda_1(B^0)),
\]
every $u\in\mathcal G_\lambda$ is a normalized ground state of mass
$\int u^2$, and $e$ is convex. Moreover, for every $\mu>0$ there is exactly
one positive normalized ground state of mass $\mu$, and the map
$\lambda\mapsto\int u_\lambda^2$, where $u_\lambda$ is the positive element
of $\mathcal G_\lambda$, is an increasing homeomorphism of
$(\lambda_1(\Omega),\lambda_1(B^0))$ onto $(0,\infty)$. In particular, the
normalized ground states of mass $\mu$ are $\pm u_\lambda$, where $\lambda$
is the unique parameter with $\int u_\lambda^2=\mu$.
\end{proposition}
\begin{proof}
Let $v\in H_0^1(\Omega)\setminus\{0\}$. If $\int|\nabla v|^2\ge\lambda\int v^2$,
then $E_\lambda(v)\ge0>c(\lambda)$. Otherwise,
$E_\lambda(v)\ge E_\lambda(t_\lambda(v)v)\ge c(\lambda)$ by
Lemma~\ref{lem:fiber}. Hence $c(\lambda)=\min_{H_0^1(\Omega)}E_\lambda$,
and splitting the infimum according to the mass gives the first formula.
If $u\in\mathcal G_\lambda$ has mass $\mu$ and $\int v^2=\mu$, then
$F(v)-\lambda\mu/2=E_\lambda(v)\ge E_\lambda(u)=F(u)-\lambda\mu/2$, so $u$
is a normalized ground state.

Nonnegative normalized ground states solve \eqref{eq:pde} and are
therefore positive by the strong maximum principle. If $u_0,u_1>0$ are
normalized ground states of masses $\mu_0,\mu_1$ and $0<t<1$, then
$w_t=((1-t)u_0^2+tu_1^2)^{1/2}$ has mass $(1-t)\mu_0+t\mu_1$, and the
pointwise identity
\[
 (1-t)|\nabla u_0|^2+t|\nabla u_1|^2-|\nabla w_t|^2
 =t(1-t)\frac{|u_0\nabla u_1-u_1\nabla u_0|^2}{(1-t)u_0^2+tu_1^2},
\]
which underlies the hidden convexity of the Dirichlet
integral~\cite{BF}, together with the convexity of $r\mapsto r^{p/2}$,
gives $F(w_t)\le(1-t)F(u_0)+tF(u_1)$. Hence $e$ is convex. If moreover
$\mu_0=\mu_1=\mu$, then $e(\mu)\le F(w_t)\le e(\mu)$, so the right-hand side
of the identity vanishes a.e. Thus $u_0/u_1$ is constant, and $u_0=u_1$
because both have mass $\mu$. If $u$ is any normalized ground state of
mass $\mu$, then $|u|$ is the positive one, so $|u|>0$ and $u$ has a fixed
sign.

Finally, let $m(\lambda)=\int u_\lambda^2$. By
Proposition~\ref{prop:compact} and the uniqueness in
Remark~\ref{rem:super}, $m$ is continuous. Since each $u_\lambda$ is a
positive normalized ground state of mass $m(\lambda)$, and distinct
values of $\lambda$ give distinct functions, the uniqueness just proved
shows that $m$ is injective. By Lemma~\ref{lem:k},
$u_\lambda=k(\lambda)^{1/(p-2)}v_\lambda$ for a maximizer $v_\lambda$ of
$k(\lambda)$, and $k(\lambda)\le\lambda\int v_\lambda^2$. Hence
$m(\lambda)\ge k(\lambda)^{p/(p-2)}/\lambda\to\infty$ as
$\lambda\uparrow\lambda_1(B^0)$. 
On the other hand, fix $\Lambda\in(\lambda_1(\Omega),\lambda_1(B^0))$. For
$\lambda\le\Lambda$, Lemma~\ref{lem:refuge}, applied to
$v_\lambda/\|\nabla v_\lambda\|_2$, and Poincar\'e's inequality give
$\int v_\lambda^2\le\delta_\Lambda^{-2/p}/\lambda_1(\Omega)$. Since
$2/(p-2)>0$ and $k(\lambda)\to0$ as $\lambda\downarrow\lambda_1(\Omega)$, it
follows that $m(\lambda)=k(\lambda)^{2/(p-2)}\int v_\lambda^2\to0$.
A continuous injective map with these limits is an increasing
homeomorphism onto $(0,\infty)$.
\end{proof}

\appendix
\section{A comparison lemma for strong absorption}\label{app:barrier}
We give the local comparison argument used in Subsection~\ref{sec:example};
see also \cite[Theorem~6]{DHI26}, \cite[Proposition~8 and
Theorem~17]{DHIbvp} and \cite[Proposition~5.2]{KRQU21}. As in
\cite{DHIbvp}, for $\lambda>0$ the barrier can be used only up to the
height at which $t\mapsto qt^{p-1}-\lambda t$ stops increasing; this is the
second condition below.

\begin{lemma}\label{lem:barrier}
Let $1<p<2$, $A,q,R>0$ and $\lambda\ge0$. Suppose
$b\ge q$ in $B_R(y)$ and $u\in H^1(B_R(y))\cap C(\overline{B_R(y)})$
is a weak solution of
\[
 -\Delta u+b(x)u^{p-1}-\lambda u=0,\qquad 0\le u\le A.
\]
If, with $\alpha=2/(2-p)$,
\[
 qA^{p-2}\ge\frac{\alpha(\alpha+N-2)}{R^2}+\lambda,
 \qquad (p-1)qA^{p-2}\ge\lambda,
\]
then $u(y)=0$.
\end{lemma}
\begin{proof}
Define $W(x)=A(|x-y|/R)^\alpha$ in $\overline{B_R(y)}$.
Since $\alpha>2$, $W\in C^2(\overline{B_R(y)})$, $W(y)=0$ and
$W=A$ on $\partial B_R(y)$. For $x\ne y$,
\[
 \Delta W=\frac{A\alpha(\alpha+N-2)}{R^\alpha}|x-y|^{\alpha-2}.
\]
Since $\alpha(p-1)=\alpha-2$, it follows that
\begin{align*}
 &-\Delta W+qW^{p-1}-\lambda W\\
 &\quad=\frac{A|x-y|^{\alpha-2}}{R^\alpha}
 \left[-\alpha(\alpha+N-2)+qA^{p-2}R^2-\lambda|x-y|^2\right]
 \ge0.
\end{align*}
The inequality also holds at $y$ by continuity. Let
$f(t)=qt^{p-1}-\lambda t$ for $0\le t\le A$. Since
$f'(t)=(p-1)qt^{p-2}-\lambda\ge0$
for $0<t\le A$, $f$ is nondecreasing on $[0,A]$.
The equation for $u$ and $b\ge q$ give $-\Delta u+f(u)\le0$.
As $u\le W$ on $\partial B_R(y)$, $(u-W)^+\in H_0^1(B_R(y))$.
Subtracting the two weak inequalities and testing with $(u-W)^+$
yields
\[
 \int_{B_R(y)}|\nabla(u-W)^+|^2
 +\int_{B_R(y)}(f(u)-f(W))(u-W)^+\le0.
\]
Both integrals are nonnegative, so $(u-W)^+=0$. By continuity,
$0\le u(y)\le W(y)=0$.
\end{proof}

\section*{AI usage declaration}
The authors used Anthropic's Claude and OpenAI's ChatGPT to outline the
strategy of the proofs and develop the arguments presented in this article.
The authors critically reviewed the raw outputs and thoroughly revised them
to make it accessible to the broad PDE research community. The authors take
full responsibility for the content of the article, including the
correctness of all results and proofs.

\end{document}